\documentclass[12pt]{amsart}
\usepackage{amsmath,amsfonts,amssymb,amsthm} 
\usepackage{color}
\usepackage[all,cmtip]{xy}
\usepackage{graphicx, booktabs,tikz}

\newcommand{\corr}[1]{\left \langle {#1} \right\rangle}

 \newcommand{\bQ}{{\mathbb Q}}

\newcommand{\bF}{\mathbb{F}}
\newcommand{\bP}{\mathbb{P}}

\newcommand{\cO}{\mathcal{O}}

\newcommand{\bZ}{\mathbb{Z}}
\newcommand{\bC}{\mathbb{C}}

\newcommand{\be}{\begin{equation}}
\newcommand{\ee}{\end{equation}}
\newcommand{\bea}{\begin{align}}
\newcommand{\eea}{\end{align}}
\newcommand{\ben}{\begin{align*}}
	\newcommand{\een}{\end{align*}}

\newcommand{\E}{\mathrm{e}}

\DeclareMathOperator{\ch}{ch}

\DeclareMathOperator{\df}{d}

\newtheorem{Example}{Example}
\newtheorem{theorem}{Theorem}[section]
\newtheorem{theorem/definition}{Theorem/Definition}[section]

\newtheorem{proposition}{Proposition}[section]
\newtheorem{lemma}{Lemma}[section]

\newtheorem{corollary}{Corollary}[section]
\newtheorem{Conjecture}{Conjecture}

\newenvironment{Thm*}[2][Theorem]{%
	\par\medskip\noindent\textbf{#1 #2}\itshape%
}{%
	\par\medskip%
}

\newtheorem{cor}{Corollary}[section]
\theoremstyle{remark}

\newtheorem{rmk}[cor]{Remark}

\allowdisplaybreaks[4] 

\definecolor{A}{rgb}{.75,1,.75}

\definecolor{yellow}{rgb}{1,1,0}
\definecolor{orange}{rgb}{1,.7,0}
\definecolor{red}{rgb}{1,0,0}
\definecolor{white}{rgb}{1,1,1}
\definecolor{green}{rgb}{0,1,0}

\begin{document}
	\title[Hilbert schemes and Quasi-Modular Forms]{Hilbert schemes, Chern characters of tangent bundles, and quasimodular forms}

\dedicatory{}


\author{Zhi-Lan Wang}
\address{School of Science, China University of Mining and Technology (Beijing), Beijing, 100083, PR China}
\email{zlwang@cumtb.edu.cn}

\author{Jian Zhou}
{\address{Department of Mathematical Sciences,
Tsinghua University Beijing, China}
\email{jzhou@mail.tsinghua.edu.cn}}

	\begin{abstract}
		We study partition functions involving intersection numbers of a multiplicative class $\Theta$ and Chern characters of the tautological bundles and the tangent bundle on Hilbert schemes of points on surfaces. On $\bC^2$, the complete partition function and its even and odd specializations determine one another by explicit invertible changes of variables involving Bernoulli and Genocchi numbers. For $\Theta=1$, the free energy of the odd partition function is an explicit quadratic form. For $\Theta=c$ or $c_x$, we propose a generalization of Okounkov's conjecture, predicting that correlators involving both tautological and tangent Chern characters are multiple $q$-zeta values. We prove this conjecture for surfaces with numerically trivial canonical divisor and thereby prove Qin's conjecture. For arbitrary surfaces, we prove that the connected correlators are quasimodular when exactly one or two of the tangent Chern characters are odd, while they vanish when three or more are odd.
	\end{abstract}
	
	\maketitle

	\section{Introduction}\label{sec:Intro}
	\subsection{Background}
	Let $S$ be a smooth complex projective surface, and $S^{[n]}$ the Hilbert scheme of $n$ points on $S$. The generating functions of invariants of $S^{[n]}$ have been studied extensively since G\"ottsche's work \cite{Gottsche1990TheBN}:
	\begin{equation}\label{eqn:Gottsche}
	\sum\limits_{n=0}^{\infty}\chi(S^{[n]})q^n=\prod\limits_{k=1}^{\infty}(1-q^k)^{-\chi(S)}=q^{\frac{\chi(S)}{24}}\cdot\eta(q)^{-\chi(S)},
	\end{equation}
	where $\chi$ is the Euler characteristic and $\eta(q)=q^{1/24}\prod\limits_{k=1}^{\infty}(1-q^k)$ denotes the Dedekind eta function, which is a modular form of weight $1/2$.
	
	Okounkov \cite{Okounkov2014HilbertSA} considered the following generating series for line bundles $L_i$ on $S$:
	\begin{equation}\label{eqn:Okounkov}
	\dfrac{\sum\limits_{n=0}^{\infty}q^n\int_{S^{[n]}}\ch_{k_1}(L_1^{[n]})\cdots\ch_{k_N}(L_N^{[n]})\cdot c(TS^{[n]})}{\sum\limits_{n=0}^{\infty}\chi(S^{[n]})q^n},
	\end{equation}
	where $L_i^{[n]}$ is the induced tautological bundle of $L_i$ and $\ch_{k_i}(L_i^{[n]})$ is the $k_i$-th Chern character of $L_i^{[n]}$. These series were conjectured by Okounkov in \cite[Conjecture 2]{Okounkov2014HilbertSA} to be multiple $q$-zeta values, the $q$-analogues of multiple zeta values. In \cite{Qin-AQuick}, Qin proposed a conjecture that adds the hypothesis that the canonical divisor is numerically trivial and predicts the stronger conclusion that the series is quasimodular; since every quasimodular form is a multiple $q$-zeta value, this is compatible with Okounkov's conjecture.
	
	Several special cases of the above conjectures are known, and the relation between intersection numbers of Hilbert schemes and multiple $q$-zeta values or quasimodular forms has been studied in \cite{Qin-Yu2018On, Shen-Qin2020HilbertSO,Alhwaimel-Qin2024Hilbert,Alhwaimel2025Toward}. Recently Qin's conjecture was verified in \cite[Theorem~1.2]{ProofOfQin} using Nakajima operators, and it is also obtained in \cite[Theorem~5.2]{HongMinhMozgovoy2026} independently
	from a quasimodularity theorem for Heisenberg $q$-traces. For any smooth projective surface,
	Mozgovoy \cite[Theorem~0.1]{Mozgovoy2026} proved membership in the
	bi-bracket algebra $\mathcal Z_q$ for the tautological series.
	
	The torus-equivariant case of $\bC^2$, which is analogous to Nekrasov's partition function, has been related to quasimodular forms and multiple $q$-zeta values in \cite{Carlsson2012VertexOA,Zhou2018OnqO,Alhwaimel-Qin2025Equivariant}. In particular, Carlsson \cite{Carlsson2012VertexOA} proves the quasimodular results for $\bC^2$ under the specialization $w_1+w_2=0$.

	We study the additional insertions $\ch_k(TS^{[n]})$ and their effect on the partition functions. On $\bC^2$, the equivariant partition functions obtained from the tangent bundle by retaining all, only the odd, and only the even Chern characters are related to each other by an explicit change of variables involving Bernoulli and Genocchi numbers (Theorem \ref{thm:OddToEven}). On a general surface, the two choices $\Theta=1$ and $\Theta=c$ of the multiplicative class inserted in the integrand lead to theories of a very different nature, one with a quadratic free energy and one related to quasimodular forms. For $\Theta=c$, the mixed correlators are quasimodular when the canonical divisor is numerically trivial, which verifies Qin's conjecture. For an arbitrary surface, the mixed connected correlators are quasimodular with one or two odd tangent Chern character insertions, and vanish with three or more. We now set up the notation needed to state these results precisely.
	
	\subsection{Setup and notations}
	As in \cite{Okounkov2014HilbertSA,Zhou}, we borrow the notation from quantum field theory: partition functions, their logarithms (free energies), and correlators.

	Let $\Theta$ be a multiplicative class, i.e. $\Theta(V)=\prod\limits_{k}\theta(v_k)$ with $\theta$ a power series and $v_k$ the Chern roots of an element $V$ in the $K$-group of a complex manifold. Fix a smooth projective surface $S$. For line bundles $L_1,\ldots, L_p$ and characteristic classes $f_1,\ldots,f_p,f$, we define
	\begin{equation}\label{eqn:bracket}
	\langle f_1^{L_1}\cdots f_p^{L_p}f \rangle_{q,\Theta} =\sum\limits_{n=0}^{\infty} q^n \int_{S^{[n]}}f_1(L_1^{[n]})\cdots f_p(L_p^{[n]})f(TS^{[n]})\Theta(TS^{[n]}).
	\end{equation}
	Its normalization is defined by
	\begin{equation}\label{eqn:Nbracket}
	\langle f_1^{L_1}\cdots f_p^{L_p}f \rangle^{\prime}_{q,\Theta}=\langle f_1^{L_1}\cdots f_p^{L_p}f \rangle_{q,\Theta}\slash \langle 1\rangle_{q,\Theta}.
	\end{equation}
	
	In particular, we consider the case where the characteristic classes are the products of Chern characters, and we consider the partition function for line bundles $L_1,\ldots, L_N$ on $S$:
	\begin{equation}\label{eqn:ZL}
	\begin{split}
	&Z^{L_1,\ldots,L_N}_{q,\Theta}(x_{1,1},x_{1,2},\ldots,x_{N,1},x_{N,2},\ldots,x_1,x_2,\ldots)\\
	=&\left\langle\exp(\sum\limits_{j=1}^{\infty}x_{1,j}\ch_j^{L_1}) \cdots \exp(\sum\limits_{j=1}^{\infty}x_{N,j}\ch_j^{L_N}) \exp(\sum\limits_{j=1}^{\infty}x_j\ch_j)\right\rangle^{\prime}_{q,\Theta},
	\end{split}
	\end{equation}
	where $\{x_{i,j}\}_{j\geq 1}$ are the coupling constants corresponding to $L_i$ for $1\leq i\leq N$, and $\{x_j\}_{j\geq 1}$ are the coupling constants corresponding to the tangent bundle. 
	Taking the logarithm of the partition function gives the free energy \begin{equation*}
	F^{L_1,\ldots,L_N}_{q,\Theta}:=\log Z^{L_1,\ldots,L_N}_{q,\Theta}.
	\end{equation*} 
	
	Note that $\ch_0(TS^{[n]})=2n$. Setting $q=\exp(2x_0)$, we have $q^n=\exp(2nx_0)=\exp(x_0\ch_0(TS^{[n]}))$, so $x_0$ may be regarded as the zeroth coupling constant of $\ch_0$, and $q$ can be absorbed into the integrand. Explicitly, we have
	\begin{equation}\label{eqn:0coupling}
	\begin{split}
	&\left\langle \exp\left(\sum\limits_{k=1}^{\infty}x_k\ch_{k}\right) \right\rangle_{q,\Theta} \\
	=&\sum\limits_{n=0}^{\infty} \exp(2n x_0)\int_{S^{[n]}}\exp\left(\sum\limits_{k=1}^{\infty}x_k\ch_{k}(TS^{[n]})\right) \Theta(TS^{[n]})\\
	=&\sum\limits_{n=0}^{\infty} \int_{S^{[n]}}\exp\left(\sum\limits_{k=0}^{\infty}x_k\ch_{k}(TS^{[n]})\right) \Theta(TS^{[n]}).
	\end{split}
	\end{equation}
	We will pass freely between $q$ and $x_0$.

	For a multi-index $\boldsymbol{k} = (k_1, k_2, \ldots, k_{\ell})$ with $|\boldsymbol{k}|=k_1+\cdots+k_{\ell}$, and a sequence of variables $\{y_j\}_{j\geq 1}$, define
	\[
	\partial^{\boldsymbol{k}}_{\boldsymbol{y}}:=\prod_{i=1}^{{\ell}}\frac{\partial}{\partial y_{k_i}}.
	\]
	That is, we differentiate once with respect to each of $y_{k_1},\ldots,y_{k_d}$, counted with multiplicity.

	Note that the normalized correlators
	\begin{equation}\label{eqn:ZtoCor}
	\begin{split}
	&\left\langle \prod_{i=1}^{N}\prod_{j=1}^{m_{i}}\ch^{L_i}_{n_{i,j}}\prod_{j=1}^{K}\ch_{k_j}\right\rangle^{\prime}_{q,\Theta}\\
	=&\partial^{\boldsymbol{n_1}}_{\boldsymbol{x_1}}\cdots \partial^{\boldsymbol{n_N}}_{\boldsymbol{x_N}}\partial^{\boldsymbol{k}}_{\boldsymbol{x}}Z_{q,\Theta}^{L_1,\ldots,L_N}|_{x_{i,j}=0,x_j=0,1\leq i\leq N,j\geq 1},
	\end{split}
	\end{equation}
	where $\boldsymbol{n_i}=(n_{i,1},\ldots,n_{i,m_i})$ for $1\leq i\leq N$, and $\boldsymbol{k}=(k_1,\ldots,k_K)$. The connected correlators are defined by:
	\begin{equation}\label{eqn:ConCor}
	\begin{split}
		&\left\langle \prod_{i=1}^{N}\prod_{j=1}^{m_{i}}\ch^{L_i}_{n_{i,j}}\prod_{j=1}^{K}\ch_{k_j}\right\rangle^{\prime}_{\mathrm{C},q,\Theta}\\
	=&\partial^{\boldsymbol{n_1}}_{\boldsymbol{x_1}}\cdots \partial^{\boldsymbol{n_N}}_{\boldsymbol{x_N}}\partial^{\boldsymbol{k}}_{\boldsymbol{x}}F_{q,\Theta}^{L_1,\ldots,L_N}|_{x_{i,j}=0,x_j=0,1\leq i\leq N,j\geq 1}.
	\end{split}
	\end{equation}
	It is straightforward to see that the normalized correlators and the connected correlators can be represented by each other:
	\begin{equation}\label{eqn:ConToDis}
	\begin{split}
	&\left\langle \prod_{i=1}^{N}\prod_{j=1}^{m_{i}}\ch^{L_i}_{n_{i,j}}\prod_{j=1}^{K}\ch_{k_j}\right\rangle^{\prime}_{q,\Theta}\\
	=&\sum\limits_{P\in\Pi}\prod_{S\in P}\corr{\prod_{i=1}^{N}\prod_{j\in S\cap I_i}\ch_{n_{i,j}}^{L_{i}}\prod_{j\in S\cap J}\ch_{k_{j}}}^{\prime}_{\mathrm{C},q,\Theta},
	\end{split}
	\end{equation} 
	\begin{equation}\label{eqn:DisToCon}
	\begin{split}
	&\left\langle \prod_{i=1}^{N}\prod_{j=1}^{m_{i}}\ch^{L_i}_{n_{i,j}}\prod_{j=1}^{K}\ch_{k_j}\right\rangle^{\prime}_{\mathrm{C},q,\Theta}\\
	=&\sum\limits_{P\in\Pi}(-1)^{|P|-1}(|P|-1)!\prod_{S\in P}\corr{\prod_{i=1}^{N}\prod_{j\in S\cap I_i}\ch_{n_{i,j}}^{L_{i}}\prod_{j\in S\cap J}\ch_{k_{j}}}^{\prime}_{q,\Theta},
	\end{split}
	\end{equation} 
	where $I_i=\{1,\ldots,m_i\}$, $J=\{1,\ldots, K\}$, $\Pi$ is the set of ways of dividing the set $I_1\sqcup\cdots\sqcup I_N \sqcup J$ into non-empty, disjoint subsets.

	We consider the equivariant version of $\bC^2$ with the standard 2-dimensional torus action:
	\begin{equation}\label{eqn:bracketEquiv}
	\begin{split}
	&\langle f_1^{L_1}\cdots f_N^{L_N}f \rangle^{T}_{q,\Theta,w_1,w_2}\\
	=&\sum\limits_{n=0}^{\infty} q^n \int^T_{(\bC^2)^{[n]}}f_1^T(L_1^{[n]})\cdots f_N^T(L_N^{[n]})f^T(T(\bC^2)^{[n]})\Theta^T(T(\bC^2)^{[n]}),
	\end{split}
	\end{equation}
	and
	\begin{equation}\label{eqn:NbracketEquiv}
	\langle f_1^{L_1}\cdots f_N^{L_N}f \rangle^{\prime,T}_{q,\Theta,w_1,w_2}=\langle f_1^{L_1}\cdots f_N^{L_N}f \rangle^T_{q,\Theta,w_1,w_2}\slash \langle 1\rangle ^T_{q,\Theta,w_1,w_2},
	\end{equation}
	where $L_i$ is the line bundle $\mathcal{O}_{\bC^2}$ on $\bC^2$ but with a torus action, i.e. $L_i$ is an equivariant line bundle on $\bC^2$. Here, we use the superscript $T$ to indicate that this is the torus-equivariant version. We can also define the partition function
	$Z^{T,L_1,\ldots,L_N}_{q,\Theta,w_1,w_2},$ 
	the free energy 
	$F^{T,L_1,\ldots,L_N}_{q,\Theta,w_1,w_2},$ 
	and the connected correlators. When there is no $L_i$, we simply write $Z^{T}_{q,\Theta,w_1,w_2}$, $F^{T}_{q,\Theta,w_1,w_2}$, and $\langle \cdot \rangle^{\prime,T}_{q,\Theta,w_1,w_2}$ for the corresponding objects. The roles of $w_1$, $w_2$, and of the equivariant cohomology used below are explained in Section~ \ref{sec:universal}. 

	It remains to fix the algebras in which the answers below take values. Let $\mathbf{qMZV}$ be Okounkov's algebra of multiple $q$-zeta values, and let $\mathbf{QM}$ be the algebra of quasimodular forms. Both are graded by their weight filtrations. Let $\mathcal{Z}_q$ be the bi-bracket algebra. We have
	\[
	\mathbf{QM}\subsetneq \mathbf{qMZV}\subsetneq \mathcal{Z}_q.
	\]
	Quasimodular forms are reviewed in Section~\ref{sec:partitions}. Since $\mathbf{qMZV}$ and $\mathcal{Z}_q$ only appear in the statement of Conjecture~\ref{conj::generalOkounkov} and Remark~\ref{rmk:Mozgovoy}, we do not elaborate on them in this paper. We refer to \cite{Okounkov2014HilbertSA,Mozgovoy2026} for their definitions.

	\subsection{Main results}
	The equivariant statements below concern $\bC^2$. To transfer them to $S$, we use the equivariant version of the universal formulas on Hilbert schemes (Theorem \ref{thm:equivEGL}). The same technique is used in \cite{Wan-Zho,Wang-Zhou}. In this paper, we relate the complete partition function and its odd and even restrictions. We also consider the special cases of $\Theta=1$ and $\Theta=c$ or $c_x$, where $c_x$ is the Chern polynomial. Okounkov's and Qin's conjectures are stated here in the framework $\Theta=c$.

	When we are only concerned with $\{x_i\}$, we omit $\{x_{i,j}\}$ for simplicity of notation. We call a partition function that depends only on odd (or, respectively, even) coupling constants $\{x_{2j+1}\}_{j\geq 0}$ an odd (or, respectively, even) partition function. Sometimes, to emphasize that a partition function depends on all coupling constants $\{x_{j}\}_{j\geq 1}$, we refer to it as a complete partition function. The following three parts of the theorem say that the complete partition function is determined by the even one, the odd and even ones determine each other, and the odd one determines the complete one.

	\begin{theorem}\label{thm:OddToEven}
		Let $B_{2n}$ and $G_{2n}$ denote the $2n$-th Bernoulli number and the Genocchi number respectively, and let $w=-(w_1+w_2)$. For any line bundles $L_1,\ldots,L_N$ on $\bC^2$, the following statements hold.

		(a) The complete equivariant partition function can be expressed in terms of the even equivariant partition function
		by the following explicit formula:
		\begin{equation}\label{eqn:compToEven}
		\begin{split}
		&Z^{T,L_1,\ldots,L_N}_{q,\Theta,w_1,w_2}(x_1,x_2,x_3,\ldots)\\
		=&\dfrac{\langle 1\rangle^T_{q\exp(2y_0),\Theta,w_1,w_2}}{\langle 1\rangle^T_{q,\Theta,w_1,w_2}}\cdot 
		Z^{T,L_1,\ldots,L_N}_{q\exp(2y_0),\Theta,w_1,w_2}(0,x_2+y_{2},0,x_4+y_{4},\ldots),
		\end{split}
		\end{equation}
		where $\{y_{2j}\}_{j\geq 0}$ is given by:
		\be y_{2j}=-\sum\limits_{i=0}^{\infty}\dfrac{G_{2i+2}}{(2i+2)!}w^{2i+1} x_{2(j+i)+1}. \ee \label{eqn:y2k-x2i+1} 
		
		(b) The odd and even equivariant partition functions are related to each other
		by the following explicit formulas:
		\begin{equation}\label{eqn:oddToEven}
		\begin{split}
		&Z^{T,L_1,\ldots,L_N}_{q,\Theta,w_1,w_2}(x_1,0,x_3,\ldots)\\
		=&\dfrac{\langle 1\rangle^T_{q\exp(2y_0),\Theta,w_1,w_2}}{\langle 1\rangle^T_{q,\Theta,w_1,w_2}}\cdot 
		Z^{T,L_1,\ldots,L_N}_{q\exp(2y_0),\Theta,w_1,w_2}(0,y_{2},0,y_{4},\ldots),
		\end{split}
		\end{equation}
		where $\{x_{2j+1}\}_{j\geq 0}$ and $\{y_{2j}\}_{j\geq 0}$ are related by a linear coordinate transformation:
		\begin{align}
		y_{2j}&=-\sum\limits_{i=0}^{\infty}\dfrac{G_{2i+2}}{(2i+2)!}w^{2i+1}x_{2(j+i)+1}, \label{eqn:y-in-x}\\
		x_{2j+1}&=\sum\limits_{i=0}^{\infty}\dfrac{2B_{2i}}{(2i)! }w^{2i-1}y_{2(j+i)}. \label{eqn:x-in-y}
		\end{align}
		
		(c) The complete equivariant partition function can be expressed in terms of the odd equivariant partition function
		by the following explicit formula:
		\begin{equation}\label{eqn:CompToOdd}
		\begin{split}
		&Z^{T,L_1,\ldots,L_N}_{q,\Theta,w_1,w_2}(x_1,x_2,x_3,\ldots)\\
		=&\dfrac{\langle 1\rangle^T_{q\exp(2y_0),\Theta,w_1,w_2}}{\langle 1\rangle^T_{q,\Theta,w_1,w_2}}\cdot 
		Z^{T,L_1,\ldots,L_N}_{q \exp(2y_0),\Theta,w_1,w_2}(x_1+z_1,0,x_3+z_3,0,\ldots),
		\end{split}
		\end{equation}
		where
		\begin{align}
		y_{0}&=-\sum\limits_{i=0}^{\infty}\dfrac{G_{2i+2}}{(2i+2)!}w^{2i+1} x_{2i-1}, \label{eqn:y0-in-x}\\
		z_{1}&=\sum\limits_{i=1}^{\infty}\dfrac{2B_{2i}}{(2i)! }w^{2i-1}x_{2i}, \label{eqn:z1-in-x}\\
		z_{2j+1}&=\sum\limits_{i=0}^{\infty}\dfrac{2B_{2i}}{(2i)! }w^{2i-1}x_{2(j+i)}, \label{eqn:z-in-x}
		\end{align}
		for $j\geq 1$.
	\end{theorem}
	
	Theorem \ref{thm:OddToEven} establishes the relationship between the complete, the odd, and the even equivariant partition functions through a formal coordinate transformation, in which the Bernoulli numbers and the Genocchi numbers appear. The Genocchi numbers are linked to the Bernoulli numbers by the relation $G_{2k}=2(1-2^{2k})B_{2k}$. Additional details on Genocchi numbers will be provided in Appendix \ref{app:Gen}. The Bernoulli and Genocchi numbers have appeared in various fields of mathematics, including number theory, combinatorics, analysis, and mathematical physics. For example, Bernoulli numbers are related to the Euler characteristic of the moduli space of smooth curves of genus $g$ with $n$ marked points via the Harer-Zagier theorem \cite{Harer-Zagier}. Theorem \ref{thm:OddToEven} gives a new occurrence of Bernoulli/Genocchi numbers in the geometry of Hilbert schemes.
	
	The fact that a coordinate transformation relates the odd and even equivariant partition functions suggests that these two cases may have the same computational complexity. However, when it comes to the nonequivariant cases, the odd partition function has a simple structure, while the even partition function lacks such a property. Theorem \ref{thm:degree} and Theorem \ref{thm:ChernCharOdd} below describe this situation.

	\begin{theorem}\label{thm:degree}
		For every multiplicative class $\Theta$, there exist power series $H_1$, $H_2$, $H_{3,i}\ (1\leq i\leq N)$, and $H_{4,i,j}\ (1\leq i\leq j\leq N)$ in variables $\{x_{i,j}\}_{1\leq i\leq N,j\geq 1}$ and $\{x_i\}_{i\geq 1}$, whose coefficients are elements of $\bQ[[q]]$, all without constant terms and independent of $S$, such that for every smooth projective surface $S$ and every $N$-tuple of line bundles $L_1,\ldots,L_N$ on $S$,
		\begin{equation}\label{eqn:degree}
		\begin{split}
			&Z^{L_1,\ldots,L_N}_{q,\Theta}\\
			=&\exp\Bigl(c_1^2(TS)H_1+c_2(TS)H_2\\
			&+c_1(TS)\sum_{i=1}^N c_1(L_i)H_{3,i}
			+\sum_{1\leq i\leq j\leq N}c_1(L_i)c_1(L_j)H_{4,i,j}\Bigr).
		\end{split}
		\end{equation}
		Moreover, in each term of $H_1$, the total degree in the odd coupling constants is at most 2, in each term of $H_{3,i}$ it is at most 1, and in each term of $H_2$ or $H_{4,i,j}$ it is 0.
	\end{theorem}
	
	Here, for simplicity, we omit the integral $\int_S$ and instead use $c_1^2(TS)$ to denote the intersection numbers, and we use this notation throughout this article without ambiguity. For the equivariant integral, we use a similar notation. 
	
	In the following theorem we only consider the odd Chern characters of the tangent bundle and show that the free energy is a quadratic form.
	\begin{theorem}\label{thm:ChernCharOdd}
		For every multiplicative class $\Theta$, when $x_2=x_4=\cdots=0$,
		\begin{equation}\label{eqn:ChernCharOdd}
		\begin{split}
		&F_{q,\Theta}(x_1,0,x_3,0,\ldots)\\
		=&\sum\limits_{i=1}^{\infty}x_{2i+1}\langle \ch_{2i+1}\rangle^{\prime}_{\mathrm{C},q,\Theta}+\dfrac{1}{2}\sum\limits_{i,j=1}^{\infty}x_{2i+1}x_{2j+1}\langle \ch_{2i+1}\ch_{2j+1}\rangle^{\prime}_{\mathrm{C},q,\Theta}.
		\end{split}
		\end{equation}
	\end{theorem}
	
	We now turn to particular cases with special $\Theta$: $\Theta=1$, and $\Theta=c$ or $c_x$. The behavior of $Z_{q,\Theta}$ in these cases is quite different. For $\Theta=1$ the free energy is a quadratic form in odd coupling constants, while for $\Theta=c$ or $c_x$ the free energy is related to quasimodular forms.
	
	\paragraph{Case $\Theta=1$.}
	
	In this case, we compute the generating series of pure Chern character numbers of $TS^{[n]}$. 
	When we consider only the odd Chern characters of the tangent bundle,
	the generating series becomes surprisingly simple.
	
	\begin{theorem}\label{thm:ChernCharOdd0}
		When $\Theta=1$ and $x_2=x_4=\cdots=0$,
		\begin{equation}\label{eqn:CherncharOdd0}
		\begin{split}
		Z_{q,1}(x_1,0,x_3,0,\ldots)
		=\exp\left(\dfrac12 \sum\limits_{i,j\geq 1}A_{i,j}x_{2i-1}x_{2j-1}q^{i+j-1}\right),
		\end{split}
		\end{equation}
		where $A_{i,j}=\displaystyle\int_{S^{[i+j-1]}}\ch_{2i-1}(TS^{[i+j-1]})\ch_{2j-1}(TS^{[i+j-1]})$. Moreover, $A_{i,j}=B_{i,j}c_1^2(TS) $ with constants $B_{i,j}$ independent of $S$, which can be determined when $c_1^2(TS)\neq 0$.
	\end{theorem}
	We also provide a conjectural closed formula for this generating series in Conjecture \ref{conj:positiveDefinite} in Section \ref{subsec:ChernChar}, which implies that the free energy in this case is a positive quadratic form.

	\paragraph{Case $\Theta=c$ or $c_x$.}
	
	This is the setting of Okounkov's conjecture \cite[Conjecture 2]{Okounkov2014HilbertSA} for $\Theta=c$, which states that the normalized correlator
	$\corr{\ch_{k_1}^{L_1}\cdots\ch_{k_N}^{L_N}}_{q,c}^{\prime}$ is a multiple $q$-zeta value of weight at most $\sum\limits_{i=1}^{N}(k_i+2)$. Qin's conjecture \cite{Qin-AQuick} predicts the quasimodularity when the canonical divisor is numerically trivial. Theorem \ref{thm:EquivQin} below verifies the latter in a stronger form, allowing Chern characters of the tangent bundle in addition to those of the tautological bundles. Only even Chern characters of the tangent bundle contribute, since the odd ones vanish when $w_1+w_2=0$ and give zero intersection numbers on a surface with numerically trivial canonical divisor.

	\begin{theorem}\label{thm:EquivQin}
	For equivariant line bundles $L_1,\ldots, L_N$ on $\bC^2$, the free energy
		\begin{equation*}
		F^{T,L_1,\ldots,L_N}_{q,c_x,-\hbar,\hbar}
		\in \hbar^{-2}\mathbf{QM}[[x,x_{i,j},x_k]]_{1\leq i\leq N,j,k\geq 1}.
		\end{equation*}
		Moreover, the weight of $\corr{\prod\limits_{i=1}^{N}\prod\limits_{j=1}^{m_{i}}\ch^{L_i}_{n_{i,j}}\prod\limits_{j=1}^{K}\ch_{2m_j}}_{\mathrm{C},q,c_x,w_1,w_2}^{\prime,T}$ is at most $\sum\limits_{i=1}^{N}\sum\limits_{j=1}^{m_i}(n_{i,j}+2)+\sum\limits_{j=1}^{K}(2m_j+2).$
	\end{theorem}
	Here we use the Chern polynomial $c_x$ to keep track of the Chern classes of different degrees. Theorem~\ref{thm:Qin} below is the nonequivariant case. Qin's conjecture is its special case $x_k=0 \ (k\geq1)$.
	\begin{theorem}\label{thm:Qin}
	Let $S$ be a smooth projective surface with numerically trivial canonical divisor. For line bundles $L_1,\ldots, L_N$ on $S$,
	\begin{equation*}
		F^{L_1,\ldots,L_N}_{q,c}
		\in \mathbf{QM}[[x_{i,j},x_k]]_{1\leq i\leq N,j,k\geq 1}.
		\end{equation*}
		Moreover, the weight of \[\corr{\prod\limits_{i=1}^{N}\prod\limits_{j=1}^{m_{i}}\ch^{L_i}_{n_{i,j}}\prod\limits_{j=1}^{K}\ch_{2m_j}}^{\prime}_{q,c}\] is at most $\sum\limits_{i=1}^{N}\sum\limits_{j=1}^{m_i}(n_{i,j}+2)+\sum\limits_{j=1}^{K}(2m_j+2).$
	\end{theorem}

	Theorem~\ref{thm:Qin} assumes that the canonical divisor is numerically trivial, and as its equivariant analogue, Theorem~\ref{thm:EquivQin} assumes that $w_1+w_2=0$. Without either assumption, quasimodularity fails in general. However, it survives in some cases for general surfaces, and all the cases known to us involve the tangent bundle.
	\begin{theorem}\label{thm:equivQuasi1}
		Let $\boldsymbol n=(\boldsymbol n_1,\ldots,\boldsymbol n_N)$ with $\boldsymbol n_i=(n_{i,1},\ldots,n_{i,m_i})$, let $\boldsymbol k=(k_1,\ldots,k_K)$, and set
		\begin{equation}\label{eqn:d_nk}
		d_{\boldsymbol n,\boldsymbol k}=\sum_{i=1}^{N}\sum_{j=1}^{m_i}n_{i,j}+\sum_{j=1}^{K}2\lfloor k_j/2\rfloor+2.
		\end{equation}
		For equivariant line bundles $L_1,\ldots, L_N$ on $\bC^2$,  the connected correlator \[\corr{\prod\limits_{i=1}^{N}\prod\limits_{j=1}^{m_{i}}\ch^{L_i}_{n_{i,j}}\prod\limits_{j=1}^{K}\ch_{k_j}}_{\mathrm{C},q,c_x,w_1,w_2}^{\prime,T}\] is a polynomial in $x$ of degree at most $d_{\boldsymbol n,\boldsymbol k}$ whose coefficients of $x^{d_{\boldsymbol n,\boldsymbol k}}$ and $x^{d_{\boldsymbol n,\boldsymbol k}-1}$ are quasimodular of weight at most $d_{\boldsymbol n,\boldsymbol k}+2\sum\limits_{i=1}^{N}m_i+2K-2$.

		When $N=0$ only the tangent bundle occurs, and quasimodularity holds for more powers of $x$. For a single index $k$ we write $d_k=2\lfloor k/2\rfloor+2$, so that $d_k$ is the value of $d_{\boldsymbol n,\boldsymbol k}$ at $N=0$, $K=1$.
		
		(a) If $K=1$, the constant term of $\corr{\ch_k}^{\prime,T}_{\mathrm{C},q,c_x,w_1,w_2}$ is quasimodular of weight at most $d_k$.
			
		(b) If $K=1$ and $k\leq5$, the entire correlator $\corr{\ch_k}^{\prime,T}_{\mathrm{C},q,c_x,w_1,w_2}$ is quasimodular of weight at most $d_k$. Moreover, it is a linear combination of $\Phi_{r,s}(q)$ with $r+s$ odd and $r+s\leq d_k-1$.
			
		(c) If $K\geq1$ and $k_1=\cdots=k_K=1$, then $\corr{\ch_1^K}^{\prime,T}_{\mathrm{C},q,c_x,w_1,w_2}$ is quasimodular of weight at most $2K$. Moreover, we have
			\[
			\corr{\ch_1^K}^{\prime,T}_{\mathrm{C},q,c_x,w_1,w_2}
			=(c_1^T(T\bC^2))^Kc_x^T(T\bC^2)\Phi_{K-1,K}(q).
			\]
		\end{theorem}

		\begin{cor}\label{cor:equivQuasi1}
		Let the notation and assumptions be as in Theorem~\ref{thm:equivQuasi1}. The coefficient of $x^r$ in $\corr{\prod\limits_{i=1}^{N}\prod\limits_{j=1}^{m_{i}}\ch^{L_i}_{n_{i,j}}\prod\limits_{j=1}^{K}\ch_{k_j}\ch_1^R}_{\mathrm{C},q,c_x,w_1,w_2}^{\prime,T}$ is quasimodular of weight at most $d_{\boldsymbol{n},\boldsymbol{k}}+2\sum\limits_{i=1}^{N}m_i+2K+2R-2$ for $r=d_{\boldsymbol{n},\boldsymbol{k}}-1$ and $r=d_{\boldsymbol{n},\boldsymbol{k}}$.

		When $N=0$ only the tangent bundle occurs, and quasimodularity holds for more powers of $x$. For a single index $k$ we write $d_k=2\lfloor k/2\rfloor+2$, so that $d_k$ is the value of $d_{\boldsymbol n,\boldsymbol k}$ at $N=0$, $K=1$.
		
		(a) If $K=1$, the constant term of $\corr{\ch_1^R\ch_k}^{\prime,T}_{\mathrm{C},q,c_x,w_1,w_2}$ is quasimodular of weight at most $d_k+2R$.
			
		(b) If $K=1$ and $k\leq5$, the entire correlator $\corr{\ch_1^R\ch_k}^{\prime,T}_{\mathrm{C},q,c_x,w_1,w_2}$ is quasimodular of weight at most $d_k+2R$. Moreover, it is a linear combination of $\Phi_{r,s}(q)$ with $r+s$ odd and $r+s\leq d_k+2R-1$.
		\end{cor}

	The nonequivariant version of Theorem \ref{thm:equivQuasi1} and Corollary \ref{cor:equivQuasi1} implies the following theorem:
	\begin{theorem}\label{thm:quasi}
		Let $S$ be any smooth projective surface. Then the connected correlator $\corr{\prod\limits_{i=1}^{N}\prod\limits_{j=1}^{m_{i}}\ch^{L_i}_{n_{i,j}}\prod\limits_{j=1}^{K}\ch_{k_j}}_{\mathrm{C},q,c}^{\prime}$ is quasimodular of weight at most $d_{\boldsymbol{n},\boldsymbol{k}}+2\sum\limits_{i=1}^{N}m_i+2K-2$ whenever exactly one or two of the $k_j$ are odd, and this correlator vanishes if more than two of the $k_j$ are odd.
		
		Moreover, for $k\leq 5$ and $R\geq 0$, $\corr{\ch_1^R\ch_k}_{\mathrm{C},q,c}^{\prime}$ can be expressed as a linear combination of $\Phi_{r,s}(q)$ with $r+s$ odd and $r+s\leq d_k+2R-1$, and it vanishes if $R\geq 3$. In particular, we have
		\[\corr{\ch_1}_{\mathrm{C},q,c}^{\prime}=c_1^2(TS)\Phi_{0,1}(q),\quad \corr{\ch_1^2}_{\mathrm{C},q,c}^{\prime}=c_1^2(TS)\Phi_{1,2}(q).\]
	\end{theorem}
	This is very different from the tautological case, where even $\corr{\ch_1^L}_{q,c}^{\prime}$ or $\corr{\ch_2^L}_{q,c}^{\prime}$ is not quasimodular in general \cite{Alhwaimel-Qin2024Hilbert}.

	Now we have considered two extreme cases, either $K_S$ is numerically trivial and tautological classes are allowed, or $K_S$ is arbitrary but the tangent bundle must occur. We expect a uniform statement without such restrictions:
	\begin{Conjecture}\label{conj::generalOkounkov}
	(a) For equivariant line bundles $L_1,\ldots, L_N$ on $\bC^2$, the free energy
		\begin{equation*}
		F^{T,L_1,\ldots,L_N}_{q,c_x,w_1,w_2}
		\in (w_1w_2)^{-1}\mathbf{qMZV}[[w_1+w_2,w_1w_2,x,x_{i,j},x_k]]_{1\leq i\leq N,j,k\geq 1}.
		\end{equation*}

	(b) For line bundles $L_1,\ldots, L_N$ on $S$, 
	\begin{equation*}
		F^{L_1,\ldots,L_N}_{q,c}
		\in \mathbf{qMZV}[[x_{i,j},x_k]]_{1\leq i\leq N,j,k\geq 1}.
		\end{equation*}

		Moreover, the weights of \[\corr{\prod\limits_{i=1}^{N}\prod\limits_{j=1}^{m_{i}}\ch^{L_i}_{n_{i,j}}\prod\limits_{j=1}^{K}\ch_{k_j}}^{\prime}_{q,c_x,w_1,w_2},\] and \[\corr{\prod\limits_{i=1}^{N}\prod\limits_{j=1}^{m_{i}}\ch^{L_i}_{n_{i,j}}\prod\limits_{j=1}^{K}\ch_{k_j}}^{\prime}_{q,c}\] are at most \[\sum\limits_{i=1}^{N}\sum\limits_{j=1}^{m_i}(n_{i,j}+2)+\sum\limits_{j=1}^{K}(2\lfloor k_j\slash 2 \rfloor +2).\]
	\end{Conjecture}

	\begin{rmk}\label{rmk:Mozgovoy}
	Applying Grothendieck--Riemann--Roch and the K\"unneth decomposition to the tangent-bundle formula of \cite[Proposition~2.2]{Ell-Got-Leh}, each $\ch_k(TS^{[n]})$ can be expressed as a polynomial in the Li--Qin--Wang classes $G_j(a,n)$. Together with the quasi-modularity results of \cite[Theorem~4.12 and Section~5.1]{HongMinhMozgovoy2026}, this gives an alternative proof of Theorem~\ref{thm:Qin}. The same reduction together with Mozgovoy's theorem on tautological $q$-traces \cite[Theorem~7.3]{Mozgovoy2026} yields
	\[F_{q,c,w_1,w_2}^{L_1,\ldots,L_N}\in \mathcal{Z}_q[[x_{i,j},x_k]]_{1\leq i\leq N,\;j,k\geq 1}\]
	for every smooth projective surface $S$.
	\end{rmk}

\begin{figure}[h]
\centering
\begin{tikzpicture}[
  thmbox/.style={draw, rounded corners=2pt, align=center,
                 font=\footnotesize, inner sep=3pt,
                 minimum height=0.8cm, text width=2.5cm},
  bar/.style={draw, fill=black!8, rounded corners=2pt, align=center,
              font=\footnotesize, inner sep=3pt, minimum height=0.7cm,
              text width=10.4cm},
  conjbox/.style={thmbox, dashed}
]

\node[thmbox] (O)   at (-4.0,0) {Odd/even\\ (Thm.~\ref{thm:OddToEven})};
\node[thmbox] (Qe)  at (0,0)    {Equivariant Qin\\ (Thm.~\ref{thm:EquivQin})};
\node[thmbox] (QMe) at (4.0,0)  {$\Theta=c_x$, tangent only\\ (Thm.~\ref{thm:equivQuasi1} Cor.\ref{cor:equivQuasi1})};

\node[bar] (E) at (0,-2.0) {Universal formulas (Thm.~\ref{thm:equivEGL})};

\node[thmbox] (D)   at (-4.0,-4.0) {Degree structure\\ (Thm.~\ref{thm:degree})};
\node[thmbox] (Qin) at (0,-4.0)    {Qin\\ (Thm.~\ref{thm:Qin})};
\node[thmbox] (QM)  at (4.0,-4.0)  {Nonequivariant\\ (Thm.~\ref{thm:quasi})};

\node[thmbox] (C)  at (-4.0,-5.8) {Odd part\\ (Thm.~\ref{thm:ChernCharOdd})};
\node[thmbox] (C0) at (-4.0,-7.6) {$\Theta=1$, tangent only\\ (Thm.~\ref{thm:ChernCharOdd0})};

\node[conjbox] (Conj) at (2.0,-6.2) {Generalized Conjecture\\ (Conj. \ref{conj::generalOkounkov})};

\draw (O)   -- (O   |- E.north);
\draw (Qe)  -- (Qe  |- E.north);
\draw (QMe) -- (QMe |- E.north);

\draw[->] (D   |- E.south) -- (D);
\draw[->] (Qin |- E.south) -- (Qin);
\draw[->] (QM  |- E.south) -- (QM);

\draw[->] (D) -- (C);
\draw[->] (C) -- (C0);

\draw[->, dashed] (Qin) -- (Conj);
\draw[->, dashed] (QM)  -- (Conj);
\end{tikzpicture}
\caption{Logical dependence of the results. }
\label{fig:logic}
\end{figure}
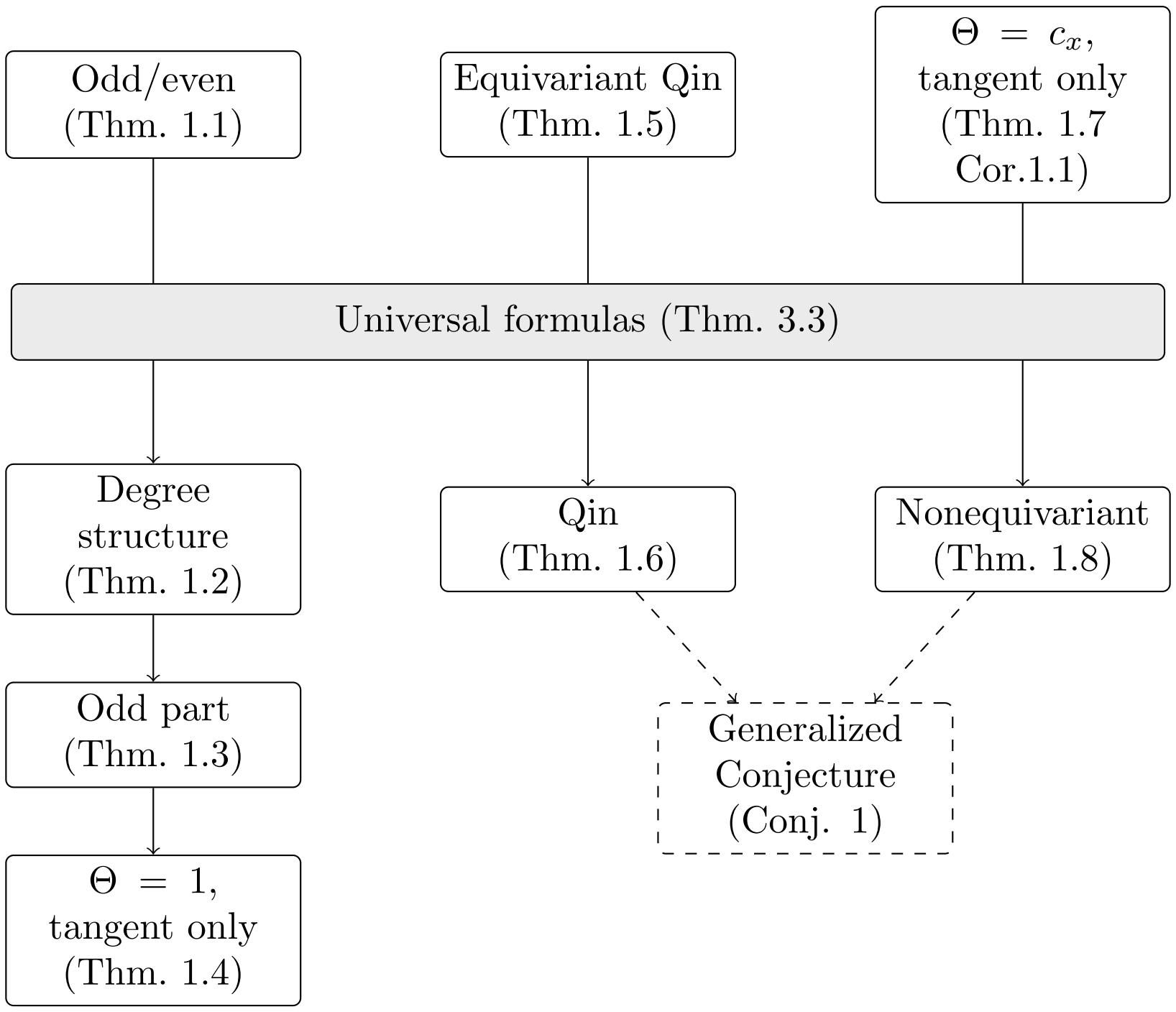

In summary, the logical dependence of our results is shown in Figure~\ref{fig:logic}.

The three equivariant theorems in the
top row are proved independently. Each one, together with the universal formulas
(Theorem~\ref{thm:equivEGL}), yields the nonequivariant result below it; the
corresponding passage is drawn as a vertical line through the grey bar. Dashed
arrows indicate that the conjecture generalizes the results they point from.

	\subsection{Organization of the paper}
	The paper is organized as follows. In Section \ref{sec:partitions} we recall some basic facts on partitions and quasimodular forms, along with their connections. In Section \ref{sec:universal}, we review equivariant cohomology and build the equivariant version of universal formulas on Hilbert schemes of points on surfaces. In Section \ref{sec:proof} we prove Theorem \ref{thm:OddToEven}, Theorem \ref{thm:degree}, and Theorem \ref{thm:ChernCharOdd}. In Section \ref{sec:ChernChar}, we verify Theorem \ref{thm:ChernCharOdd0} and present some consequences. In Section \ref{sec:quasimodular} we study the relationship between quasimodular forms and Chern numbers, and prove Theorem~\ref{thm:EquivQin}, Theorem~\ref{thm:Qin}, Theorem~\ref{thm:equivQuasi1} and Theorem~\ref{thm:quasi}. In Appendix \ref{app:Gen} we present a brief introduction to Genocchi numbers. In Appendix~\ref{app:deconv} we review convolutions and cross-correlations of sequences. In Appendix~\ref{app:integer} we establish a combinatorial theorem which leads to Proposition~\ref{prop:integer}. In Appendix~\ref{app:Hypo} we provide a list of the quasimodularity of certain Chern numbers.

	\section{Partitions and Quasimodular Forms}\label{sec:partitions}
	In this section, we review the connection between partitions and quasimodular forms.
	
	\subsection{Partitions}
	A partition $\mu$ of a positive integer $n$ is a finite nonincreasing sequence of positive integers $\mu_1\geq\mu_2\geq\cdots\geq\mu_{\ell}>0$ such that $|\mu|=\mu_1+\mu_2+\cdots=n$. We call $n=|\mu|$ the weight of $\mu$ and write $\mu\vdash n$. The set of all partitions is denoted by $\mathcal{P}$. Note that we also allow the empty partition $\emptyset$, with $|\emptyset|=0$. 
	
	A partition $\mu$ can be represented by its Young diagram. Throughout the paper, we identify a partition with its Young diagram. We recall the following definitions.
	
	1. The conjugate $\mu^t$ of $\mu$ is obtained by transposing the Young diagram.
	
	2. For a box $s=(i,j)\in \mu$, its arm, leg, coarm and coleg lengths are defined by
	\begin{align*}
	a_{\mu}(s) & = \mu_i - j, &l_{\mu}(s) & = \mu^t_j - i,\\
	a_{\mu}^{\prime}(s) & = j-1, & l_{\mu}^{\prime}(s) & = i -1.
	\end{align*}
	The hook length and content of $s$ are defined by $h_{\mu}(s)=a_{\mu}(s)+l_{\mu}(s)+1$ and $c_{\mu}(s)=a_{\mu}^{\prime}(s)-l_{\mu}^{\prime}(s)$, respectively.
	The subscript $\mu$ may be omitted when there is no ambiguity.
	
	3. Suppose $\mu$ has $k$ boxes on its main diagonal. For $i=1,\ldots,k$, let 
	\[
	m_i=a_{\mu}((i,i))=\mu_i-i,\qquad n_i=l_{\mu}((i,i))=\mu^t_i-i.
	\] 
	These numbers satisfy 
	\[
	m_1>\cdots>m_k\geq 0, \qquad n_1>\cdots>n_k\geq 0
	\] 
	and completely determine $\mu$. 
	In Frobenius notation, $\mu$ is written as $(m_1,\ldots,m_k\mid n_1,\ldots,n_k)$.

	\subsection{Quasimodular forms}\label{subsec:quasi}
	Quasimodular forms are a generalization of modular forms that plays an important role in number theory and mathematical physics. 
	The concept first emerged in Dijkgraaf's study of mirror symmetry and elliptic curves \cite{Dijkgraaf1995mirror}, 
	where quasimodular forms appeared in the generating functions of Gromov-Witten invariants. 
	The formal mathematical theory of quasimodular forms was introduced and developed by Kaneko and Zagier in \cite{Kaneko-Zagier1995generalized}. 
	We refer to \cite{Zagier2008Elliptic} for an introduction to the theory of quasimodular forms. 
	Here we give a working definition of quasimodular forms: A quasimodular form is a polynomial in $E_2$, $E_4$, $E_6$,
	where
	\begin{align*}
	& E_2 = 1 -24 \sum_{n=1}^\infty \frac{nq^n}{1-q^n}, \\
	& E_4 = 1 + 240 \sum_{n=1}^\infty \frac{n^3q^n}{1-q^n}, \\
	& E_6 = 1- 504 \sum_{n=1}^\infty \frac{n^5q^n}{1-q^n}.
	\end{align*}
	The ring of quasimodular forms is $\mathbf{QM}=\bQ[E_2,E_4,E_6]$. We assign weight $k$ to $E_k$.
	
	The idea of quasimodular forms can be traced back to Ramanujan's work \cite{Ram}. 
	He defined
	\begin{equation}\label{eqn:Phi}
	\Phi_{r,s}(q)=\sum\limits_{m=1}^{\infty}\sum\limits_{n=1}^{\infty}m^rn^sq^{mn},
	\end{equation}
	so that $\Phi_{r,s}(q)=\Phi_{s,r}(q)$.
	Note
	\begin{align}
	& E_2 = 1 -24 \sum_{n=1}^\infty \frac{nq^n}{1-q^n}=1-24\Phi_{0,1}(q), 	\label{eqn:E2}\\
	& E_4 = 1 + 240 \sum_{n=1}^\infty \frac{n^3q^n}{1-q^n}=1+240\Phi_{0,3}(q), \label{eqn:E4}\\
	& E_6 = 1- 504 \sum_{n=1}^\infty \frac{n^5q^n}{1-q^n}=1-504\Phi_{0,5}(q),
	\end{align}
	hence $\mathbf{QM}=\bQ[\Phi_{0,1},\Phi_{0,3},\Phi_{0,5}]$.
	Let $D$ be the differential operator $D=q\dfrac{\df}{\df q}$. Ramanujan proved that
	\begin{align}
	& DE_2 = -24\Phi_{1,2}(q)=\dfrac{E_2^2-E_4}{12}, 	\label{eqn:DE2}\\
	&  DE_4 = 240\Phi_{1,4}(q)=\dfrac{E_2E_4-E_6}{3}, \\
	&  DE_6 = -504\Phi_{1,6}(q)=\dfrac{E_2E_6-E_4^2}{2}.
	\end{align}
	Therefore, it is easy to see that a quasimodular form under the differential $D$ is still a quasimodular form.
	Ramanujan also showed that $\Phi_{r,s}(q)$ is a polynomial in $E_2$, $E_4$, and $E_6$ when $s-r$ is odd, 
	and hence $\Phi_{r,s}(q)$ is a quasimodular form of weight $r+s+1$ for any nonnegative integers $r$ and $s$ with $s-r$ odd. 
	
	Ramanujan listed $\Phi_{r,s}(q)$ expressed as polynomials of $E_2$, $E_4$ and $E_6$ for small $r$ and $s$ in Table I–III in \cite{Ram}. Based on his data, we have the following lemma:
	\begin{lemma}\label{lem:Ram}
		\begin{align}
		&\Phi_{0,1}(q)\Phi_{0,1}(q)=\dfrac{1}{12}\Phi_{0,1}(q)+\dfrac{5}{12}\Phi_{0,3}(q)-\dfrac{1}{2}\Phi_{1,2}(q),\\
		&\Phi_{1,2}(q)\Phi_{0,1}(q)=\dfrac{1}{24}\Phi_{1,2}(q)+\dfrac{5}{24}\Phi_{1,4}(q)-\dfrac{1}{4}\Phi_{2,3}(q).
		\end{align}

	\end{lemma}
	
	\subsection{Connection between partitions and quasimodular forms}\label{subsec:connection}
	For a function $f:\mathcal{P}\rightarrow \bQ$, the $q$-bracket of $f$ is defined as 
	\begin{equation}\label{eqn:qbra}
	\langle f \rangle_q=\dfrac{\sum\limits_{\mu\in\mathcal{P}}f(\mu)q^{|\mu|}}{\sum\limits_{\mu\in\mathcal{P}}q^{|\mu|}},
	\end{equation}
	where $\sum\limits_{\mu\in\mathcal{P}}q^{|\mu|}=\prod\limits_{k=1}^{\infty}(1-q^k)^{-1}$.
	The study of functions whose $q$-brackets are quasimodular forms originates with \cite{Bloch-Okounkov2000TheChar}, where the Bloch-Okounkov theorem is states as follows:
	\begin{theorem}
	The $q$-bracket of any shifted symmetric function is a quasimodular form of the same weight. 
	\end{theorem} 
	We briefly recall the definitions used in this theorem. 
	For $k\geq 0$, the shifted symmetric polynomials $Q_k(\mu)$ for $\mu\in \mathcal{P}$ are defined by
	\begin{align*}
 & Q_0(\mu)=1,\\
 & Q_k(\mu)=\beta_k+\dfrac{1}{(k-1)!}\sum\limits_{i=1}^{\infty}\left((m_i+\frac12)^{k-1}-(-n_i-\frac12)^{k-1}\right),
	\end{align*}
	where $\beta_k$ is determined by
	\begin{equation}
	\dfrac{z\slash 2}{\sinh(z\slash 2)}=\sum\limits_{k=0}^{\infty}\beta_k z^k.
	\end{equation}
	Each $Q_k \ (k\geq 0)$ is assigned the weight $k$. Let $\Lambda^{*}$ be the graded algebra generated by $\{Q_k\}_{k\geq 2}$, which is called the algebra of shifted symmetric functions.
	An element of $\Lambda^*$ is called a shifted symmetric function. 
	\begin{Example}\label{exam:qBracketQ2}
	In the appendix of \cite{Zagier2016Partitions}, $\corr{f}_q$ for $f$ of even weight $\leq 8$ are provided. Here we only list
	\begin{align}
	&\corr{1}_q=1,\label{eqn:qBracket1}\\
	&\corr{Q_2}_q=-\dfrac{E_2}{24}=\Phi_{0,1}(q)-\dfrac{1}{24}.\label{eqn:qBracketQ2}
	\end{align}
	\end{Example}
	
	In addition to $\Lambda^*$, there are more rings of functions on $\mathcal{P}$ in which any element has a quasimodular $q$-bracket, see \cite{Ittersum2021ASymmetric}. In \cite{Zagier2016Partitions} Zagier gave a different proof of the Bloch-Okounkov theorem, and provided a new family of functions with quasimodular $q$-brackets. Let $\underline{l}(s)=l(s)+1\slash 2$ and $\underline{a}(s)=a(s)+1\slash 2$. 
	For any function $P(x,y)$ in two variables, he defines 
	\begin{equation}
	\mathcal{A}_P(\mu)=\sum\limits_{s\in \mu}P(\underline{l}(s),\underline{a}(s))
	\end{equation}
	for any $\mu\in\mathcal{P}$. 
	A polynomial $P(x,y)$ is called even if $P(-x,-y) = P(x,y)$. Similarly, a polynomial $P(x,y)$ is called odd if $P(-x,-y) = -P(x,y)$.
	
	\begin{theorem}\cite[Theorem 8]{Zagier2016Partitions}\label{thm:evenPoly}
		The $q$-bracket of $\mathcal{A}_P$ is quasimodular for every even polynomial $P$. Moreover, $\langle \mathcal{A}_P\rangle_q$ is a linear combination of $\Phi_{r,0}(q)$ for odd $r\geq 1$.
	\end{theorem}

	\begin{rmk}\label{rmk:Weight}
	In \cite[Theorem 5.8]{Bachmann2024partitions} it is shown that the weight of $\langle \mathcal{A}_P\rangle_q$ is at most $\deg(P)+2$. Note that the weight of a quasimodular form is always even, the weight of $\langle \mathcal{A}_P\rangle_q$ is at most $2\lfloor \deg(P)/2 \rfloor + 2$.
	\end{rmk}

	\begin{rmk}\label{rmk:NotRing}
		As pointed out in \cite{Zagier2016Partitions}, the set of all such $\mathcal{A}_P$'s does not form a ring. 
	\end{rmk}
	
	\subsection{Hook-length moments and content moments}\label{subsec:hook}
	The hook-length moment was considered in \cite{Chen-Moller-Zagier2018Quasimodularity}:
	\begin{equation}
	T_p(\mu)=\sum\limits_{s\in\mu}h(s)^{p-1},
	\end{equation}
	where $p\in \bZ$.  
	\begin{theorem}\cite[Proposition 13.4]{Chen-Moller-Zagier2018Quasimodularity}
		For all $p\in \bZ$,
		\begin{equation}\label{eqn:hook}
		\langle T_p\rangle_q=\sum\limits_{d\geq 1}\sigma_p(d)q^d,
		\end{equation}
		where $\sigma_p(d)=\sum\limits_{n\mid d}n^{p}$.
	\end{theorem}
	Note $\langle T_p\rangle_q=\Phi_{0,p}(q)$, and a direct consequence is that the $q$-bracket of $T_p$ is a quasimodular form for odd $p\geq 1$. Moreover, $T_p$ for odd $p\geq 1$ is a shifted symmetric function. 
	\begin{theorem}\cite[Theorem 13.5]{Chen-Moller-Zagier2018Quasimodularity}\label{thm:evenHook}
		Define $\tilde{T}_p:\mathcal{P}\rightarrow \bQ$ by
		\[\tilde{T}_p(\mu)=\begin{cases}
		T_{p}(\mu)-\dfrac{B_{p+1}}{2(p+1)},& p\geq 1\text{ odd},\\
		0,& \text{otherwise}.
		\end{cases}\]
		Then for odd $p\geq 1$, we have
		\begin{equation}
		\dfrac{\tilde{T}_p(\mu)}{(p-1)!}=\dfrac12 \sum\limits_{k=0}^{p+1}(-1)^kQ_k(\mu)Q_{p+1-k}(\mu).
		\end{equation}
	\end{theorem}
\begin{Example}\label{exam:T3}
$T_1=\dfrac{1}{24}+Q_2$, $T_3=-\dfrac{1}{240}+Q_2^2+2Q_4$.
\end{Example} 
We know from this theorem that $T_p$ has (mixed) weight $p+1$ for odd $p\geq 1$.
For odd $p\leq -1$, the $q$-bracket of $T_p$ is not a quasimodular form. In particular, 
\begin{equation}\label{eqn:T-1}
\langle T_{-1}\rangle_q=\sum\limits_{m=1}^{\infty}\sum\limits_{d=1}^{\infty}d^{-1}q^{md}=\sum\limits_{d=1}^{\infty}\dfrac{q^d}{d(1-q^d)}
\end{equation}
is not quasimodular itself, while its derivative under $D$ is quasimodular. 
Furthermore, Theorem 16.1 in \cite{Chen-Moller-Zagier2018Quasimodularity} shows that a specific linear combination of $q$-brackets involving $T_{-1}$ is quasimodular. Before presenting this result, we need to recall the linear operators $\rho_{i,j}$ of weight $-i-2j$ on $\Lambda^*$ introduced in \cite{Chen-Moller-Zagier2018Quasimodularity}. Rather than give the detailed definition of $\rho_{i,j}$, we focus on the computational formula:
\begin{theorem}\cite[Theorem 14.2]{Chen-Moller-Zagier2018Quasimodularity}\label{thm:rho}
For any fixed $n$,
\begin{equation}
\rho_{i,j}(W(z_1) \cdots W(z_n)) = \sum_{\substack{J \subset N \\ |J|=j}} W(z_J) R_i(\mathfrak{J}) \prod_{\nu \in N \setminus J} W(z_\nu),
\end{equation}
where $W(z) = \sum Q_k z^{k-1}$, $ N = \{1, \ldots, n\} $, $ z_J = \sum\limits_{\nu \in J} z_{\nu} $, $ \mathfrak{J} = \{z_{\nu}: \nu \in J\} $,
\[
\sum_{i=0}^\infty R_i(\mathfrak{J})t^i = \frac{e^{tz_J} - 1}{t} \prod_{\nu \in J} \frac{1 - e^{-tz_\nu}}{t} = \frac{\sinh(tz_J/2)}{t/2} \prod_{\nu \in J} \frac{\sinh(tz_\nu/2)}{t/2}.
\]
\end{theorem}
\begin{table}[hptb]
	\centering
	\caption{The effects of the first few $\rho_{i,j}$}\label{table:rho}
	\begin{tabular}{ccccccc}
		\toprule
		$\rho_{i,j}$ & $Q_2$ & $Q_3$ & $Q_2^2$ & $Q_4$        & $Q_2Q_3$ & $Q_3^2$      \\
		\midrule
		$\rho_{0,1}$    & $1$   & $0$   & $2Q_2$  & $Q_2$        & $Q_3$    & $0$          \\
		$\rho_{0,2}$    & $0$   & $0$   & $1$     & $0$          & $0$      & $2Q_2$       \\
		$\rho_{2,1}$    & $0$   & $0$   & $0$     & $1\slash 12$ & $0$      & $0$          \\
		$\rho_{2,2}$    & $0$   & $0$   & $0$     & $0$          & $0$      & $1\slash 12$\\
		\bottomrule
	\end{tabular}
\end{table}

	Now we present a slightly adapted restatement of Theorem 16.1 in \cite{Chen-Moller-Zagier2018Quasimodularity}:
	\begin{theorem}\label{thm:TMinus1}
		For all $f\in\Lambda^*$, $\langle T_{-1}f\rangle_q-\langle T_{-1}\rangle_q\langle f\rangle_q$ is a quasimodular form:
		\begin{equation}\label{eqn:TMinusOne}
		\langle T_{-1}f\rangle_q-\langle T_{-1}\rangle_q\langle f\rangle_q=\sum\limits_{\substack{i\geq 0\text{ even},\\ j\geq 1}}\Phi_{i+j-1,j}(q)\langle \rho_{i,j}(f)\rangle_q.
		\end{equation}
	\end{theorem}
	This theorem will be generalized in Section \ref{sec:Okounkov}.
	
	We also consider the content moments
	\begin{equation}\label{eqn:contentG}
	U_p(\mu)=\sum\limits_{s\in\mu}c(s)^{p-1}.
	\end{equation}
	
	\begin{theorem}\cite[Theorem 4]{Kerov-Grigori1994Poly}
		$U_p$ is shifted symmetric for $p\geq 1$.
	\end{theorem}
	In \cite[(13)]{Zhou2018OnqO} an explicit formula of $U_p$ is given as follows:
	\begin{equation}\label{eqn:U}
	U_p=(p-1)!\sum\limits_{m+n=p+1}\beta_m(Q_n-\beta_n).
	\end{equation}
	For $p\geq 1$, $U_p$ has (mixed) weight $p+1$.
	\begin{Example}\label{exam:U}
	$U_1=Q_2+\dfrac{1}{24}$, $U_2=Q_3$, $U_3=-\dfrac{1}{12}Q_2+2Q_4-\dfrac{17}{2880}$.
	\end{Example}

Based on Example \ref{exam:T3}, Example \ref{exam:U} and Table \ref{table:rho}, we list the effects of some $\rho_{i,j}$ on $T_p$ and $U_p$ as follows:
\begin{table}[hptb]
	\centering
	\caption{The effects of the first few $\rho_{i,j}$ on $T_p$ and $U_p$}\label{table:rhoTU}
	\begin{tabular}{cccccccc}
		\toprule
		$\rho_{i,j}$ & $T_3$ & $U_1$ & $U_2$ & $U_3$        & $U_1^2$ & $U_1U_2$       & $U_2^2$\\
		\midrule
		$\rho_{0,1}$    & $4Q_2$   & $1$   & $0$  & $2Q_2-1\slash 12$        & $2Q_2+1\slash 12$    & $Q_3$         &$0$ \\
		$\rho_{0,2}$    & $1$   & $0$   & $0$     & $0$          & $1$      & $0$      &$2Q_2$ \\
		$\rho_{2,1}$    & $1\slash 6$   & $0$   & $0$     & $1\slash 6$ & $0$      & $0$        &$0$  \\
		$\rho_{2,2}$    & $0$   & $0$   & $0$     & $0$          & $0$      & $0$ &$1\slash 12$\\
		\bottomrule
	\end{tabular}
\end{table}

	\section{Universal Formulas for Equivariant Integrals on Hilbert Schemes of Points on Surfaces}\label{sec:universal}
	In this section, we recall the basics of equivariant cohomology, especially the equivariant cohomology of Hilbert schemes of points on toric surfaces, and prove the existence of universal formulas for equivariant integrals on such Hilbert schemes.
	\subsection{Equivariant cohomology}
	Following \cite{Atiyah-Bott1984moment}, we give a brief introduction to the theory of equivariant cohomology. Let $T=(\bC^*)^r$ be the $r$-torus. $T$ acts on $ET(N)=(\bC^{N+1})^r-\{0\}$ by scalar multiplication on each $\bC^{N+1}$. We denote the quotient $(\bP^N)^r$ by $BT(N)$. The quotient map $ET(N)\rightarrow BT(N)$ is a universal principal $T$-bundle for manifolds of dimension at most $N$, and by taking $N\rightarrow \infty$ the $T$-bundle $ET\rightarrow BT$ is universal for all manifolds.
	
	Let $M$ be a $T$-manifold and denote $M\times_T ET$ by $M_T$. The equivariant cohomology of $M$ is defined as
	\[H^i_T(M):=H^i(M_T).\]
	Let $E$ be a $T$-equivariant vector bundle over $M$, and let $E_T:=E\times_T ET$. We denote the equivariant Chern class $c_i^T(E)$ by $c_i(E_T)$.
	
	When $M=pt$, it can be shown that \[H^*_T(pt)\cong \bC[\text{Lie} T]=\bC[a_1,\ldots,a_r].\] We denote by 
	$\bF$ the fraction field of $H^*_T(pt)$ and \[H^*_T(M)_{\bF}:=H^*_T(M)\otimes_{H^*_T(pt)}\bF.\]
	
	Now we only consider $M$ as a nonsingular manifold with fixed point set $M^T$ of disjoint components $F_{\alpha}$. We denote by $i:M^T\rightarrow M$ and $i_{\alpha}:F_{\alpha}\rightarrow M$ the inclusion maps.
	
	\begin{theorem}(Atiyah-Bott localization theorem)
		The map
		\[i^*:H^*_T(M)_{\bF}\rightarrow H^*_T(M^T)_{\bF}\]
		is an isomorphism.
		
		Moreover, $i_!$ and $\sum\limits_{\alpha}\dfrac{i^*_{\alpha}}{e(N(F_{\alpha}))}$ are inverses of each other.
	\end{theorem}
	
	When $M_T$ consists of distinct finite points, the equivariant integral is defined as
	\[\int^T_M\xi:=\sum\limits_{\alpha}\dfrac{i^*_{\alpha}\xi}{e(N(F_{\alpha}))}\in \bF.\]

	\subsection{Torus actions on Hilbert schemes}
	The 2-dimensional torus action on $\bC^2$ given by
	\[(t_1, t_2) \cdot (x, y) = (t_1^{-1} x, t_2^{-1} y)\]
	on linear coordinates induces an action on $(\bC^2)^{[n]}$.
	The fixed points are isolated and parameterized by partitions
	$\lambda=(\lambda_1, \ldots, \lambda_l)$ of weight $n$.

	The weight decomposition of the tangent bundle of $T(\bC^2)^{[n]}$ at a
	fixed point $I_\lambda$ indexed by a partition $\lambda$ is given in \cite{Nak2}:
	\begin{align}
	& \sum_{s \in \lambda} (t_1^{l(s)}t_2^{-(a(s)+1)}+t_1^{-(l(s)+1)}t_2^{a(s)}). \label{eqn:Weights}
	\end{align}
	For $t=(t_1,t_2)\in T$, let $w=(w_1,w_2)$ where $w_i$ satisfies $t_{i}=\exp(w_{i})$. It follows that the equivariant Euler class is given at $I_\lambda$ by:
	\be
	e_T(T(\bC^2)^{[n]})|_{I_\lambda}
	= \prod_{s \in \lambda} (l(s)w_1-(a(s)+1)w_2)(-(l(s)+1)w_1+a(s)w_2).
	\ee

	Consider the line bundle $\cO_{\bC^2}$ on $\bC^2$ with the torus action of weight $A=(a_1,a_2)\in\bZ^2$ and denote this equivariant line bundle by $\cO_{\bC^2}^A$.
	The weight decomposition of $(\cO_{\bC^2}^A)^{[n]}$ on $(\bC^2)^{[n]}$ at $I_{\mu}$ is:
	\begin{align*}
		& (\cO_{\bC^2}^A)^{[n]} |_{\mu} = \sum_{s \in \mu}
		t_1^{l^{\prime}(s)}t_2^{a^{\prime}(s)}t_1^{a_1}t_2^{a_2}.
	\end{align*}
	
	For $\mathcal{A}=(A_1,\ldots,A_r)$ with $A_k=(a_{k,1},a_{k,2})\in\bZ^2$,
	consider the rank-$r$ $T$-equivariant vector bundle
	$\mathcal{E}_r^{\mathcal{A}}
	=\mathcal{O}_{\bC^2}^{A_1}\oplus\cdots\oplus\mathcal{O}_{\bC^2}^{A_r}$ on $\bC^2$.
	The tautological bundle $(\mathcal{E}_r^{\mathcal{A}})^{[n]}$
	has the following weight decomposition at the fixed point $I_{\mu}$:
	\begin{align*}
		& (\mathcal{E}_r^{\mathcal{A}})^{[n]} |_{\mu} =\sum_{s \in \mu}
		\sum\limits_{k=1}^{r}t_1^{l^{\prime}(s)}t_2^{a^{\prime}(s)}t_1^{a_{k,1}}t_2^{a_{k,2}}.
	\end{align*}
	
	The $T$-action on a surface $S$ induces a natural $T$-action on $S^{[n]}$. If the fixed points on $S$ are isolated points
	$p_1, \ldots, p_m$,
	such that the weights of $T_{p_i}S$ are $u_{i,1}^{-1} = t_1^{b_{i,1}}t_2^{b_{i,2}}$ and $u_{i,2}^{-1} = t_1^{c_{i,1}}t_2^{c_{i,2}}$,
	for
	$B_i=(b_{i,1},b_{i,2}),C_i=(c_{i,1},c_{i,2})\in \bZ^2$, 
	then the fixed points on $S^{[n]}$ are parameterized by
	$m$-tuples of partitions $(\mu^1, \ldots, \mu^m)$,
	where 
	\[|\mu^1| + \cdots + |\mu^m| = n,\]
	and the weight decomposition of the tangent space at the fixed point is given by
	\[\sum_{i=1}^m \sum_{s^i \in \mu^i} (u_{i,1}^{l(s^i)}u_{i,2}^{-(a(s^i)+1)}
	+ u_{i,1}^{-(l(s^i)+1)}u_{i,2}^{a(s^i)}).\]
	
	If $E$ is a rank $r$ equivariant vector bundle on $S$ and the weight decomposition at $p_i$ is $\sum\limits_{k=1}^ru_{i,1}^{a_{i,k,1}}u_{i,2}^{a_{i,k,2}}$ for $A_{i,k}=(a_{i,k,1},a_{i,k,2})\in\bZ^2$,
	the tautological bundle $E^{[n]}$ on $S^{[n]}$ has the following weight decomposition:
	\[\sum_{i=1}^m \sum\limits_{k=1}^{r}\sum_{s^i \in \mu^i} u_{i,1}^{l^{\prime}(s^i)}u_{i,2}^{a^{\prime}(s^i)}u_{i,1}^{a_{i,k,1}}u_{i,2}^{a_{i,k,2}}.\]

	\subsection{Universal formulas}\label{subsec:Universal}
	
	In this subsection, we recall the Ellingsrud-G\"ottsche-Lehn theorem \cite[Theorem 4.2]{Ell-Got-Leh} and generalize it to the equivariant case. For $A$ a $\bQ$-algebra, let $\psi$ and $\phi$ be power series with coefficients in $A$. $\Psi$ and $\Phi$ are characteristic classes satisfying
	\[\Psi(V)=\prod\limits_{k}\psi(v_k),\]
	and
	\[\Phi(V)=\prod\limits_{k}\phi(v_k),\]
	where $V$ is an element in the $K$-group of a complex manifold and $v_k$ is the Chern root of $V$. Define
	\begin{align*}
		H_{\Psi,\Phi}(S,V):=\sum\limits_{n=0}^{\infty}\int_{S^{[n]}}\Psi(v^{[n]})\Phi(S^{[n]})z^n.
	\end{align*}
	
	\begin{theorem}(Ellingsrud-G\"ottsche-Lehn) \label{thm:EGLgen}
		For each integer $r$ there are universal power series
		$H_i\in A[[z]]$, $i=1,\ldots,5$, depending only on $\Psi$,
		$\Phi$, and $r$, such that for each $v$ of rank $r$ we have
		
		\begin{equation}\label{eqn:EGL}
		\begin{split}
		H_{\Psi,\Phi}(S,V)=\exp(&c_1^2(V)H_1+c_2(V)H_2+c_1(V)c_1(TS)H_3\\
		&+c_1^2(TS)H_4+c_2(TS)H_5).
		\end{split}
		\end{equation}
	\end{theorem}

	Now we consider the equivariant version of this theorem, and we shall see that the proof in \cite{Ell-Got-Leh} is still valid in the equivariant case.  
	
	For convenience, we introduce the following notation: let \[I=\{i_1,i_2,\ldots,i_s\}\] be a finite set of positive integers, and denote 
	\[c^T_I=\int^T c^T_{i_1}c^T_{i_2}\cdots c^T_{i_s}.\]
	
	We note that the arguments presented in the proof of Theorem 4.1 in \cite{Ell-Got-Leh} can be extended to the equivariant context. Therefore, we have a parallel equivariant version of this theorem. Let $S$ be a quasi-projective surface on which a 2-dimensional torus $T$ acts with finitely many fixed points. Let $E$ be a rank $r$ equivariant vector bundle on $S$. 
	Let $P$ be a polynomial in the equivariant Chern classes of $TS^{[n]}$ and $E^{[n]}$. Then there is a universal function $\tilde{P}$ in the equivariant intersection numbers $\int_S^Tc^T_{I}(TS)c^T_{J}(E)$, where $I$ and $J$ range over all finite sets of positive integers, depending only on $P$, such that the equivariant integral
	\[\int^T_{S^{[n]}}P=\tilde{P}.\] 

	Let \[\begin{aligned}\mathcal{K}_r:=\{&(S,E)|S\;\text{a quasi-projective surface with a torus action having}\\
	&\text{isolated fixed points,}\;E\;\text{an equivariant vector bundle of rank}\;r\},\end{aligned}\]
	and let $\gamma$ be a map that sends $(S,E)$ to the infinite sequence of equivariant intersection numbers \[\left(\int^T_Sc^T_I(S)c^T_J(E)\right)_{I,J\text{ range over all finite sets of positive integers}}.\]
	Given $B=(b_1,b_2)$ and $C=(c_1,c_2)\in \bZ^2$, we use $\bC^2_{B,C}$ to denote $\bC^2$ with torus action given by
	\[(t_1, t_2) \cdot (x, y) = (t_1^{-b_{1}}t_2^{-b_{2}} x,  t_1^{-c_{1}}t_2^{-c_{2}} y).\]
	For $(S,E)\in \mathcal{K}_r$, suppose that the 2-dimensional torus acts on $S$ with isolated fixed points
	$p_1, \ldots, p_m$,
	such that the weights of $T_{p_i}S$ are $u_{i,1}^{-1} = t_1^{b_{i,1}}t_2^{b_{i,2}}$ and $u_{i,2}^{-1} = t_1^{c_{i,1}}t_2^{c_{i,2}}$, and \[E|_{p_i}=\sum\limits_{k=1}^{r}u_{i}^{A_{i,k}}.\]
	Then
	\[\gamma(S,E)=\sum\limits_{i=1}^m\gamma(\bC^2_{B_i,C_i},\mathcal{E}^{\mathcal{A}_i}),\]
	where $\mathcal{A}_i=(A_{i,1},\ldots,A_{i,r})$, $B_i=(b_{i,1},b_{i,2})$, and $C_i=(c_{i,1},c_{i,2})$.
	
	The universality of equivariant integrals implies that $H_{\Psi,\Phi}$ factors through $\gamma$ and a map $h:\mathcal{L}_r\rightarrow A[[q]]$, where $\mathcal{L}_r$ is spanned by $\gamma(\bC^2_{B,C},\mathcal{E}^{\mathcal{A}}_r)$. 

	We write $u_{i,1}=\exp(w_{i,1})$ and $u_{i,2}=\exp(w_{i,2})$.
		
	\begin{equation*}
	\begin{split}
	&H^T_{\Psi,\Phi}(S,x)\\
	=&\sum_{\mu^1,\ldots,\mu^m}q^{|\mu^1|+\cdots+|\mu^m|}\prod\limits_{i=1}^{m}\prod\limits_{s^i \in \mu^i} \\
	& \frac{\phi(l(s^i)w_{i,1}-(a(s^i)+1)w_{i,2})\phi(-(l(s^i)+1)w_{i,1}+a(s^i)w_{i,2})}
	{(l(s^i)w_{i,1}-(a(s^i)+1)w_{i,2})(-(l(s^i)+1)w_{i,1}+a(s^i)w_{i,2})}\\
	&\cdot \prod\limits_{k=1}^{r}\psi(a_{i,k,1}w_{i,1}+a_{i,k,2}w_{i,2}+l^{\prime}(s^i)w_{i,1}+a^{\prime}(s^i)w_{i,2})\\
	=&\prod\limits_{i=1}^{m}\sum_{\mu^i}q^{|\mu^i|} \prod\limits_{s^i \in \mu^i}\\
	& \frac{\phi(l(s^i)w_{i,1}-(a(s^i)+1)w_{i,2})\phi(-(l(s^i)+1)w_{i,1}+a(s^i)w_{i,2})}
	{(l(s^i)w_{i,1}-(a(s^i)+1)w_{i,2})(-(l(s^i)+1)w_{i,1}+a(s^i)w_{i,2})}\\
	&\cdot \prod\limits_{k=1}^{r}\psi(a_{i,k,1}w_{i,1}+a_{i,k,2}w_{i,2}+l^{\prime}(s^i)w_{i,1}+a^{\prime}(s^i)w_{i,2})\\
	=&\prod_{i=1}^m H^T_{\Psi,\Phi}(\bC^2_{B_i,C_i},\mathcal{E}^{\mathcal{A}_i}_r).
	\end{split}
	\end{equation*}
	Therefore 
	\[\log h(\eta_1+\eta_2)=\log h(\eta_1)+\log h(\eta_2)\]
	for all $\eta_1$ and $\eta_2$ in $\mathcal{L}_r$,
	and thus $\log h$ is an $A$-linear function. 
	This means $\log H^T_{\Psi,\Phi}(S,E)$ can be expressed as an $A$-linear combination of $\gamma(S,E)$. Now we arrive at the following theorem:
	
	\begin{theorem}\label{thm:equivEGL}
		Let S be a quasi-projective surface with a torus action and finitely many fixed points, and let $E$ be a rank $r$ equivariant vector bundle. The following identity holds: 
		\begin{equation}\label{eqn:equivEGL}
		\begin{split}
		&H^T_{\Psi,\Phi}(S,E)\\
		=&\exp\left(\sum\limits_{n=1}^{\infty}q^n\int^T_S P(c^T_1(E),\ldots,c^T_r(E),c^T_1(TS),c^T_2(TS))\right),
		\end{split}
		\end{equation}
		where $P$ is a series depending only on $\Psi$ and $\Phi$, in the equivariant Chern classes 
		\[c^T_1(E),\ldots,c^T_r(E),c^T_1(TS),c^T_2(TS).\]
	\end{theorem}
	
	The special case of $\bC^2$ is the combinatorial identity conjectured in \cite[Conjecture 1]{Wang-Zhou}:
	
	\begin{corollary}\label{cor:equIde}
		The following identities hold:
		\begin{equation}\label{eqn:equIde}
		\begin{split}
		&H^T_{\Psi,\Phi}(\bC^2,\mathcal{E}_r^{\mathcal{A}})\\
		=&\sum\limits_{n=0}^{\infty}q^n \sum_{\mu\vdash n}\prod\limits_{s \in \mu}\prod\limits_{k=1}^{r}\psi(a_{k,1}w_1+a_{k,2}w_2+l^{\prime}(s)w_1+a^{\prime}(s)w_2)\\
		&\cdot \frac{\phi(l(s)w_1-(a(s)+1)w_2)\phi(-(l(s)+1)w_1+a(s)w_2)}
		{(l(s)w_1-(a(s)+1)w_2)(-(l(s)+1)w_1+a(s)w_2)}\\
		=&\exp\left(\sum\limits_{n=1}^{\infty}q^n\sum\limits_{j=0}^{\infty}\frac{P^j_n(a_{1,1}w_1+a_{1,2}w_2,\ldots,a_{r,1}w_1+a_{r,2}w_2,w_1,w_2)}{w_1w_2}\right)\\
		=&\exp\left(\sum\limits_{n=1}^{\infty}q^nP(c^T_1(\mathcal{E}_r^{\mathcal{A}}),\ldots,c^T_r(\mathcal{E}_r^{\mathcal{A}}),c^T_1(\bC^2),c^T_2(\bC^2))\right),
		\end{split}
		\end{equation}
		where $P^j_n$ is a homogeneous polynomial of degree $j$ 
		in variables $w_1,w_2,$ $a_{1,1}w_1+a_{1,2}w_2,\ldots,a_{r,1}w_1+a_{r,2}w_2$, 
		symmetric in $w_1,w_2$ and also symmetric in $a_{1,1}w_1+a_{1,2}w_2,\ldots,a_{r,1}w_1+a_{r,2}w_2$, 
		and $P$ is a series in the equivariant Chern classes 
		$c^T_1(\mathcal{E}_r^{\mathcal{A}})$, $\ldots$, $c^T_r(\mathcal{E}_r^{\mathcal{A}})$, $c^T_1(\bC^2)$, $c^T_2(\bC^2)$.
	\end{corollary}

	\begin{rmk}\label{rmk:nonequiv}
		By Theorem \ref{thm:equivEGL}, the strategy used in \cite{Wan-Zho,Wang-Zhou} can be applied to compute $H_{\Psi,\Phi}(S,E)$ for any nonsingular projective surface $S$ with a vector bundle $E$. Since $H_{\Psi,\Phi}(S,E)$ is determined by equivariant bundles on toric surfaces, it suffices to compute the equivariant $H^T_{\Psi,\Phi}(S,E)$, which can be reduced to the case of $\bC^2$. We only need to consider classes of degree 2 in $\log H^T_{\Psi,\Phi}(\bC^2,E)$.
	\end{rmk}

	\section{Proofs of Theorem \ref{thm:OddToEven}, \ref{thm:degree}, and \ref{thm:ChernCharOdd}}\label{sec:proof}
	
	\subsection{Proof of Theorem \ref{thm:OddToEven}}
	Theorem~\ref{thm:OddToEven} says that the complete, the odd, and the even partition functions are related to one another by explicit changes of variables. The proof consists of identifying these changes of variables. 
	
\begin{rmk}
The changes of variables we encounter in the theorem are cross-correlations of two sequences (cf. Appendix~\ref{app:deconv}).
For example, \eqref{eqn:y-in-x} can be rewritten as
\[\{y_{2i}\}_{i\geq 0} =\{ -\dfrac{G_{2i+2}}{(2i+2)!}w^{2i+1}\}_{i \geq 0} \star \{ x_{2j+1}\}_{j \geq 0}.\]
Because
\be 
\biggl(-\sum_{i\geq 0} \dfrac{G_{2i+2}}{(2i+2)!}w^{2i+1} z^i \biggr)^{-1}
= \sum\limits_{i=0}^{\infty}\dfrac{2B_{2i}}{(2i)! }w^{2i-1} z^i,
\ee
the inverse relation \eqref{eqn:x-in-y} can be rewritten as 
\be 
\{ x_{2j+1}\}_{j \geq 0} = \left\{ \dfrac{2B_{2i}}{(2i)! }w^{2i-1} \right\}_{i \geq 0}
\star \{y_{2i}\}_{i\geq 0}.
\ee 
\end{rmk}

Our approach is sequential: we first establish (a), then use it to prove (b), and finally prove (c) by combining (a) and (b).
	
	\noindent\textbf{Proof of (a).} 
	
	For equivariant line bundles $L_i \ (1\leq i\leq N)$ on $\bC^2$, where $L_i$ has weight $A_i=(a_{i,1},a_{i,2})$, we prove the following proposition, which is equivalent to (a) in Theorem \ref{thm:OddToEven}:
	\begin{proposition}\label{prop:equivCh}
		\begin{equation}\label{eqn:equivCh}
		\begin{split}
		&\left\langle\prod_{i=1}^{N}\exp(\sum\limits_{j=1}^{\infty}x_{i,j}\ch_j^{A_i})\exp\left(\sum\limits_{k=1}^{\infty}x_{k}\ch_{k}\right)\right\rangle^T_{q,\Theta,w_1,w_2}\\
		=&\left\langle\prod_{i=1}^{N}\exp(\sum\limits_{j=1}^{\infty}x_{i,j}\ch_j^{A_i})\exp\left(\sum\limits_{j=1}^{\infty}(x_{2j}+y_{2j})\ch_{2j}\right)\right\rangle^T_{q\exp(2y_0),\Theta,w_1,w_2},
		\end{split}
		\end{equation}
		where
		\[y_{2j}=-\sum\limits_{i=0}^{\infty}\dfrac{G_{2i+2}}{(2i+2)!}w^{2i+1} x_{2(j+i)+1}, \]
		with $w=-(w_1+w_2)$
		and $G_{2i+2} \ (i\geq 0)$ the Genocchi numbers.
	\end{proposition}
	
	We write the left-hand side of \eqref{eqn:equivCh} using the localization formula:
	
	\begin{equation*}
	\begin{split}
	&\left\langle\prod_{i=1}^{N}\exp(\sum\limits_{j=1}^{\infty}x_{i,j}\ch_j^{A_i}) \exp(\sum\limits_{j=1}^{\infty}x_j\ch_j)\right\rangle^T_{q,\Theta,w_1,w_2}\\
	=&\sum\limits_{\mu\in\mathcal{P}}\prod_{s \in \mu}F(s)\cdot
	\exp\left(\sum\limits_{k=0}^{\infty}\dfrac{x_{k}}{k!}(A^k(s)+B^k(s))\right),
	\end{split}
	\end{equation*}
	where 
	$q=\exp(2x_0)$, $A$, $B$, and $F$ are three maps that send a box in $\mu$ to $\bQ(w_1,w_2)$ with
	\begin{alignat}{2}
	& A(s) = && l(s)w_1-(a(s)+1)w_2, \\
	& B(s) = && -(l(s)+1)w_1+a(s)w_2, \\
	&F(s) = && \dfrac{\theta(l(s)w_1-(a(s)+1)w_2)\theta(-(l(s)+1)w_1+a(s)w_2)}{(l(s)w_1-(a(s)+1)w_2)(-(l(s)+1)w_1+a(s)w_2)}\\
	&  &&\cdot \exp\Bigg(\sum\limits_{i=1}^{N}\sum\limits_{j=1}^{\infty}\dfrac{x_{i,j}}{j!}((l^{\prime}(s)+a_{i,1})w_1+(a^{\prime}(s)+a_{i,2})w_2)^j\Bigg).
	\end{alignat}
	Also note that in this case we have 
	\begin{equation*}
	\begin{split}
	A(s) +B(s)&= (l(s)w_1-(a(s)+1)w_2)+(-(l(s)+1)w_1+a(s)w_2)\\
	&= -(w_1+w_2)=w,
	\end{split}
	\end{equation*}
	which is independent of $s$.
	We use these observations to replace all the insertions of the odd Chern characters $\ch_{2m-1}$.
	We start with the following elementary algebraic identity:
	\begin{lemma}\label{lem:induct}
		When $A+B=C$, the following identity holds:
		\begin{align*}
		&A^{2m+1}+B^{2m+1}\\
		=&\dfrac12\sum\limits_{k=0}^{2m}\binom{2m+1}{k}(-1)^{k}C^{2m+1-k}\left(A^{k}+B^{k}\right).
		\end{align*}
	\end{lemma}
	
	\begin{proof}
		We use $A=C-B$ and $B=C-A$ to get:
		\begin{align*}
		&A^{2m+1}+B^{2m+1}\\
		=&\dfrac12\left(A^{2m+1}+(C-B)^{2m+1}+(C-A)^{2m+1}+B^{2m+1}\right)\\
		=&\dfrac12\left(A^{2m+1}+\sum\limits_{k=0}^{2m+1}\binom{2m+1}{k}(-1)^{k}C^{2m+1-k}B^{k}\right.\\
		+&\left.\sum\limits_{k=0}^{2m+1}\binom{2m+1}{k}(-1)^{k}C^{2m+1-k}A^{k}+B^{2m+1}\right)\\
		=&\dfrac12\sum\limits_{k=0}^{2m}\binom{2m+1}{k}(-1)^{k}C^{2m+1-k}\left(A^{k}+B^{k}\right).	
		\end{align*}
	\end{proof} 
	
	\begin{lemma}\label{lem:algebraicTrun}
		When $A+B=C$, for any nonnegative integer $m$, we have
		\begin{equation}\label{eqn:algebraicTrun}
		\begin{split}
		& 
		\exp\left(\sum\limits_{i=0}^{m}\dfrac{x_{2i+1}}{(2i+1)!}(A^{2i+1}+B^{2i+1})+\sum\limits_{j=0}^{\infty}\dfrac{x_{2j}}{(2j)!}(A^{2j}+B^{2j})\right)\\
		=& 
		\exp\left(\sum\limits_{j=0}^{m}\dfrac{x_{2j}+y_{m,2j}}{(2j)!}(A^{2j}+B^{2j}) 
		+\sum\limits_{j=m+1}^{\infty}\dfrac{x_{2j}}{(2j)!}(A^{2j}+B^{2j})\right),
		\end{split}
		\end{equation}
		where \[y_{m,2j}=-\sum\limits_{i=0}^{m-j}\dfrac{G_{2i+2}}{(2i+2)!}C^{2i+1}x_{2(j+i)+1}.\]
	\end{lemma}

	\begin{proof}
		We begin by proving via induction that there exists a sequence of constants $\{\alpha_i\}_{i\geq 0}$, independent of $m$, such that \eqref{eqn:algebraicTrun} holds for \[y_{m,2j}=\sum\limits_{i=0}^{m-j}\alpha_i C^{2i+1} x_{2(j+i)+1}.\]
		
		When $m=0$, the insertion of $x_1(A+B)=Cx_1$ can be absorbed
		into $\dfrac{x_0}{0!}(A^0+B^0)=2x_0$:
		\begin{equation*}
		\begin{split}
		& 
		\exp\left(x_1(A +B )+\sum\limits_{j=0}^{\infty}\dfrac{x_{2j}}{(2j)!}(A^{2j} +B^{2j} )\right)\\
		=& \exp \left( \dfrac{x_0+Cx_1\slash 2}{0!}(A^{0}(s)+B^{0}(s))+\sum\limits_{j=1}^{\infty}\dfrac{x_{2j}}{(2j)!}(A^{2j}(s)+B^{2j}(s))\right).
		\end{split}
		\end{equation*}
		
		We assume that the statement holds for $m-1$. For $m$, 
		we replace the term $\dfrac{x_{2m+1}}{(2m+1)!}$ using Lemma \ref{lem:induct} to get:
		\begin{align*}
		&	\exp\left(\sum\limits_{i=0}^{m}\dfrac{x_{2i+1}}{(2i+1)!}(A^{2i+1} +B^{2i+1} ) 
		+\sum\limits_{j=0}^{\infty}\dfrac{x_{2j}}{(2j)!}(A^{2j} +B^{2j} )\right)\\
		=& 	\exp\left(\dfrac{x_{2m+1}}{2(2m+1)!}\sum\limits_{k=0}^{2m}\binom{2m+1}{k}(-1)^{k}C^{2m+1-k}  \left(A^{k} +B^{k} \right)\right. \\
		&\left.+\sum\limits_{i=0}^{m-1}\dfrac{x_{2i+1}}{(2i+1)!}(A^{2i+1}+B^{2i+1})+\sum\limits_{j=0}^{\infty}\dfrac{x_{2j}}{(2j)!}(A^{2j}+B^{2j})\right) \\
		=& \exp \left(\sum\limits_{i=0}^{m-1}\Big(x_{2i+1}-\dfrac{C^{2m-2i}x_{2m+1}}{2(2m-2i)!}\Big)\dfrac{ A^{2i+1}+B^{2i+1}}{(2i+1)!}\right.\\
		&\left.+\sum\limits_{j=0}^{m}\Big(x_{2j}+\dfrac{C^{2m-2j+1}x_{2m+1}}{2(2m-2j+1)!}\Big)\dfrac{ A^{2j}+B^{2j}}{(2j)!}+\sum\limits_{j=m+1}^{\infty}x_{2j}\dfrac{ A^{2j}+B^{2j}}{(2j)!}\right).
		\end{align*}
		
		Now we use the induction hypothesis to rewrite the right-hand side of the last equality and get:
		\begin{equation*}
			\begin{split}
		\exp\bigg(&\sum\limits_{j=0}^{m}\dfrac{x_{2j}+{y}_{m,2j}}{(2j)!}(A^{2j}(s)+B^{2j}(s)) \\
		&+\sum\limits_{j=m+1}^{\infty}\dfrac{x_{2j}}{(2j)!}(A^{2j}(s)+B^{2j}(s))\bigg),
			\end{split}
		\end{equation*}
		where ${y}_{m,2j}$ are given by 
		\begin{align*}
		&{y}_{m,2j}\\=&\dfrac{C^{2m-2j+1}x_{2m+1}}{2(2m-2j+1)!}+\sum\limits_{i=0}^{m-1-j}\alpha_{i}C^{2i+1}\left(x_{2(j+i)+1}-\dfrac{C^{2m-2(j+i)}x_{2m+1}}{2(2m-2(j+i))!}\right)\\
		=&\sum\limits_{i=0}^{m-j-1}\alpha_{i}C^{2i+1}x_{2(j+i)+1}\\
		+&\left(-\sum\limits_{i=0}^{m-j-1}\dfrac{\alpha_i}{2(2m-2j-2i)!}+\dfrac{1}{2(2m-2j+1)!}\right)C^{2m-2j+1}x_{2m+1}
		\end{align*}
		for $0\leq j\leq m-1$, and
		\begin{equation*}
		\begin{split}
		{y}_{m,2m}=\dfrac{C^{2m-2m+1}x_{2m+1}}{2(2m-2m+1)!}=\dfrac{Cx_{2m+1}}{2}.
		\end{split}
		\end{equation*}
		Therefore, there exists a sequence of constants $\{\alpha_i\}_{i\geq 0}$ such that \eqref{eqn:algebraicTrun} holds for $y_{m,2j}=\sum\limits_{i=0}^{m-j}\alpha_i C^{2i+1}x_{2(j+i)+1},$
		and for $0\leq j\leq m-1$ the recurrence relation is 
		\begin{equation}\label{eqn:aRec1}
		\alpha_{m-j}=-\sum\limits_{i=0}^{m-j-1}\dfrac{\alpha_i}{2(2m-2j-2i)!}+\dfrac{1}{2(2m-2j+1)!}
		\end{equation}
		with the initial condition $\alpha_0=\dfrac{1}{2}$.
		
		Note that \eqref{eqn:aRec1} can be rewritten as
		\begin{equation}\label{eqn:aRec}
		\begin{split}
		\alpha_n=-\sum\limits_{i=0}^{n-1}\dfrac{\alpha_i}{2(2n-2i)!}+\dfrac{1}{2(2n+1)!}
		\end{split}
		\end{equation}
		with the initial condition $\alpha_{0}=\dfrac12$.

		By Lemma \ref{lem:GRec} in Appendix \ref{app:Gen}, the recurrence relation \eqref{eqn:aRec} implies that
		\begin{equation}\label{eqn:a}
		\alpha_n=-\dfrac{G_{2n+2}}{(2n+2)!}.
		\end{equation}
		This completes the proof.
	\end{proof}

	As a corollary,
	we get:
	
	\begin{lemma}\label{lem:algebraic}
		If $A +B =C$, then the following identity holds:
		\begin{equation}
		\begin{split}
		& \exp\left(\sum\limits_{k=0}^{\infty}\dfrac{x_{k}}{k!}(A^k +B^k )\right)\\
		=& 
		\exp\left(\sum\limits_{j=0}^{\infty}\dfrac{x_{2j}+y_{2j}}{(2j)!}(A^{2j} +B^{2j} )\right),
		\end{split}
		\end{equation}
		where \[y_{2j}=-\sum\limits_{i=0}^{\infty}\dfrac{G_{2i+2}}{(2i+2)!}C^{2i+1}x_{2(j+i)+1}.\]
	\end{lemma}
	
	\begin{proof}
		Note that if Lemma \ref{lem:algebraicTrun} holds, for any positive integer $i$ and for any $m\geq i$, 
		the contribution of $x_{2i+1}$ to the RHS of \eqref{eqn:algebraicTrun} consists of two parts: a multiplicative factor $\exp\left(-\dfrac{2G_{2i+2}}{(2i+2)!}C^{2i+1}x_{2i+1}\right)$ to $q$, and an additive term $-\dfrac{G_{2(i-j)+2}}{(2(i-j)+2)!}C^{2(i-j)+1}x_{2i+1}$ to $x_{2j}$ for $j\leq i$. These two parts are both independent of $m$. 
		Therefore, Lemma \ref{lem:algebraicTrun} implies Lemma \ref{lem:algebraic}.
	\end{proof}
	
	As a consequence, 
	we get:
	
	\begin{lemma}\label{lem:algebraicPartition}
		Let $A$, $B$, and $F$ be three maps that send a box in $s\in\mu$ to $\bQ(w_1,w_2)$. If there exists $C\in \bQ(w_1,w_2)$ such that $A(s)+B(s)=C$ for all $\mu\in\mathcal{P}$ and any $s\in \mu$, then 
		\begin{equation}
		\begin{split}
		&\sum\limits_{\mu\in\mathcal{P}}\prod_{s \in \mu}F(s)\cdot
		\exp\left(\sum\limits_{k=0}^{\infty}\dfrac{x_{k}}{k!}(A^k(s)+B^k(s))\right)\\
		=&\sum\limits_{\mu\in\mathcal{P}}\prod_{s \in \mu}F(s)\cdot
		\exp\left(\sum\limits_{j=0}^{\infty}\dfrac{x_{2j}+y_{2j}}{(2j)!}(A^{2j}(s)+B^{2j}(s))\right),
		\end{split}
		\end{equation}
		where $y_{2j} \ (j\geq 0)$ are given by:
		\[y_{2j}=-\sum\limits_{i=0}^{\infty}\dfrac{G_{2i+2}}{(2i+2)!}C^{2i+1}x_{2(j+i)+1}.\]
	\end{lemma}
	
	Setting $\exp(2x_0)=q$, $C=w$, \[A(s)=l(s)w_1-(a(s)+1)w_2, B(s)=-(l(s)+1)w_1+a(s)w_2,\]
	\begin{equation*}
		\begin{split}
	F(s)=&\dfrac{\theta(l(s)w_1-(a(s)+1)w_2)\theta(-(l(s)+1)w_1+a(s)w_2)}{(l(s)w_1-(a(s)+1)w_2)(-(l(s)+1)w_1+a(s)w_2)}\\
	& \cdot \exp\Bigg(\sum\limits_{i=1}^{N}\sum\limits_{j=1}^{\infty}\dfrac{x_{i,j}}{j!}((l^{\prime}(s)+a_{i,1})w_1+(a^{\prime}(s)+a_{i,2})w_2)^j\Bigg)
		\end{split}
	\end{equation*} 
	in Lemma \ref{lem:algebraicPartition}, we obtain Proposition \ref{prop:equivCh}.

	\noindent \textbf{Deriving (b) from (a).}  
	
	In \eqref{eqn:compToEven} we take all $x_{2m}= 0$ to get:
	\begin{equation*}
	\begin{split}
	&Z^T_{q,\Theta,w_1,w_2}(x_1,0,x_3,0, \ldots)\\
	&=\dfrac{\langle 1\rangle^T_{q\exp(2y_0),\Theta,w_1,w_2}}{\langle 1\rangle^T_{q,\Theta,w_1,w_2}}\cdot
	Z^T_{q \exp(2y_0),\Theta,w_1,w_2}(0, y_{2},0, y_{4},\ldots),
	\end{split}
	\end{equation*}
	where $\{y_{2j}\}_{j\geq 0}$ are related to $\{x_{2j+1}\}_{j\geq 0}$ by:
	\[y_{2j}=-\sum\limits_{i=0}^{\infty}\dfrac{G_{2i+2}}{(2i+2)!}w^{2i+1} x_{2(j+i)+1}. \]
	This is just \eqref{eqn:y-in-x}.

	Now we prove \eqref{eqn:x-in-y}. We need to represent $\{x_{2j+1}\}_{j\geq 0}$ in terms of $\{y_{2j}\}_{j\geq 0}$ from \eqref{eqn:y-in-x}.
	Equations \eqref{eqn:genG} and \eqref{eqn:genB} in Appendix \ref{app:Gen} give, respectively,
	\begin{equation}\label{eqn:G}
	\begin{split}
	&\sum\limits_{i=0}^{\infty}\left(-\frac{G_{2i+2}}{(2i+2)!} w^{2i+1}\right) z^{2i}=-w\sum\limits_{i=0}^{\infty}\dfrac{G_{2i+2}}{(2i+2)!}   (wz)^{2i}\\
	=&-\dfrac{w}{(wz)^2}\left(\dfrac{2wz}{\exp(wz)+1}-wz\right)=\dfrac{\exp(wz)-1}{z(\exp(wz)+1)},
	\end{split}
	\end{equation}
	and its inverse
	\begin{equation}\label{eqn:B}
	\begin{split}
	&\left(\dfrac{\exp(wz)-1}{z(\exp(wz)+1)}\right)^{-1}\\
	=&z+\dfrac{2z}{\exp(wz)-1}=\dfrac{2}{w}\left(\dfrac{wz}{2}+\dfrac{wz}{\exp(wz)-1}\right)\\
	=&\sum\limits_{i=0}^{\infty}\dfrac{2B_{2i}}{(2i)!} w^{2i-1} z^{2i}.
	\end{split}
	\end{equation}
	It follows from Lemma \ref{lem:deconv} that we can recover $\{x_{2j+1}\}_{j\geq 0}$ from $\{y_{2j}\}_{j\geq 0}$ as follows:
	\[x_{2j+1}=\sum\limits_{i=0}^{\infty}\dfrac{2B_{2i}}{(2i)!}w^{2i-1}y_{2(j+i)}.\]
	This is \eqref{eqn:x-in-y}.
	
	\begin{rmk}
		We can express the even equivariant partition function in terms of the odd equivariant partition function as follows. We take $y_0=0$ in \eqref{eqn:oddToEven} to get:
		\begin{equation}\label{eqn:evenToOdd}
		Z^{T,L_1,\ldots,L_N}_{q,\Theta,w_1,w_2}(0,y_2,0,y_4,\ldots)=Z^{T,L_1,\ldots,L_N}_{q,\Theta,w_1,w_2}(x_1,0,x_3,0,\ldots),
		\end{equation}	
		where 
		\begin{align*}
		x_1&=\sum\limits_{i=1}^{\infty}\dfrac{2B_{2i}}{(2i)!}w^{2i-1}y_{2i}\\
		x_{2j+1}&=\sum\limits_{i=0}^{\infty}\dfrac{2B_{2i}}{(2i)!}w^{2i-1}y_{2(j+i)},
		\end{align*}
		for $j\geq 1$.
		
		In this case, $y_0$ is excluded, and the relationship between $\{x_{2j+1}\}_{j\geq 0}$ and $\{y_{2j}\}_{j\geq 1}$ is not a coordinate transformation.
	\end{rmk}
	
	\noindent \textbf{Establishing (c) by combining (a) and (b).}
	
	Recall from \eqref{eqn:compToEven} in (a) that 
	\begin{equation*}
	\begin{split}
	&Z^{T,L_1,\ldots,L_N}_{q,\Theta,w_1,w_2}(x_1,x_2,x_3,\ldots)\\
	=&\dfrac{\langle 1\rangle^T_{q\exp(2y_0),\Theta,w_1,w_2}}{\langle 1\rangle^T_{q,\Theta,w_1,w_2}}\cdot 
	Z^{T,L_1,\ldots,L_N}_{q\exp(2y_0),\Theta,w_1,w_2}(0,x_2+y_{2},0,x_4+y_{4},\ldots),
	\end{split}
	\end{equation*}
	where
	\[y_{2j}=-\sum\limits_{i=0}^{\infty}\dfrac{G_{2i+2}}{(2i+2)!}w^{2i+1} x_{2(j+i)+1}.\]
	
	We then use \eqref{eqn:evenToOdd} to get:
	\begin{equation*}
	\begin{split}
	&Z^{T,L_1,\ldots,L_N}_{q,\Theta,w_1,w_2}(x_1,x_2,x_3,\ldots)\\
	=&\dfrac{\langle 1\rangle^T_{q\exp(2y_0),\Theta,w_1,w_2}}{\langle 1\rangle^T_{q,\Theta,w_1,w_2}}\cdot 
	Z^{T,L_1,\ldots,L_N}_{q\exp(2y_0),\Theta,w_1,w_2}(\tilde{z}_1,0,\tilde{z}_3,0,\ldots),
	\end{split}
	\end{equation*}
	where
	\begin{align*}
	y_0&=-\sum\limits_{i=0}^{\infty}\dfrac{G_{2i+2}}{(2i+2)!}w^{2i+1} x_{2i+1},\\
	\tilde{z}_1&=\sum\limits_{i=1}^{\infty}\dfrac{2B_{2i}}{(2i)!}w^{2i-1}(x_{2i}+y_{2i})\\
	\tilde{z}_{2j+1}&=\sum\limits_{i=0}^{\infty}\dfrac{2B_{2i}}{(2i)!}w^{2i-1}(x_{2(j+i)}+y_{2(j+i)}),
	\end{align*}
	for $j\geq 1$. 
	
	Now we only need to compute $\{\tilde{z}_{2j+1}\}_{j\geq 0}$. We have 
	\begin{equation}\label{eqn:ztilde}
	\begin{split}
	&\sum\limits_{i=0}^{\infty}\dfrac{2B_{2i}}{(2i)!}w^{2i-1}y_{2(j+i)}\\
	=&\sum\limits_{i=0}^{\infty}\dfrac{2B_{2i}}{(2i)!}w^{2i-1}\sum\limits_{k=0}^{\infty}\dfrac{-G_{2k+2}}{(2k+2)!}w^{2k+1} x_{2(j+i+k)+1},
	\end{split}
	\end{equation}
	Note that the generating series of \[\left\{\dfrac{-G_{2i+2}}{(2i+2)!}w^{2i+1}\right\}_{i\geq 0} \text{ and }\left\{\dfrac{2B_{2i}}{(2i)!}w^{2i-1}\right\}_{i\geq 0}\]
	are \eqref{eqn:G} and \eqref{eqn:B} respectively, which are inverse to each other, and we can use \eqref{eqn:2deconv} in Appendix \ref{app:deconv} to derive that the right-hand side of \eqref{eqn:ztilde} is exactly $x_{2j+1}$. Therefore,
	\begin{align*}
	\tilde{z}_1&=x_1+\sum\limits_{i=1}^{\infty}\dfrac{2B_{2i}}{(2i)!}w^{2i-1}x_{2i}\\
	\tilde{z}_{2j+1}&=x_{2j+1}+\sum\limits_{i=0}^{\infty}\dfrac{2B_{2i}}{(2i)!}w^{2i-1}x_{2(j+i)},
	\end{align*}
	for $j\geq 1$, 
	which completes the proof.

	\subsection{Theorem \ref{thm:degree} and \ref{thm:ChernCharOdd} as consequences of Theorem \ref{thm:OddToEven}}
	
	We prove Theorem \ref{thm:degree}. In the nonequivariant case the free energy is linear in $c_1^2(TS)$, $c_2(TS)$, $c_1(TS)c_1(L_i)$ and $c_1(L_i)c_1(L_j)$, with coefficients $H_1$, $H_2$, $H_{3,i}$ and $H_{4,i,j}$ independent of $S$. What remains to be bounded is the dependence on the odd couplings: $H_2$ and $H_{4,i,j}$ contain no $x_{2k+1}$, $H_{3,i}$ contains them to total degree at most $1$, and $H_1$ to total degree at most $2$.
	\begin{proof}
		Recall that 
		\[Z_{q,\Theta}^{L_1,\ldots,L_N}=\dfrac{\left\langle\prod\limits_{i=1}^{N}\exp\left(\sum\limits_{j=1}^{\infty}x_{i,j}\ch_j^{A_i}\right)\exp\left(\sum\limits_{k=1}^{\infty}x_{k}\ch_{k}\right)\right\rangle_{q,\Theta}}{\left\langle 1\right\rangle_{q,\Theta}}.\]
		That the power series exist, have no constant term and are independent of $S$ follows from Theorem \ref{thm:EGLgen}. 

		By \eqref{eqn:equivCh} in Proposition \ref{prop:equivCh} we have
		\begin{equation*}
		\begin{split}
		&\left\langle\prod_{i=1}^{N}\exp\left(\sum\limits_{j=1}^{\infty}x_{i,j}\ch_j^{A_i}\right)\exp\left(\sum\limits_{k=1}^{\infty}x_{k}\ch_{k}\right)\right\rangle^T_{q,\Theta,w_1,w_2}\\
		=&\left\langle\prod_{i=1}^{N}\exp\left(\sum\limits_{j=1}^{\infty}x_{i,j}\ch_j^{A_i}\right)\exp\left(\sum\limits_{j=1}^{\infty}(x_{2j}+y_{2j})\ch_{2j}\right)\right\rangle^T_{q\exp(2y_0),\Theta,w_1,w_2},
		\end{split}
		\end{equation*}
		where \[y_{2j}= - \sum_{i=1}^\infty \frac{G_{2i}}{(2i)!}w^{2i-1}  x_{2(j+i)-1}.\]

		As stated in Remark \ref{rmk:nonequiv}, to obtain the nonequivariant version, it suffices to consider the degree-two part in the logarithm of \eqref{eqn:equivCh}. Recall that $w=-(w_1+w_2)$ corresponds to $c_1(TS)$. By Corollary \ref{cor:equIde},
		this logarithm is a power series in $x_{2j}$ and $y_{2j}$, $j\geq 0$. Each odd coupling $x_{2k+1}$ occurs linearly in the $y_{2j}$ with $0\le j\le k$, and each occurrence carries a factor of $w$. A monomial of total degree $r$ in the odd couplings therefore carries a factor of $w^r$, and hence cannot contribute to the nonequivariant integral if $r>2$.
		
		More precise bounds follow by counting the factors of $c_1(TS)$ in each monomial in the Chern classes. Since each occurrence of an odd coupling contributes a factor of $c_1(TS)$, the total degree in the odd couplings is bounded by the exponent of $c_1(TS)$ in the corresponding monomial in the Chern classes. Therefore, the total degree in the odd couplings is at most two for terms contributing to $c_1^2(TS)$ and at most one for those contributing to $c_1(TS)c_1(L_i)$. Thus, $H_1$ and $H_{3,i}$ are of total degree at most two and one, respectively, in the odd couplings. On the other hand, neither $c_2(TS)$ nor $c_1(L_i)c_1(L_j)$ contains a factor of $c_1(TS)$, so $H_2$ and $H_{4,i,j}$ are independent of the odd couplings.
	\end{proof}
	
	Theorem \ref{thm:ChernCharOdd} follows directly from Theorem \ref{thm:degree}, and it reveals a simple structure of the odd partition function: the free energy has degree at most 2. The argument used for the odd partition function here does not carry over to the even partition function, since the coordinate transformation in \eqref{eqn:y-in-x} involves $w^{-1}$, causing the above method to fail.

	\section{Chern character numbers}\label{sec:ChernChar}
	
	Throughout this section we take $\Theta=1$ and only consider the case in which tautological bundles are not included. The correlators 
	\[\langle \ch_{n_1}\cdots \ch_{n_m}\rangle_{q,1}=\sum\limits_{n=1}^{\infty}q^n\int_{S^{[n]}}\ch_{n_1}({TS^{[n]}})\cdots \ch_{n_m}({TS^{[n]}})\]
	are Chern character numbers, $\langle 1\rangle_{q,1} =1$, and 
	\begin{equation}\label{eqn:vacuum11}
	\begin{split}
	&\langle 1\rangle_{q,\Theta,w_1,w_2}\\
	=&\sum_{\mu}q^{|\mu|}
	\dfrac{1}{\prod_{s \in \mu}(l(s)w_1-(a(s)+1)w_2)(-(l(s)+1)w_1+a(s)w_2)}\\
	=&\exp \left( \frac{q}{w_1w_2}\right)=\exp \left(  q\int^T_{\bC^2}1\right),
	\end{split}
	\end{equation}
	where the second identity can be deduced from Proposition~3.2 in \cite{Wang-Zhou}.

	\subsection{Generating series of Chern character numbers with only odd terms}\label{subsec:ChernChar}
	
	We first consider the case of $Z_{q,\Theta}(x_1,0,0,\ldots)$ as a warm-up.
	
	\begin{proposition}\label{prop:ChernCh1}
		\begin{equation}
		\begin{split}
		&Z_{q,1}(x_1,0,0,\ldots)=\sum\limits_{n=0}^{\infty}q^n\int_{S^{[n]}}\exp\left(x_1\ch_1(TS^{[n]})\right)\\
		=&\exp \left(q\int_{S}\exp(x_1\ch_1(TS))\right).
		\end{split}
		\end{equation}
	\end{proposition}
	
	\begin{proof} It suffices to establish the equivariant version.
		\begin{equation}\label{eqn:equivChernCh1}
		\begin{split}
		&Z^T_{q,\Theta,w_1,w_2}(x_1,0,0,\ldots)\\
		=&\dfrac{\langle 1\rangle^T_{q\exp(wx_1),\Theta,w_1,w_2}}{\langle 1\rangle^T_{q,\Theta,w_1,w_2}}\cdot Z^T_{q Q(x_1,x_3,\ldots),\Theta,w_1,w_2}(0,0,\ldots)\\
		=&\langle 1\rangle^T_{q\exp(wx_1),\Theta,w_1,w_2}\\
		=&\exp\left(\dfrac{q\exp(x_1w)}{w_1w_2}\right)=\exp\left(q\int_{\bC^2}^T\exp(x_1\ch_1^T(\bC^2))\right).
		\end{split}
		\end{equation}
	\end{proof}
	
	We obtain the following corollary:
	\begin{corollary}\label{cor:ch1}
		We have
		\[\sum\limits_{n=0}^{\infty}q^n\int_{S^{[n]}}\exp\left(x_1\ch_1(TS^{[n]})\right)=\exp\left(\dfrac{qx_1^2\int_{S}\ch_1^{2}(TS)}{2}\right).\]
	\end{corollary}
	
	For odd Chern characters, a similar result is given in Theorem \ref{thm:ChernCharOdd0}: when $\Theta=1$, with the even couplings set to zero, only the quadratic terms of the free energy survive. Now we prove Theorem~\ref{thm:ChernCharOdd0} stated in Section~\ref{sec:Intro}.
	\begin{proof}
		Note that when $\Theta=1$, $\langle 1 \rangle_{q,1}=1$, and we have
		\begin{equation*}\label{eqn:Zkl}
		\begin{split}
		&Z_{q,1}(x_1,0,x_3,0,\ldots)\\
		=&\sum\limits_{n=0}^{\infty}q^n\int_{S^{[n]}}\exp\left(\sum\limits_{i=1}^{\infty}x_{2i-1}\ch_{2i-1}(TS^{[n]})\right).
		\end{split}
		\end{equation*}
		Therefore, $\langle \ch_{2i_1-1}\cdots \ch_{2i_m-1}\rangle^{\prime}_{q,1}$ can be expressed as
		\[\begin{cases}
	    q^n\displaystyle\int_{S^{[n]}}\ch_{2i_1-1}(TS^{[n]})\cdots \ch_{2i_m-1}(TS^{[n]}),& m\text{ is odd},\\
		0,& m\text{ is even},
		\end{cases}\]
		where $2n=2(i_1+\cdots +i_m)-m$.
		Using the relationship between correlators and connected correlators, we have
		\begin{equation*}
		\langle \ch_{2i-1}\rangle^{\prime}_{\mathrm{C},q,1}=\langle \ch_{2i-1}\rangle^{\prime}_{q,1}=0,
		\end{equation*}
		\begin{equation*}
		\begin{split}
		&\langle \ch_{2i-1}\ch_{2j-1}\rangle^{\prime}_{\mathrm{C},q,1}=\langle \ch_{2i-1}\ch_{2j-1}\rangle^{\prime}_{q,1}-\langle \ch_{2i-1}\rangle^{\prime}_{q,1}\langle \ch_{2j-1}\rangle^{\prime}_{q,1}\\
		=&q^{i+j-1}\displaystyle\int_{S^{[i+j-1]}}\ch_{2i-1}(TS^{[i+j-1]})\ch_{2j-1}(TS^{[i+j-1]}).
		\end{split}
		\end{equation*}
		Setting \[A_{i,j}=\displaystyle\int_{S^{[i+j-1]}}\ch_{2i-1}(TS^{[i+j-1]})\ch_{2j-1}(TS^{[i+j-1]}),\]
		we obtain from Theorem \ref{thm:ChernCharOdd} that 
		\[Z_{q,1}(x_1,0,x_3,0,\ldots)
		=\exp\left(\dfrac12 \sum\limits_{i,j\geq 1}A_{i,j}x_{2i-1}x_{2j-1}q^{i+j-1}\right).\]
		
		It follows from Theorem \ref{thm:degree} that 
		\[\dfrac12 \sum\limits_{i,j\geq 1}A_{i,j}x_{2i-1}x_{2j-1}q^{i+j-1}=c_1^2(TS)H_1\]
		with $H_1$ independent of $S$. Now we choose $S$ with $c_1^2(TS)\neq 0$. For any positive integers $i$ and $j$,
		\[B_{i,j}=\dfrac{A_{i,j}}{2c_1^2(TS)}\]
		is independent of $S$.
		This completes the proof.
	\end{proof}
	
	We carry out direct calculations for $(\bP^2)^{[n]}$ ($n\leq 9$) by localization. These calculations lead to the following corollary:
	\begin{cor}
		\begin{equation*}\label{eqn:Chernchar13579}
		\begin{split}
		&Z_{q,1}(x_1,0,x_3,0,x_5,0,x_7,0,x_9,0,0,\ldots)\\
		=&\exp\left(c_1^2(TS)\left(\dfrac{1}{2}x_1^2 q+ \dfrac{7}{6}x_3^2 q^3+ \dfrac{33}{80}x_5^2 q^5+ \dfrac{3743}{90720}x_7^2 q^7+ \dfrac{2033}{1306368}x_9^2 q^9\right.\right. \\
&- \dfrac{3}{2}x_1x_3 q^2+ \dfrac{5}{6}x_1x_5 q^3- \dfrac{35}{144}x_1x_7 q^4- \dfrac{65}{48}x_3x_5 q^4+ \dfrac{49}{120}x_3x_7 q^5 \\
&\left.\left.- \dfrac{371}{1440}x_5x_7 q^6+ \dfrac{983}{20160}x_5x_9 q^7 - \dfrac{2053}{129024}x_7x_9 q^8\right)\right).
		\end{split}
		\end{equation*}
	\end{cor}
	Our computation shows that the matrix $(B_{i,j})_{1\leq i,j\leq m}$ is positive-definite for $m\leq 5$. Motivated by this observation, we propose the following conjecture:
	\begin{Conjecture}\label{conj:positiveDefinite}
		Given any positive integer $m$, the matrix $(B_{i,j})_{1\leq i,j\leq m}$ is a positive-definite matrix. Moreover, the Cholesky decomposition of $(B_{i,j})$ has the explicit form $(B_{i,j})=L\cdot L^T$, where $L$ is a lower-triangular matrix with 
		\[L_{i,j}=\begin{cases}
		\dfrac{(-1)^{i+j}\binom{2i-1}{i-j}^2\sqrt{2j-1}}{(2i-1)!} & \text{if } j\leq i, \\
		0 & \text{if } j>i.
		\end{cases}\]
	\end{Conjecture}

	Assuming Conjecture \ref{conj:positiveDefinite} holds, the free energy in this case is a positive-definite quadratic form. Let \[y_j=\sum\limits_{i=j}^{\infty}\dfrac{(-1)^{i+j}\binom{2i-1}{i-j}^2\sqrt{2j-1}}{(2i-1)!} q^{i-1}x_i.\] Then we have
	\begin{equation*}
F_{q,1}(x_1,0,x_3,0,\ldots)
=\dfrac{qc_1^2(TS)}{2}\sum\limits_{j\geq 1}y_j^2.
\end{equation*}

	In order to express $x_i$ in terms of $y_j$, we need to compute the inverse of the matrix $L$. This infinite lower-triangular matrix $L$ can be written as a product of a diagonal matrix $D_1$, a lower-triangular matrix $\tilde{L}$, and a diagonal matrix $D_2$, where $D_1$ has diagonal entries $\dfrac{(-1)^i}{(2i-1)!}$, $\tilde{L}$ has entries $\tilde{L}_{i,j}=\binom{2i-1}{i-j}^2$, and $D_2$ has diagonal entries $(-1)^j\sqrt{2j-1}$. The inverses of $D_1$ and $D_2$ are easy to compute: the inverse of $D_1$ is a diagonal matrix with entries $(-1)^i(2i-1)!$, and the inverse of $D_2$ is a diagonal matrix with entries $\dfrac{(-1)^j}{\sqrt{2j-1}}$. We can determine the inverse $\tilde{L}^{-1}=(M_{i,j})$ of $\tilde{L}$ as follows: $\tilde{L}^{-1}$ is a lower-triangular matrix with
	\begin{align*}
		M_{i,1}\tilde{L}_{1,1}+M_{i,2}\tilde{L}_{2,1}+\cdots +M_{i,i}\tilde{L}_{i,1}=&0,\\
		M_{i,2}\tilde{L}_{2,2}+\cdots +M_{i,i}\tilde{L}_{i,2}=&0,\\
		\cdots\cdots &\\
		M_{i,i}\tilde{L}_{i,i}=&1
		\end{align*}
		for $j<i$.
		Then $M_{i,j}$ can be determined by induction
		\begin{equation}\label{eqn:Mij}
			\begin{split}
		M_{i,j}=&-\dfrac{M_{i,j+1}\tilde{L}_{j+1,j}+M_{i,j+2}\tilde{L}_{j+2,j}+\cdots +M_{i,i}\tilde{L}_{i,j}}{\tilde{L}_{j,j}}\\
		=&-\sum\limits_{m=1}^{i-j}\binom{2(j+m)-1}{m}^2M_{i,j+m},
			\end{split}
		\end{equation}
		for $j<i$, and the initial condition is $M_{i,i}=1$. It is difficult to find a closed formula for $M_{i,j}$. As a result, we have not been able to use this approach to obtain closed formulas for $x_i$ in terms of $y_j$, or for the inverses of $L$ or $LL^T$. Nevertheless, we can establish several interesting results concerning their integrality.

		\begin{proposition}\label{prop:integer}
		The inverse of $\tilde{L}$ is a lower-triangular matrix $\tilde{L}^{-1}=(M_{i,j})$, where $M_{i,j}=(-1)^{i-j}a_{i,j}$, and for $i\geq j$, $a_{i,j}$ is a positive integer.
		\end{proposition}

		The proof is given in Appendix \ref{app:integer}.

		\begin{corollary}
		The inverse of $L$ is a lower-triangular matrix whose $(i,j)$ entries for $j\leq i$ can be written as $\sqrt{2j-1}l_{i,j}$, where $l_{i,j}$ is a positive integer. Consequently, the inverse of $B$ is a matrix of integers.
		\end{corollary}

		\subsection{Remarks on even Chern characters}
		Note that in Theorem \ref{thm:ChernCharOdd} and Theorem \ref{thm:ChernCharOdd0} we only discuss odd Chern characters. 
		When even Chern characters are also considered, 
		in the equivariant case, the computations can be reduced to the case with only odd Chern characters. 
		Unfortunately, for the nonequivariant case,
		the situation is much more involved.
		Let us compare this with the conjectural formula for correlators with only even Chern characters
		on the Hilbert schemes of K3 surfaces. 
		When we consider a K3 surface $S$, both Theorem \ref{thm:ChernCharOdd} and Theorem \ref{thm:ChernCharOdd0} become trivial since $S^{[n]}$ is hyperKähler (see \cite[Théorème 3]{beauville1983varietes}) and thus $c_{2k-1}(TS^{[n]})=0$ for $k\geq 1$. For Hilbert schemes of points on a K3 surface $S$, the integral of the top Chern character has been computed explicitly in \cite{Oberdieck-Song-Voisin2022HilbertSchK3}:
		\[\displaystyle\int_{S^{[n]}}\ch_{2n}(TS^{[n]})=(-1)^n\dfrac{c_2(TS)}{24}\dfrac{(2n+2)!}{(n!)^4(2n-1)}.\]
		Moreover, a conjectural formula for the partition function of Chern character numbers for Hilbert schemes of points on a K3 surface was proposed in \cite{Oberdieck2021ONTC} and has not yet been verified: 
		\begin{equation}\label{eqn:CharEven}
		\sum\limits_{n=0}^{\infty}Q^n\int_{S^{[n]}}\exp\left(\sum\limits_{k=1}^{\infty}t_k\ch_k(TS^{[n]})\right)=-\frac{Q^2}{q^2} \frac{d q}{d Q} \exp (24 \mathcal{M}(q)),
		\end{equation}
		where $Q=-q \exp (2 \mathcal{L}(q))$,
		\begin{equation*}
		\begin{split}
		&\mathcal{L}(q)\\=&\sum_{r \geq 1}(-1)^r 2^{r-1} \sum_{\substack{k_1, \ldots, k_r \\ \ell_1, \ldots, \ell_r}} \frac{t_{2\left(k_1+\ell_r\right)} t_{2\left(k_2+\ell_1\right)} \cdots t_{2\left(k_r+\ell_{r-1}\right)} q^{\sum_i\left(k_i+\ell_i\right)}}{\left(\prod_{i=1}^{r-1} k_{i}!\left(k_i-1\right)!\ell_{i}!\left(\ell_i-1\right)!\left(k_i+\ell_i\right)\right) k_{r}!^2 \ell_{r}!^2}
		\end{split}
		\end{equation*}
		for the $k_i, \ell_i$ running over all non-negative integers, not all zero, such that $k_i \geq 1$ and $\ell_i \geq 1$ for all $i \leq r-1$, and
		\[\begin{aligned}
		\mathcal{M}(q)=\sum_{r \geq 1} \frac{2^{r-1}}{r} \sum_{\substack{k_1, \ldots, k_r \geq 0 \\ \ell_1, \ldots, \ell_r \geq 1}} & \frac{t_{2\left(k_1+\ell_r\right)} t_{2\left(k_2+\ell_1\right)} \cdots t_{2\left(k_r+\ell_{r-1}\right)} q^{\sum_i\left(k_i+\ell_i\right)}}{\left(\prod_{i=1}^r\left(k_i+\ell_i\right) k_{i}!^2 \ell_{i}!\left(\ell_i-1\right)!\right)}\\
		\cdot &\left(\ell_1 \cdots \ell_r+(-1)^r k_1 \cdots k_r\right) .
		\end{aligned}\]
		
		In fact, all odd Chern characters vanish for Hilbert schemes of points on a K3 surface, 
		and \eqref{eqn:CharEven} only involves even Chern characters. 
		Using the notation in this paper, \eqref{eqn:CharEven} can be rewritten as
		\[
		Z_{q,1}(0,x_2,0,x_4,0,\ldots)=-\frac{Q^2}{q^2} \frac{d q}{d Q} \exp (24 \mathcal{M}(q))
		\]
		for a K3 surface.
		Therefore, the conjectural formula \eqref{eqn:CharEven} and Theorem \ref{thm:ChernCharOdd0} are in striking contrast. 
		It would be interesting to find a combination of them.

	\subsection{Generating series of Chern character numbers involving even terms}\label{subsec:ChernCharEven}
	
	It remains unclear how to treat the general case when even Chern characters are involved. However, we can derive some generating series from Theorem \ref{thm:degree}. For example, by comparing the coefficients of $x_{2m-1}^{2N}x_{2l}$ we have
	\begin{equation}\label{eqn:ChernCharEven1}
	\begin{split}
	&\sum\limits_{N=0}^{\infty}\dfrac{q^{N(2m-1)}}{(2N)!}\int_{S^{[N(2m-1)+l]}}\ch_{2m-1}^{2N}(TS^{[N(2m-1)+l]})\ch_{2l}(TS^{[N(2m-1)+l]})\\
	=&\left(a_1c_1^2(TS)q^{2m-1}+a_2c_1^2(TS)+a_3c_2(TS)\right)
	\exp\left(a_4c_1^2(TS)q^{2m-1}\right)\\
	=&\left(\dfrac{q^{2m-1}}{2}\left(\int_{S^{[2m+l-1]}}\ch_{2m-1}^2(TS^{[2m+l-1]})\ch_{2l}(TS^{[2m+l-1]})\right.\right.\\
	&\left.\left.-\int_{S^{[2m-1]}}\ch_{2m-1}^2(TS^{[2m-1]})\cdot \int_{S^{[l]}}\ch_{2l}(TS^{[l]})\right)+\int_{S^{[l]}}\ch_{2l}(TS^{[l]})\right)\\
	&\cdot\exp\left(\dfrac{q^{2m-1}}{2}\int_{S^{[2m-1]}}\ch_{2m-1}^2(TS^{[2m-1]})\right)
	\end{split}
	\end{equation}

	We have computed the Chern character numbers of $(\bP^2)^{[n]}$ and $(\bP^1\times\bP^1)^{[n]}$ up to $n=5$, and some of the coefficients in \eqref{eqn:ChernCharEven1} can be determined. Here are some examples:

	\begin{equation}\label{eqn:Chernchar12}
	\begin{split}
	&\sum\limits_{N=0}^{\infty}\dfrac{q^N}{(2N)!}\int_{S^{[N+1]}}\ch_1^{2N}(TS^{[N+1]})\ch_2(TS^{[N+1]})\\
	=&\left(-3qc_1^2(TS)+\dfrac12 c_1^2(TS)-c_2(TS)\right)\exp\left(\dfrac{q}{2}c_1^2(TS)\right).
	\end{split}
	\end{equation}
	
	\begin{equation}\label{eqn:Chernchar14}
	\begin{split}
	&\sum\limits_{N=0}^{\infty}\dfrac{q^N}{(2N)!}\int_{S^{[N+2]}}\ch_1^{2N}(TS^{[N+2]})\ch_4(TS^{[N+2]})\\
	=&\left(\dfrac{5}{2}qc_1^2(TS)-\dfrac{5}{12}c_1^2(TS)+\dfrac{5}{8}c_2(TS)\right)\exp\left(\dfrac{q}{2}c_1^2(TS)\right).
	\end{split}
	\end{equation}
	
	\begin{equation}\label{eqn:Chernchar16}
	\begin{split}
	&\sum\limits_{N=0}^{\infty}\dfrac{q^N}{(2N)!}\int_{S^{[N+3]}}\ch_1^{2N}(TS^{[N+3]})\ch_6(TS^{[N+3]})\\
	=&\left(-\dfrac{35}{36}qc_1^2(TS)+\dfrac{91}{540}c_1^2(TS)-\dfrac{7}{27}c_2(TS)\right)\exp\left(\dfrac{q}{2}c_1^2(TS)\right).
	\end{split}
	\end{equation}

	\begin{equation}\label{eqn:Chernchar18}
	\begin{split}
	&\sum\limits_{N=0}^{\infty}\dfrac{q^N}{(2N)!}\int_{S^{[N+4]}}\ch_1^{2N}(TS^{[N+4]})\ch_8(TS^{[N+4]})\\
	=&\left(\dfrac{7}{32}qc_1^2(TS)-\dfrac{67}{1680}c_1^2(TS)+\dfrac{25}{384}c_2(TS)\right)\exp\left(\dfrac{q}{2}c_1^2(TS)\right).
	\end{split}
	\end{equation}
	
	\begin{equation}\label{eqn:Chernchar32}
	\begin{split}
	&\sum\limits_{N=0}^{\infty}\dfrac{q^{3N}}{(2N)!}\int_{S^{[3N+1]}}\ch_3^{2N}(TS^{[3N+1]})\ch_2(TS^{[3N+1]})\\
	=&\left(-\dfrac{59}{4}q^3c_1^2(TS)+\dfrac12 c_1^2(TS)-c_2(TS)\right)\exp\left(\dfrac{7q^3}{6}c_1^2(TS)\right).
	\end{split}
	\end{equation}

	\section{Chern numbers and quasimodular forms}\label{sec:quasimodular}
	Throughout this section, $\Theta$ is set to be $c$ or $c_x$. The correlators are Chern numbers
	\begin{equation*}
	\langle \ch_{n_1}\cdots \ch_{n_m}\rangle_{q,c}=\sum\limits_{n=0}^{\infty} q^n \int_{S^{[n]}}\ch_{n_1}(TS^{[n]})\cdots \ch_{n_m}(TS^{[n]})c(TS^{[n]}),
	\end{equation*}
	and 
	\begin{equation*}
	\begin{split}
	\langle 1 \rangle_{q,c}=&\sum\limits_{n=0}^{\infty} q^n \int_{S^{[n]}}c(TS^{[n]})=\sum\limits_{n=1}^{\infty}\chi(S^{[n]})q^n\\
	=&\prod\limits_{k=1}^{\infty}(1-q^k)^{-\chi(S)}=q^{\frac{\chi(S)}{24}}\cdot\eta(q)^{-\chi(S)}.
	\end{split}
	\end{equation*}
	The goal of this section is to relate these Chern numbers and their equivariant versions to quasimodular forms. We start with the calculation of $\langle 1 \rangle^T_{q,c_x,w_1,w_2}$.
	
	\begin{lemma}\label{lem:totalChern}
		The following combinatorial identity holds:
		\begin{equation}\label{eqn:totalChern}
		\begin{split}
		&\sum\limits_{\mu\in\mathcal{P}}q^{|\mu|}\prod_{s \in \mu}\dfrac{(x+l(s)w_1-(a(s)+1)w_2))(x-(l(s)+1)w_1+a(s)w_2))}{(l(s)w_1-(a(s)+1)w_2)(-(l(s)+1)w_1+a(s)w_2)}\\
		=&\exp\left(\sum\limits_{n=1}^{\infty}\dfrac{q^n(x-w_1)(x-w_2)}{n(1-q^n)w_1w_2}\right)\\
		=&\prod\limits_{k=1}^{\infty}(1-q^k)^{-\frac{(x-w_1)(x-w_2)}{w_1w_2}}.
		\end{split}
		\end{equation}
	\end{lemma}
	
	\begin{proof}
		In \cite{Li-Liu-Zho}, the following identity has been established:
		\[\sum\limits_{n=0}^{\infty}q^n\chi_y((\bC^2)^{[n]})(t_1,t_2)=\exp\left(\sum\limits_{n=1}^{\infty}\dfrac{q^n}{n}\dfrac{\chi_{y^n}(\bC^2)(t_1^n,t_2^n)}{1-y^nq^n}\right),\]
		i.e.
		\begin{equation*}
		\begin{split}
		&\sum\limits_{\mu\in\mathcal{P}}q^{|\mu|}\prod_{s \in \mu}\dfrac{(1-yt^{-(l(s)w_1+(-a(s))w_2)})(1-yt^{-(-(l(s)+1)w_1+a(s)w_2)})}{(1-t^{-(l(s)w_1+(-a(s))w_2)})(1-t^{-(-(l(s)+1)w_1+a(s)w_2)})}\\
		=&\exp\left(\sum\limits_{n=1}^{\infty}\dfrac{q^n(1-y^nt_1^n)(1-y^nt_2^n)}{n(1-y^nq^n)(1-t_1^n)(1-t_2^n)}\right).
		\end{split}
		\end{equation*}
		Let $y=\exp(-\beta x)$, $t_1=\exp(\beta w_1)$, and $t_2=\exp(\beta w_2)$. Take $\beta\rightarrow 0$ on both sides of the above identity, and we have
		\begin{equation*}
		\begin{split}
		&\sum\limits_{\mu\in\mathcal{P}}q^{|\mu|}\prod_{s \in \mu}\dfrac{(x+l(s)w_1-(a(s)+1)w_2))(x-(l(s)+1)w_1+a(s)w_2))}{(l(s)w_1-(a(s)+1)w_2)(-(l(s)+1)w_1+a(s)w_2)}\\
		=&\exp\left(\sum\limits_{n=1}^{\infty}\dfrac{q^n(x-w_1)(x-w_2)}{n(1-q^n)w_1w_2}\right)\\
		=&\exp\left(\sum\limits_{n=1}^{\infty}\dfrac{q^n}{n(1-q^n)}\cdot \dfrac{(x-w_1)(x-w_2)}{w_1w_2}\right)\\
		=&\exp\left(\dfrac{(x-w_1)(x-w_2)}{w_1w_2}\sum\limits_{n=1}^{\infty}\sum\limits_{k=1}^{\infty}\dfrac{q^{kn}}{n}\right)\\
		=&\exp\left(-\dfrac{(x-w_1)(x-w_2)}{w_1w_2}\sum\limits_{k=1}^{\infty}\log(1-q^k)\right)\\
		=&\prod\limits_{k=1}^{\infty}(1-q^k)^{-\frac{(x-w_1)(x-w_2)}{w_1w_2}}.
		\end{split}
		\end{equation*}
	\end{proof}
	
	Then we have:
	\begin{proposition}\label{prop:totalChernXEquiv}
		\begin{equation}\label{eqn:totalChernXEquiv}
		\begin{split}
		\langle 1 \rangle^T_{q,c_x,w_1,w_2}
		=\exp\left(\sum\limits_{n=1}^{\infty}\dfrac{q^n c^T_x(T\bC^2)}{n(1-q^n)}\right)
		=\prod\limits_{k=1}^{\infty}(1-q^k)^{-c^T_x(T\bC^2)}.
		\end{split}
		\end{equation}
	\end{proposition}
	
	\begin{rmk}
		Let $x=1$ in \eqref{eqn:totalChernXEquiv}, and we have
		\begin{equation}\label{eqn:totalChernEquiv}
		\begin{split}
		\langle 1 \rangle^T_{q,c,w_1,w_2}
		=\exp\left(\sum\limits_{n=1}^{\infty}\dfrac{q^n c^T(\bC^2)}{n(1-q^n)}\right)
		=\prod\limits_{k=1}^{\infty}(1-q^k)^{-c^T(\bC^2)}.
		\end{split}
		\end{equation}
		The nonequivariant version of \eqref{eqn:totalChernEquiv} is indeed G\"ottsche's formula \eqref{eqn:Gottsche}.
	\end{rmk}

	\subsection{Proof of Qin's conjecture}\label{sec:Okounkov}
	In this section, we prove Theorem \ref{thm:EquivQin} and Theorem \ref{thm:Qin}, which verifies Qin's conjecture \cite{Qin-AQuick} in the equivariant and nonequivariant settings respectively. With Qin's conjecture proven, Okounkov's conjecture is valid for surfaces with numerically trivial canonical classes. In particular, it holds for K3 surfaces.

	For equivariant line bundles $L_i \ (1\leq i\leq N)$ on $\bC^2$, where $L_i$ has weight $A_i=(a_{i,1},a_{i,2})$, we have
	\begin{equation}\label{eqn:generalized}
	\begin{split}
	&\left\langle\prod_{i=1}^{N}\exp(\sum\limits_{j=1}^{\infty}x_{i,j}\ch_j^{A_i}) \exp(\sum\limits_{j=1}^{\infty}x_j\ch_j)\right\rangle^T_{q,c_x,w_1,w_2}\\
	=&\sum\limits_{\mu\in\mathcal{P}}q^{|\mu|}\prod_{s \in \mu}\exp\Bigg(\sum\limits_{i=1}^{N}\sum\limits_{j=1}^{\infty}\dfrac{x_{i,j}}{j!}((l^{\prime}(s)+a_{i,1})w_1\\
	&+(a^{\prime}(s)+a_{i,2})w_2)^j\Bigg)\\
	\cdot &\exp\Bigg(\sum\limits_{j=1}^{\infty}\dfrac{x_j}{j!}((l(s)w_1-(a(s)+1)w_2)^j\\
	&+(-(l(s)+1)w_1+a(s)w_2)^j)\Bigg)\\
	\cdot 
	&\dfrac{(x+l(s)w_1-(a(s)+1)w_2)(x-(l(s)+1)w_1+a(s)w_2)}{(l(s)w_1-(a(s)+1)w_2)(-(l(s)+1)w_1+a(s)w_2)}.
	\end{split}
	\end{equation}
	Setting $-w_1=w_2=\hbar$, we obtain $(l^{\prime}(s)+a_{i,1})w_1+(a^{\prime}(s)+a_{i,2})w_2=-c(s)\hbar+(a_{i,1}-a_{i,2})\hbar$, and \eqref{eqn:generalized} becomes
	\begin{equation*}\label{eqn:generalizedHbar}
	\begin{split}
	&\left\langle\prod_{i=1}^{N}\exp\left(\sum\limits_{j=1}^{\infty}x_{i,j}\ch_j^{A_N}\right) \exp\left(\sum\limits_{j=1}^{\infty}x_j\ch_j\right)\right\rangle^T_{q,c_x,-\hbar,\hbar}\\
	=&\sum\limits_{\mu\in\mathcal{P}}q^{|\mu|}\prod_{s \in \mu}\exp\left(\sum\limits_{i=1}^{N}\sum\limits_{j=1}^{\infty}\dfrac{x_{i,j}}{j!}(c(s)\hbar+(-a_{i,1}+a_{i,2})\hbar)^j\right)\\
	\cdot &\exp \left(\sum\limits_{j=1}^{\infty}
	\dfrac{2x_{2j}h^{2j}(s)\hbar^{2j}}{(2j)!} \right)\cdot \dfrac{(x+h(s)\hbar)(x-h(s)\hbar)}{-h^2(s)\hbar^2}.
	\end{split}
	\end{equation*}
	Following the approach of \cite{Zhou2018OnqO}, we obtain the following formula:
	\begin{equation}\label{eqn:compChA}
	\begin{split}
	&\sum\limits_{s\in\mu}(c(s)\hbar+(-a_{i,1}+a_{i,2})\hbar)^j\\
	=&\sum\limits_{s\in\mu}\sum\limits_{k=0}^{j}\binom{j}{k}(-a_{i,1}+a_{i,2})^{j-k}c^{k}(s)\hbar^j\\
	=&\sum\limits_{k=0}^{j}\binom{j}{k}(-a_{i,1}+a_{i,2})^{j-k}U_{k+1}(\mu)\hbar^j,
	\end{split}
	\end{equation}
	where $U_{k+1}(\mu)$ is the content moment defined in \eqref{eqn:contentG} in Section \ref{subsec:hook}. 
	We also have
	\begin{equation}\label{eqn:compOnePara}
	\begin{split}
	&\dfrac{(x-h(s)\hbar)(x+h(s)\hbar)}{-h^2(s)\hbar^2}=1-\dfrac{x^2}{h^2(s)\hbar^2}\\
	=&\exp\left(-\sum\limits_{k=1}^{\infty}\dfrac{x^{2k}}{kh^{2k}(s)\hbar^{2k}}\right),
	\end{split}
	\end{equation}
	and
	Using Proposition \ref{prop:totalChernXEquiv} we obtain
	\begin{equation}\label{eqn:onePara1}
	\begin{split}
	&\langle 1 \rangle_{q,c_x,-\hbar,\hbar}=\exp\left(\sum\limits_{n=1}^{\infty}\dfrac{q^n}{n(1-q^n)}\cdot\dfrac{(x+\hbar)(x-\hbar)}{-\hbar^2}\right)\\
	=&\exp\left(\sum\limits_{n=1}^{\infty}\dfrac{q^n}{n(1-q^n)}\cdot\left(1-\dfrac{x^2}{\hbar^2}\right)\right)=\prod_{k=1}^{\infty}(1-q^k)^{\frac{x^2}{\hbar^2}-1}.
	\end{split}
	\end{equation}
	We have the following lemma:
	\begin{lemma}\label{lem:generalizedS1}
	\begin{equation}\label{eqn:generalizedS1}
	\begin{split}
	&Z^{T,L_1,\ldots,L_N}_{q,c_x,-\hbar,\hbar}\\
	=&\prod_{k=1}^{\infty}(1-q^k)^{1-\frac{x^2}{\hbar^2}}\\
	&\cdot \sum\limits_{\mu\in\mathcal{P}}q^{|\mu|}\exp\left(\sum\limits_{i=1}^{N}\sum\limits_{j=1}^{\infty}\dfrac{x_{i,j}}{j!}\sum\limits_{k=0}^{j}\binom{j}{k}(-a_{i,1}+a_{i,2})^{j-k}U_{k+1}(\mu)\hbar^j\right)\\
	&\cdot \exp\left(\sum\limits_{j=1}^{\infty}\dfrac{2x_{2j}\hbar^{2j}T_{2j+1}(\mu)}{(2j)!}\right) \cdot 
	\exp\left(-\sum\limits_{k=1}^{\infty}\dfrac{x^{2k}T_{-(2k-1)}(\mu)}{k\hbar^{2k}}\right).
	\end{split}
	\end{equation}
	\end{lemma}

	Now we are ready to prove Theorem \ref{thm:EquivQin}. We begin with the following lemma, which is essentially a reformulation of Theorem 2 in \cite{Carlsson2012VertexOA}:

	\begin{lemma}\label{lem:Carlsson}
		For nonnegative integers $k_1,\ldots,k_N$, 
		\[\prod_{k=1}^{\infty}(1-q^k)^{1-y^2}\sum\limits_{\mu\in\mathcal{P}}q^{|\mu|}\prod_{i=1}^{N}\dfrac{U_{k_i+1}}{k_i!}\cdot\exp\left(-\sum\limits_{k=1}^{\infty}\dfrac{y^{2k}T_{-(2k-1)}}{k}\right)\]
		lies in $\mathbf{QM}[y^2]$, with coefficients of weight at most $\sum\limits_{i=1}^{N}(k_i+2)$.
	\end{lemma}
	\begin{proof}
		Note that
		\begin{equation*}
		\begin{split}
		&\prod_{k=1}^{\infty}(1-q^k)^{1-y^2}\sum\limits_{\mu\in\mathcal{P}}q^{|\mu|}\prod_{i=1}^{N}\dfrac{U_{k_i+1}}{k_i!}\cdot\exp\left(-\sum\limits_{k=1}^{\infty}\dfrac{y^{2k}T_{-(2k-1)}}{k}\right)\\
		=&\prod_{k=1}^{\infty}(1-q^k)^{1-y^2}\sum\limits_{\mu\in\mathcal{P}}q^{|\mu|}\prod_{i=1}^{N}\sum\limits_{s\in\mu}\dfrac{c^{k_i}(s)}{k_i!}\cdot\prod_{s\in\mu}\dfrac{h^2(s)-y^2}{h^2(s)},
		\end{split}
		\end{equation*}
		and the conclusion of this lemma is Theorem 2 in \cite{Carlsson2012VertexOA}. 
	\end{proof}
	Note that by the explicit formula \eqref{eqn:U} of $U_{p}$, we know that $U_{p}$ is of weight $p+1$, and the $Q_{n}$ and the $U_p$ can be expressed in terms of each other. Therefore, $\Lambda^*$ of shifted symmetric functions is also generated by $U_{p}$'s. Lemma \ref{lem:Carlsson} implies the following theorem:
	\begin{theorem}\label{thm:shifted}
		For any shifted symmetric function $f$ of weight $d$,
		\begin{equation}\label{eqn:shifted}
		\prod_{k=1}^{\infty}(1-q^k)^{1-y^2}\sum\limits_{\mu\in\mathcal{P}}q^{|\mu|}f(\mu)\exp\left(-\sum\limits_{k=1}^{\infty}\dfrac{y^{2k}T_{-(2k-1)}}{k}\right)
		\end{equation}
		lies in $\mathbf{QM}[y^2]$, with coefficients of weight at most $d$.
	\end{theorem}

	\begin{proof}[Proof of Theorem \ref{thm:EquivQin} and Theorem \ref{thm:Qin}]
	By setting $y=x\slash \hbar$ in \eqref{eqn:generalizedS1}, and noting that both $T_p$ and $U_p$ are shifted symmetric functions of weight $p+1$, Theorem \ref{thm:EquivQin} follows from Theorem \ref{thm:shifted} directly. For Theorem \ref{thm:Qin}, our idea is that the connected correlators can be obtained from the corresponding equivariant connected correlators (see Remark \ref{rmk:nonequiv}), and the normalized correlators can be expressed in terms of the connected correlators (see \eqref{eqn:ConToDis}).
	When the canonical divisor is numerically trivial, there is no $c_1(TS)$ part in the connected correlators. Therefore, we only need to consider the case when $c_1^T(T\bC^2)$ vanishes, i.e., we can take $-w_1=w_2=\hbar$, and Theorem \ref{thm:Qin} can be deduced from Theorem \ref{thm:EquivQin}.
\end{proof}

	Next we consider some concrete examples. We can write explicitly the coefficients of $y^i$ for $i\geq 0$ in \eqref{eqn:shifted} in Theorem \ref{thm:shifted} as follows.
	\begin{proposition}\label{prop:conj01}
		For any shifted symmetric function $f$, the coefficients of $y^{i}(i=0,2)$ in \eqref{eqn:shifted} are respectively as follows:
		\begin{equation*}
		\begin{split}
		&\mathrm{Coeff}_{y^0}\text{ in } \eqref{eqn:shifted}=\langle f\rangle_q,\\
		&\mathrm{Coeff}_{y^2}\text{ in } \eqref{eqn:shifted}=-\sum\limits_{\substack{i\geq 0\text{ even},\\ j\geq 1}}\Phi_{i+j-1,j}(q)\langle \rho_{i,j}(f)\rangle_q.
		\end{split}
		\end{equation*}
	\end{proposition}

	\begin{proof}
		For $i=0$, clearly the coefficient of $y^0$ is nothing but $\langle f\rangle_q$.
		
		For $i=2$, the coefficient of $y^2$ equals
		\begin{equation*}\label{eqn:TMinus1}
		\begin{split}
		&\dfrac{\sum\limits_{k=1}^{\infty}\dfrac{q^k}{k(1-q^k)}\cdot \sum\limits_{\mu\in\mathcal{P}}q^{|\mu|}
			f(\mu)}{\prod\limits_{k=1}^{\infty}(1-q^k)^{-1}}-\dfrac{ \sum\limits_{\mu\in\mathcal{P}}q^{|\mu|}
			f(\mu) T_{-1}(\mu)}{\prod\limits_{k=1}^{\infty}(1-q^k)^{-1}}\\
		=&\langle T_{-1}\rangle_q\langle f\rangle_q-\langle fT_{-1}\rangle_q\\
		=&-\sum\limits_{\substack{i\geq 0\text{ even},\\ j\geq 1}}\Phi_{i+j-1,j}(q)\langle \rho_{i,j}(f)\rangle_q,
		\end{split}
		\end{equation*}
		where we have used the Chen-M\"oller-Zagier Theorem (see Theorem \ref{thm:TMinus1}) in the last step.
	\end{proof}
	
	\begin{rmk}
		Theorem \ref{thm:shifted} is a generalization of the Chen-M\"oller-Zagier Theorem in the sense that it involves not only $T_{-1}$ but all $T_p$ for odd $p<0$.
	\end{rmk}

We can use Proposition \ref{prop:conj01} to compute the following examples.
\begin{proposition}\label{prop:x2}
	Let $S$ be a smooth projective surface with numerically trivial canonical divisor, and let $L_1$ and $L_2$ be line bundles on $S$. Then
	\begin{align}
	&\langle\ch_2\rangle^{\prime}_{q,c}=\left(-\dfrac16\Phi_{0,1}(q)+\dfrac{5}{6}\Phi_{1,2}(q)-\dfrac{5}{3}\Phi_{0,3}(q)\right)c_2(TS);\label{eqn:ch2}\\
	&\langle\ch_1^{L_1}\ch_1^{L_2}\rangle^{\prime}_{q,c}=\left(\dfrac{5}{12}\Phi_{2,3}(q)-\dfrac{5}{12}\Phi_{1,4}(q)\right)c_2(TS)+\Phi_{1,2}(q)L_1L_2;\label{eqn:chL11}\\
	&\langle\ch_2^{L_1}\rangle^{\prime}_{q,c}=\left(\dfrac{5}{12}\Phi_{1,2}(q)-\dfrac{5}{12}\Phi_{0,3}(q)\right)c_2(TS)+\dfrac12\Phi_{0,1}(q)L_1^2.\label{eqn:chL2}
	\end{align}
	\end{proposition}
\begin{proof}
	For degree reasons, $\corr{\ch_2}^{\prime}_{\mathrm{C},q,c_x}$ can be derived from the coefficients of $x^2$ in $\corr{\ch_2}^{\prime}_{\mathrm{C},q,c_x,\hbar,-\hbar}=\corr{\ch_2}^{\prime}_{q,c_x,-\hbar,\hbar}$. We apply Proposition \ref{prop:conj01} to \eqref{eqn:generalizedS1} here, with the computation relying on \eqref{eqn:qBracket1}, \eqref{eqn:qBracketQ2} and Table \ref{table:rhoTU}:
	\begin{equation*}
	\begin{split}
	&\text{Coeff}_{x^2}\langle\ch_2\rangle^{\prime,T}_{q,c_x,-\hbar,\hbar}=-\sum\limits_{\substack{i\geq 0\text{ even},\\ j\geq 1}}\Phi_{i+j-1,j}(q)\langle \rho_{i,j}(T_3)\rangle_q\\
	=&-4\Phi_{0,1}(q)(\Phi_{0,1}(q)-\dfrac{1}{24})-\Phi_{1,2}(q)-\dfrac{\Phi_{1,2}(q)}{6}\\
	=&-\dfrac16\Phi_{0,1}(q)+\dfrac{5}{6}\Phi_{1,2}(q)-\dfrac{5}{3}\Phi_{0,3}(q),
	\end{split}
	\end{equation*}
	where the last step is a direct consequence of Lemma \ref{lem:Ram}. Therefore,
	\[\langle\ch_2\rangle^{\prime}_{q,c}=\langle\ch_2\rangle^{\prime}_{\mathrm{C},q,c}=\left(-\dfrac16\Phi_{0,1}(q)+\dfrac{5}{6}\Phi_{1,2}(q)-\dfrac{5}{3}\Phi_{0,3}(q)\right)c_2(TS).\]
	For \eqref{eqn:chL11} and \eqref{eqn:chL2}, we use the same method, and omit the details.
\end{proof}
Note that \eqref{eqn:chL11} and \eqref{eqn:chL2} were also obtained in \cite{Alhwaimel2025Toward} and \cite{Alhwaimel-Qin2024Hilbert} respectively by using vertex operators. We have another method to compute a correlator for a surface with numerically trivial canonical divisor: taking into account that the weight of a correlator is bounded, we can express a correlator in terms of the basis of quasimodular forms of weight at most the bound, and determine a correlator by computing sufficiently many coefficients of its $q$-expansion to solve the corresponding linear equations. In this way, we can recover the results in Proposition \ref{prop:x2}, as well as
\begin{equation}\label{eqn:ch4}
	\begin{split}
		&\corr{\ch_4}^{\prime}_{q,c}=c_2(TS)\left(\dfrac{1}{120}\Phi_{0,1}(q)+\dfrac{5}{36}\Phi_{0,3}(q)\right.\\
		+&\left.\left. \dfrac{7}{60}\Phi_{0,5}(q)-\dfrac{5}{72}\Phi_{1,2}(q) -\dfrac{7}{24}\Phi_{1,4}(q)+\dfrac{7}{72}\Phi_{2,3}(q) \right)\right.
	\end{split}
\end{equation}

\subsection{Tangent weights and tautological weights}\label{subsec:tanTau}

In the previous subsection, we consider the case when $-w_1=w_2=\hbar$. We need to consider the general case when $w_1$ and $w_2$ are independent. In the localization process, inserting $c_x$ contributes $(x+l(s)w_1-(a(s)+1)w_2)(x-(l(s)+1)w_1+a(s)w_2)$ and we deal with 
	\begin{equation}\label{eqn:compC}
	\prod_{s\in\mu}\dfrac{(x+l(s)w_1-(a(s)+1)w_2)(x-(l(s)+1)w_1+a(s)w_2)}{(l(s)w_1-(a(s)+1)w_2)(-(l(s)+1)w_1+a(s)w_2)},
	\end{equation}
	which can be rewritten as
	\begin{equation}\label{eqn:compC2}
	\begin{split}
	&\prod_{s\in\mu}\left(1+\dfrac{x}{l(s)w_1-(a(s)+1)w_2}\right)\left(1+\dfrac{x}{-(l(s)+1)w_1+a(s)w_2}\right)\\
	=&\exp\left(-\sum\limits_{k=0}^{\infty}\sum\limits_{s\in\mu}\left(\dfrac{x^k}{(-l(s)w_1+(a(s)+1)w_2)^k}\right.\right.\\
	&\left.\left.+\dfrac{x^k}{((l(s)+1)w_1-a(s)w_2)^k}\right)\right).
	\end{split}
	\end{equation}
	Consider functions on $\mathcal{P}$ sending $\mu$ to
	\[\sum\limits_{s\in\mu}\left(\dfrac{1}{(-l(s)w_1+(a(s)+1)w_2)^k}+\dfrac{1}{((l(s)+1)w_1-a(s)w_2)^k}\right),\]
	which generalizes the hook-length moment $T_{-k+1}$, and we may study the quasimodularity by analyzing the properties of these functions. So we consider the generalized hook-length moment $T_p$ and the generalized content moment $U_p$ defined as follows:
\begin{equation*}
	\begin{split}
&T_p(w_1,w_2,\mu)\\
=&\sum\limits_{s\in\mu}(l(s)w_1-(a(s)+1)w_2)^{p-1}+(-(l(s)+1)w_1+a(s)w_2)^{p-1},
	\end{split}
\end{equation*}
and
\begin{equation*}
U_p(w_1,w_2,\mu)=\sum\limits_{s\in\mu}(l'(s)w_1+a'(s)w_2)^{p-1}.
\end{equation*}

\begin{rmk}
For the case when $\Theta=1$, in contrast to \eqref{eqn:compC}, here we consider
	\begin{equation*}\label{eqn:comp1}
	\prod_{s\in\mu}\dfrac{1}{(l(s)w_1-(a(s)+1)w_2)(-(l(s)+1)w_1+a(s)w_2)},
	\end{equation*}
	which does not have a nice expression in terms of $T_p$, and it might be the combinatorial reason that the quasimodularity fails in this case.
\end{rmk}

Let $\mathcal{T}(z)=\sum\limits_{p\geq 0}\dfrac{T_{p+1}(w_1,w_2,\mu)}{p!}z^{p}$ and $\mathcal{U}(z)=\sum\limits_{p\geq 0}\dfrac{U_{p+1}(w_1,w_2,\mu)}{p!}z^{p}$. Then we have the following lemma \cite[(3.13)]{Nekrasov2009instanton}:
\begin{lemma}\label{lem:UT}
	\begin{equation*}
	\mathcal{T}(z)=\mathcal{U}(z)+\E^{-(w_1+w_2)z}\mathcal{U}(-z)-\left(1-\E^{-w_1 z}\right)\left(1-\E^{-w_2 z}\right)\mathcal{U}(z)\mathcal{U}(-z) .
	\end{equation*}
\end{lemma}

By Lemma~\ref{lem:UT}, the Chern characters of the tangent bundle are
determined by those of the tautological bundles. In this sense the tangent
bundle carries no information beyond the tautological ones. However, it does behave differently, and this is the focus of the next subsection.

	\subsection{Proof of Theorem \ref{thm:equivQuasi1} and its corollaries}

	The proof of Theorem \ref{thm:equivQuasi1} proceeds in four steps. Lemma~\ref{lem:topDegree} bounds the degree in
$x$, and then Proposition~\ref{prop:topDegree} proves the general statement. We then take
$N=0$. Proposition~\ref{prop:Euler} is Part~(a). Proposition~\ref{prop:smallK} is Part~(b). Proposition~\ref{prop:reduction}, which rests
on Lemma~\ref{lem:ln1}, is Part~(c). Corollary~\ref{cor:equivQuasi1} is derived from Theorem~\ref{thm:equivQuasi1}, Lemma~\ref{lem:ln1} and Lemma~\ref{lem:lnF}. By taking nonequivariant limits and comparing the degrees of $x$, Theorem~\ref{thm:quasi} follows.

	\noindent\textbf{Proof of the general statement of Theorem \ref{thm:equivQuasi1}.} 

	Let $L_i \ (1\leq i\leq N)$ be equivariant line bundles over $\bC^2$ with weight $A_i=(a_{i,1},a_{i,2})$. For $\boldsymbol n=(\boldsymbol n_1,\ldots,\boldsymbol n_N)$ with $\boldsymbol n_i=(n_{i,1},\ldots,n_{i,m_i})$ and $\boldsymbol k=(k_1,\ldots,k_K)$, we consider the function
	\begin{equation}\label{eqn:Vk}
		\begin{split}
	&V_{\boldsymbol{n},\boldsymbol{k}}(x,w_1,w_2)=\corr{\prod\limits_{i=1}^{N}\prod\limits_{j=1}^{m_{i}}\ch^{L_i}_{n_{i,j}}\prod\limits_{j=1}^{K}\ch_{k_j}}_{q,c_x,w_1,w_2}^{\prime,T}\\
	=&\prod\limits_{m=1}^{\infty}(1-q^m)^{\frac{(x-w_1)(x-w_2)}{w_1w_2}}\\
	&\cdot \sum\limits_{\mu\in\mathcal{P}}q^{|\mu|}W(\mu)(\mu)\prod\limits_{i=1}^{N}\prod\limits_{j=1}^{m_{i}}f_{n_{i,j}}^{A_i}(\mu)\prod\limits_{j=1}^{K}g_{k_j}(\mu),
		\end{split}
	\end{equation} 
	where 
	$W(\mu)=\prod\limits_{s\in\mu}\omega(s)$
	with
	\[\omega(s)=\dfrac{(x+l(s)w_1-(a(s)+1)w_2)(x-(l(s)+1)w_1+a(s)w_2)}{(l(s)w_1-(a(s)+1)w_2)(-(l(s)+1)w_1+a(s)w_2)},\]
	 $f_k^A(\mu)=\sum\limits_{s \in \mu}
		\varphi_k^A(s)$ for $A=(a_1,a_2)$
		with
		\[\varphi_k^A(s)=
		\dfrac{((l'(s)+a_1)w_1+(a'(s)+a_2)w_2)^{k}}{k!},\]
	$g_k(\mu)=\sum\limits_{s \in \mu}
		\psi_k(s)$
		with
		\[\psi_k(s)=
		\dfrac{(l(s)w_1-(a(s)+1)w_2)^{k}+(-(l(s)+1)w_1+a(s)w_2)^{k}}{k!}.\]
		We denote the connected correlators by $V_{\boldsymbol{n},\boldsymbol{k}}^{\mathrm{C}}$.

		Let $V_{\boldsymbol{n},\boldsymbol{k};r}(w_1,w_2)$ (respectively $V_{\boldsymbol{n},\boldsymbol{k};r}^{\mathrm{C}}(w_1,w_2)$) be the coefficient of $x^r$ in $V_{\boldsymbol{n},\boldsymbol{k}}(x,w_1,w_2)$ (respectively $V_{\boldsymbol{n},\boldsymbol{k}}^{\mathrm{C}}(x,w_1,w_2)$). Recall that $d_{\boldsymbol{n},\boldsymbol{k}}$ was defined in Theorem \ref{thm:equivQuasi1} by \eqref{eqn:d_nk}, and we use $|\boldsymbol{n}|$ to denote $\sum\limits_{i=1}^{N}\sum\limits_{j=1}^{m_i}n_{i,j}$:
	\[d_{\boldsymbol{n},\boldsymbol{k}}=|\boldsymbol{n}|+\sum\limits_{j=1}^{K}2\lfloor k_j/2 \rfloor+2.\]
	 
	 We have the following lemma:
	
	\begin{lemma}\label{lem:topDegree}
		For any nonnegative integers $m$ and $k$, $V_{\boldsymbol{n},\boldsymbol{k};m}$ vanishes when $m>d_{\boldsymbol{n},\boldsymbol{k}}$.
	\end{lemma}

	\begin{proof}
	If we change $w_1$, $w_2$ and $x$ to $\lambda w_1$, $\lambda w_2$ and $\lambda x$, then \[V_{\boldsymbol{n},\boldsymbol{k}}(\lambda x,\lambda w_1,\lambda w_2)=\lambda^{|\boldsymbol{n}|+|\boldsymbol{k}|}V_{\boldsymbol{n},\boldsymbol{k}}(x,w_1,w_2).\] 
	By \eqref{eqn:ConToDis}, the connected correlators can be expressed in terms of the normalized correlators, and we have
	\[V_{\boldsymbol{n},\boldsymbol{k}}^{\mathrm{C}}(\lambda x,\lambda w_1,\lambda w_2)=\lambda^{|\boldsymbol{n}|+|\boldsymbol{k}|}V_{\boldsymbol{n},\boldsymbol{k}}^{\mathrm{C}}(x,w_1,w_2).\]
	
	It follows from Corollary \ref{cor:equIde} that $w_1w_2V_{\boldsymbol{n},\boldsymbol{k}}^{\mathrm{C}}(x,w_1,w_2)$ is a polynomial in $w_1$, $w_2$ and $x$.
	Therefore, $w_1w_2V_{\boldsymbol{n},\boldsymbol{k}}^{\mathrm{C}}(x,w_1,w_2)$ is a polynomial of total degree $|\boldsymbol{n}|+|\boldsymbol{k}|+2$, and $V_{\boldsymbol{n},\boldsymbol{k}}^{\mathrm{C}}(x,w_1,w_2)$ is a polynomial in $x$ of degree at most $|\boldsymbol{n}|+|\boldsymbol{k}|+2$.

	If $k_i$ is even, then $k_i=2\lfloor k_i/2 \rfloor$. The degree of $V_{k_1,\ldots,k_i,\ldots,k_N}^{\mathrm{C}}(x,w_1,w_2)$ in $x$ is at most \[|\boldsymbol{n}|+|\boldsymbol{k}|+2=|\boldsymbol{n}|+k_1+\cdots+\lfloor k_i/2 \rfloor+\cdots+k_N+2.\]
	
	If $k_i$ is odd for some $i$, then $k_i=2\lfloor k_i/2 \rfloor+1$. Part (b) of Theorem~\ref{thm:OddToEven} implies that $V_{k_1,\ldots,k_i,\ldots,k_N}^{\mathrm{C}}(x,w_1,w_2)$ and $V_{k_1,\ldots,k_i-1,\ldots,k_N}^{\mathrm{C}}(x,w_1,w_2)$ have the same degree in $x$. Therefore, the degree of $V_{k_1,\ldots,k_i,\ldots,k_N}^{\mathrm{C}}(x,w_1,w_2)$ in $x$ is at most \[|\boldsymbol{n}|+k_1+\cdots+k_i-1+\cdots+k_N+2=|\boldsymbol{n}|+k_1+\cdots+\lfloor k_i/2 \rfloor+\cdots+k_N+2.\] 
	
	Applying the above argument to each $k_i$, we get the desired result.
	\end{proof}

	For the leading coefficient and the next-to-leading coefficient of the polynomial $V_{\boldsymbol{n},\boldsymbol{k}}^{\mathrm{C}}(x,w_1,w_2)$ in $x$, we have the following proposition, leading to the general statement of Theorem \ref{thm:equivQuasi1}:
	\begin{proposition}\label{prop:topDegree}
		Let $k_1,\ldots, k_N$ be positive integers.

		(1) The coefficient of $x^{d_{\boldsymbol{n},\boldsymbol{k}}}$ in $V_{\boldsymbol{n},\boldsymbol{k}}^{\mathrm{C}}(x,w_1,w_2)$ is a quasimodular form of weight at most $d_{\boldsymbol{n},\boldsymbol{k}}+2\sum\limits_{i=1}^{N}m_i+2K-2$.

		(2) The coefficient of $x^{d_{\boldsymbol{n},\boldsymbol{k}}-1}$ in $V_{\boldsymbol{n},\boldsymbol{k}}(x,w_1,w_2)$ is a quasimodular form of weight at most $d_{\boldsymbol{n},\boldsymbol{k}}+2\sum\limits_{i=1}^{N}m_i+2K-2$.
	\end{proposition}

	\begin{proof}
	(1) If $k_1,\ldots,k_N$ are all even, the proof of Proposition \ref{prop:topDegree} implies that the total degree of $w_1$, $w_2$ and $x$ in $w_1w_2V_{\boldsymbol{n},\boldsymbol{k},d_{\boldsymbol{n},\boldsymbol{k}}}^{\mathrm{C}}$ is at most $k_1+\cdots+k_N+2=d_{\boldsymbol{n},\boldsymbol{k}}$, so there is no $w_1$ or $w_2$ in $V_{\boldsymbol{n},\boldsymbol{k};d_{\boldsymbol{n},\boldsymbol{k}}}$. Hence we can take $-w_1=w_2=\hbar$ to compute $V_{\boldsymbol{n},\boldsymbol{k},d_{\boldsymbol{n},\boldsymbol{k}}}^{\mathrm{C}}$. Then the conclusion follows from Theorem \ref{thm:shifted}. 

	The general case follows from Part (b) of Theorem \ref{thm:OddToEven} and the even case by induction. 

	(2) Note that $V_{\boldsymbol{n},\boldsymbol{k}}(x,w_1,w_2)=V_{\boldsymbol{n},\boldsymbol{k}}(w-x,w_1,w_2)$, where $w=-(w_1+w_2)$. It follows from \eqref{eqn:DisToCon} that $V_{\boldsymbol{n},\boldsymbol{k}}^{\mathrm{C}}(x,w_1,w_2)=V_{\boldsymbol{n},\boldsymbol{k}}^{\mathrm{C}}(w-x,w_1,w_2)$. By taking the coefficient of $x^{d_{\boldsymbol{n},\boldsymbol{k}}-1}$, we have 
	\begin{align*}
	&V_{\boldsymbol{n},\boldsymbol{k};d_{\boldsymbol{n},\boldsymbol{k}}}^{\mathrm{C}}(w_1,w_2)\\
	=&(-1)^{d_{\boldsymbol{n},\boldsymbol{k}}-1}V_{\boldsymbol{n},\boldsymbol{k};d_{\boldsymbol{n},\boldsymbol{k}}-1}^{\mathrm{C}}(w_1,w_2)+(-1)^{d_{\boldsymbol{n},\boldsymbol{k}}-1}wV_{\boldsymbol{n},\boldsymbol{k};d_{\boldsymbol{n},\boldsymbol{k}}}^{\mathrm{C}}(w_1,w_2),
	\end{align*}
	i.e. $V_{\boldsymbol{n},\boldsymbol{k};d_{\boldsymbol{n},\boldsymbol{k}}-1}^{\mathrm{C}}=-\dfrac{wV_{\boldsymbol{n},\boldsymbol{k};d_{\boldsymbol{n},\boldsymbol{k}}}^{\mathrm{C}}(w_1,w_2)}{2}$, which is quasimodular by (1).
	\end{proof}

	\noindent\textbf{Proof of Part (a) of Theorem \ref{thm:equivQuasi1}.} 

	For a single index $k$ we write $d_k$ the value of $d_{\boldsymbol n,\boldsymbol k}$ at $N=0$, $K=1$. Similarly we write $V_{k}$, $V_{k}^{\mathrm{C}}$, $V_{k;r}$ and $V_{k;r}^{\mathrm{C}}$.

	When $N=0$, $K=1$, and $r=0$, we replace the total Chern class with the Euler class and relate the resulting equivariant intersection numbers with quasimodular forms, which was also considered, but in the case of tautological bundles, in \cite{Zhou2018OnqO}.
	\begin{proposition}\label{prop:Euler}
		For any $k\geq 1$, $V_{k;0}^{\mathrm{C}}(w_1,w_2)=V_{k;0}(w_1,w_2)$ is quasimodular of weight at most $2\lfloor k/2 \rfloor + 2$.
	\end{proposition}
	\begin{proof}
		 Note that
		\begin{equation*}
		\begin{split}
		&(l(s)w_1-(a(s)+1)w_2)^k+(-(l(s)+1)w_1+a(s)w_2)^k\\
		=&(\underline{l}(s)w_1-\underline{a}(s)w_2-\dfrac12(w_1+w_2))^k\\+&(-\underline{l}(s)w_1+\underline{a}(s)w_2-\dfrac12(w_1+w_2))^k,
		\end{split}
		\end{equation*}
		then we have $v_k=\mathcal{A}_{P_k}$, where \[P_k=\dfrac{(xw_1-yw_2-\dfrac12(w_1+w_2))^k+(-xw_1+yw_2-\dfrac12(w_1+w_2))^k}{k!}.\] We denote $P_{k,i,j}(x,y)=\mathrm{Coeff}_{w_1^iw_2^j}P_k(x,y)$ for $i,j=0,\ldots,k$. Clearly $P_{k,i,j}(x,y)$ is an even polynomial of the pair $(x,y)$ since $P_k$ is even. It follows from Zagier's result (see Theorem \ref{thm:evenPoly}) and Remark \ref{rmk:Weight} that $\langle \mathcal{A}_{P_{k,i,j}}\rangle_q\in \mathbf{QM}$, and the weight is at most $2\lfloor k/2 \rfloor + 2$. Then 
		\[\langle v_k\rangle_q=\left\langle\sum\limits_{i,j=0}^{k}\mathcal{A}_{P_{k,i,j}}\right\rangle_q=\sum\limits_{i,j=0}^{k}\langle\mathcal{A}_{P_{k,i,j}}\rangle_q\in\mathbf{QM}[w_1,w_2].\]
		We have
		\begin{equation*}\label{eqn:chk}
		\begin{split}
		&V_{k;0}^{\mathrm{C}}(w_1,w_2)=V_{k;0}(w_1,w_2)\\
		=&\dfrac{\sum\limits_{\mu\in\mathcal{P}}q^{|\mu|}\sum\limits_{s \in \mu}\left((l(s)w_1-(a(s)+1)w_2)^{k}+(-(l(s)+1)w_1+a(s)w_2)^{k}\right)}{k!\sum\limits_{\mu\in\mathcal{P}}q^{|\mu|}}\\
		=&\langle v_k\rangle_q
		\end{split}
		\end{equation*}
		is quasimodular, and the weight is at most $2\lfloor k/2 \rfloor + 2$.
	\end{proof}

	\noindent\textbf{Proof of Part (b) of Theorem \ref{thm:equivQuasi1}.} 

	Part (b) of Theorem \ref{thm:equivQuasi1} is proved by establishing Proposition \ref{prop:smallK} below. We need to consider the roots of $V_{k}^{\mathrm{C}}(x,w_1,w_2)$ and the multiplicity of the roots.
	\begin{proposition}\label{prop:smallK}
		For $1\leq k\leq 5$, $V_{k}^{\mathrm{C}}(w_1,w_2)=V_{k}(w_1,w_2)$ is quasimodular of weight at most $2\lfloor k/2 \rfloor+2$. Moreover, $V_{k}^{\mathrm{C}}(w_1,w_2)$ is a linear combination of $\Phi_{r,s}$ with $r+s$ odd and $\leq 2\lfloor k/2 \rfloor+1$.
	\end{proposition}

	\begin{proof}
	Consider $\bar{V}_{k}(x,w_1,w_2)$ which is $V_k(x,w_1,w_2)$ modulo the space of $\bQ(w_1,w_2)$-linear combinations of quasimodular forms of $\Phi_{r,s}$ with $r+s$ odd and $\leq 2\lfloor k/2 \rfloor+1$. By Proposition \ref{prop:Euler}, $x=0$ is a root of $\bar{V}_{k}(x,w_1,w_2)$ for any $k\geq 1$. Using $V_{k}(x,w_1,w_2)=V_{k}(w-x,w_1,w_2)$, we have that $x=w$ is also a root of $\bar{V}_{k}(x,w_1,w_2)$ for any $k\geq 1$. 

	Direct calculations show that $x=w_1$ is also a root of $\bar{V}_{k}(x,w_1,w_2)$ for any $k\geq 1$. We next show that $x=w_1$ is a double root of $\bar{V}_{k}(x,w_1,w_2)$.

	We consider the corner of a partition, i.e. a box $s$ such that $l(s)=0$ and $a(s)=0$. A corner contributes $\dfrac{(x-w_1)(x-w_2)}{w_1w_2}$ to $V_k$, and thus a partition with more than one corner contributes nothing to $\partial_x V_k|_{x=w_1}$. The number of corners is equal to the number of distinct positive row lengths, and the only partition with one corner is the rectangle. Let $R_{h,v}$ denote the rectangle with height $h$ and width $v$. Therefore, by differentiating $V_k$ in \eqref{eqn:Vk} with respect to $x$ and taking $x=w_1$, we have
	\begin{equation}\label{eqn:Vkderivative}
		\begin{split}
	&\partial_x V_k|_{x=w_1}\\
		=&\sum\limits_{h,v}q^{hv}\sum\limits_{i=0}^{h-1}\sum\limits_{j=0}^{v-1}
		((iw_1-(j+1)w_2)^{k}+(-(i+1)w_1+jw_2)^k)\\
	\cdot & \partial_x\prod_{i=0}^{h-1}\prod_{j=0}^{v-1}\dfrac{(x+iw_1-(j+1)w_2)(x-(i+1)w_1+jw_2)}{(iw_1-(j+1)w_2)(-(i+1)w_1+jw_2)}\Big|_{x=w_1}.
		\end{split}
	\end{equation} 
The telescoping method leads that
\begin{equation}\label{eqn:Telescoping}
		\begin{split}
	&\partial_x V_k|_{x=w_1}\\
		=&\sum\limits_{h,v}q^{hv}\sum\limits_{i=0}^{h-1}\sum\limits_{j=0}^{v-1}
		((iw_1-(j+1)w_2)^{k}+(-(i+1)w_1+jw_2)^k)\\
	\cdot & \left(\dfrac{hw_1-vw_2}{hvw_1w_2}\right).
		\end{split}
	\end{equation} 
Note that $(iw_1-(j+1)w_2)^{k}+(-(i+1)w_1+jw_2)^k$ can be expressed as a linear combination of the binomial coefficients. Summing over $i$ and $j$, we have
\begin{equation}\label{eqn:VkderivativePart}
		\begin{split}
	&\sum\limits_{i=0}^{h-1}\sum\limits_{j=0}^{v-1}
		((iw_1-(j+1)w_2)^{k}+(-(i+1)w_1+jw_2)^k)\\
	=&\sum\limits_{i=0}^{h-1}\sum\limits_{j=0}^{v-1}\sum\limits_{r+s\leq k}c_{r,s}(w_1,w_2)\binom{i}{r}\binom{j}{s},
		\end{split}
	\end{equation} 
	where $c_{r,s}(w_1,w_2)$ is a polynomial in $w_1$ and $w_2$. Moreover, it is easy to see that the left-hand side of \eqref{eqn:VkderivativePart} is an even function of the pair $(h,v)$.
	Substituting \eqref{eqn:VkderivativePart} into \eqref{eqn:Vkderivative}, we have
\begin{equation}\label{eqn:Vkderivative2}
		\begin{split}
	&\partial_xV_k|_{x=w_1}\\
	=&\sum\limits_{h,v}q^{hv}\sum\limits_{i=0}^{h-1}\sum\limits_{j=0}^{v-1}\sum\limits_{r+s\leq k}c_{r,s}(w_1,w_2)\binom{i}{r}\binom{j}{s}\left(\dfrac{hw_1-vw_2}{w_1w_2}\right)\\
		=&\sum\limits_{r+s\leq k}c_{r,s}(w_1,w_2)\sum\limits_{h,v}q^{hv}\dfrac{1}{h}\sum\limits_{i=0}^{h-1}\binom{i}{r}\dfrac{1}{v}\sum\limits_{j=0}^{v-1}\binom{j}{s}\left(\dfrac{hw_1-vw_2}{w_1w_2}\right)\\
		=&\sum\limits_{r+s\leq k}\dfrac{c_{r,s}(w_1,w_2)}{(r+1)(s+1)}\sum\limits_{h,v}q^{hv}\binom{h-1}{r}\binom{v-1}{s}\left(\dfrac{hw_1-vw_2}{w_1w_2}\right),
		\end{split}
	\end{equation} 
	and the series is odd in $(h,v)$. Hence only those $(r,s)$ with $r+s$ odd contribute to $\partial_xV_k|_{x=w_1}$.
	Therefore, $\partial_xV_k|_{x=w_1}$ is a linear combination of $\Phi_{r,s}(q)$ with odd $r+s\leq k$, and it shows that $\partial_xV_k|_{x=w_1}$ is a quasimodular form of weight at most $2\lfloor k/2 \rfloor$+2.

	It follows that $x=w_1$ is a double root of $\bar{V}_{k}(x,w_1,w_2)$ for any $k\geq 1$. By symmetry, $x=w_2$ is also a double root of $\bar{V}_{k}(x,w_1,w_2)$. Therefore, $\bar{V}_{k}(x,w_1,w_2)$ has at least 6 roots. But for $1\leq k\leq 5$ the degree of $\bar{V}_{k}(x,w_1,w_2)$ is at most 5, so $\bar{V}_{k}(x,w_1,w_2)$ must be the zero polynomial.
	\end{proof}

	\noindent\textbf{Proof of Part (c) of Theorem \ref{thm:equivQuasi1}.} 

	\begin{lemma}\label{lem:ln1}
		\begin{equation}\label{eqn:QGentoEven1}
		\begin{split}
		&\log\left(\dfrac{\langle 1\rangle^T_{q\exp(Q),c_x,w_1,w_2}}{\langle 1\rangle^T_{q,c_x,w_1,w_2}}\right)\\
		=&\sum\limits_{j=1}^{\infty}\dfrac{x^2-(w_1+w_2)x+w_1w_2}{w_1w_2} \dfrac{Q^j}{j!}\Phi_{j-1,j}(q).
		\end{split}
		\end{equation}
	\end{lemma}
	\begin{proof}
		By \eqref{eqn:totalChernEquiv} we have
		
		\begin{align*}
		&\log\left(\dfrac{\langle 1\rangle^T_{q\exp(Q),c_x,w_1,w_2}}{\langle 1\rangle^T_{q,c_x,w_1,w_2}}\right)\\
		=&\sum\limits_{n=1}^{\infty}\dfrac{q^n\exp(nQ)c^T_x(T\bC^2)}{n(1-q^n\exp(nQ))}-\sum\limits_{n=1}^{\infty}\dfrac{q^nc^T_x(T\bC^2)}{n(1-q^n)}\\
		=&c^T_x(T\bC^2)\sum\limits_{n=1}^{\infty}\dfrac1n \sum\limits_{k=1}^{\infty}q^{kn}\exp\left(kn Q\right)-c^T_x(T\bC^2)\sum\limits_{n=1}^{\infty}\dfrac{1}{n}\sum\limits_{k=1}^{\infty}q^{kn}\\
		=&c^T_x(T\bC^2)\sum\limits_{n=1}^{\infty}\dfrac1n \sum\limits_{k=1}^{\infty}q^{kn}\sum\limits_{j=0}^{\infty}\dfrac{k^j n^jQ^j}{j!} -c^T_x(T\bC^2)\sum\limits_{n=1}^{\infty}\dfrac{1}{n}\sum\limits_{k=1}^{\infty}q^{kn}\\
		=&c^T_x(T\bC^2)\sum\limits_{n=1}^{\infty}\dfrac1n \sum\limits_{k=1}^{\infty}q^{kn}\sum\limits_{j=1}^{\infty}\dfrac{k^j n^jQ^j}{j!}.
		\end{align*}
		By interchanging the order of summation over $n$ and $j$ in the above formula, we obtain that the right-hand side equals
		\begin{align*}
		&\sum\limits_{j=1}^{\infty}c^T_x(T\bC^2)\cdot \dfrac{Q^j}{j!}\sum\limits_{k=1}^{\infty}\sum\limits_{n=1}^{\infty}q^{kn}k^j n^{j-1}\\
		=&\sum\limits_{j=1}^{\infty}\dfrac{x^2-(w_1+w_2)x+w_1w_2}{w_1w_2} \dfrac{Q^j}{j!}\Phi_{j-1,j}(q).
		\end{align*}
	\end{proof} 

	\begin{proposition}\label{prop:reduction}
		\begin{equation}\label{eqn:reduction}
		\begin{split}
		&\corr{\exp(x_1\ch_1)\ch_{k_1}\cdots\ch_{k_N}}_{q,c_x,w_1,w_2}^{\prime,T}\\
			=&\corr{\ch_{k_1}\cdots\ch_{k_N}}_{q\exp(-(w_1+w_2)x_1),c_x,w_1,w_2}^{\prime,T}.
		\end{split}
		\end{equation}
	\end{proposition}

	\begin{proof}
		It follows from the proof of Lemma \ref{lem:algebraicPartition} that
	\begin{equation*}
	\begin{split}
		&\corr{\exp(x_1\ch_1)\ch_{k_1}\cdots\ch_{k_N}}_{q,c_x,w_1,w_2}^{T}\\
	=&\corr{\ch_{k_1}\cdots\ch_{k_N}}_{q\exp(-(w_1+w_2)x_1),c_x,w_1,w_2}^{T}.
	\end{split}
	\end{equation*}
	Then 
	\begin{equation*}
	\begin{split}
		&\corr{\exp(x_1\ch_1)\ch_{k_1}\cdots\ch_{k_N}}_{q,c_x,w_1,w_2}^{\prime,T}\\
	=&\dfrac{\corr{1}_{q\exp(-(w_1+w_2)x_1),c_x,w_1,w_2}^{T}}{{\corr{1}_{q,c_x,w_1,w_2}^{T}}}\corr{\ch_{k_1}\cdots\ch_{k_N}}_{q\exp(-(w_1+w_2)x_1),c_x,w_1,w_2}^{\prime,T}.
	\end{split}
	\end{equation*}
	The proposition then follows from Lemma \ref{lem:ln1}.
	\end{proof}

	Comparing coefficients gives Part (c) of Theorem \ref{thm:equivQuasi1}.

	\noindent\textbf{Proof of Corollary \ref{cor:equivQuasi1}.}
	
	We have the following lemma:
	\begin{lemma}\label{lem:lnF}
		We have
		\begin{equation}\label{eqn:QGentoEven2}
		\begin{split}
		\Phi_{s,r}(q\exp(Q))=\sum\limits_{j=0}^{\infty}\dfrac{Q^j}{j!}\Phi_{s+j,r+j}(q).
		\end{split}
		\end{equation}
		In particular, if we change the variable $q$ to $q\exp(Q)$ in a quasimodular form, we get a new quasimodular form.
	\end{lemma}
	\begin{proof} By the definition of $\Phi_{s,r}(q)$, we have
		\begin{align*}
		&\Phi_{s,r}(Q)=\sum\limits_{m=1}^{\infty}\sum\limits_{n=1}^{\infty}m^sn^rq^{mn}\exp\left(mnQ\right)\\
		=&\sum\limits_{m=1}^{\infty}\sum\limits_{n=1}^{\infty}m^sn^rq^{mn}\sum\limits_{j=0}^{\infty}\dfrac{m^jn^jQ^j}{j!}\\
		=&\sum\limits_{j=0}^{\infty}\dfrac{Q^j}{j!}\sum\limits_{n=1}^{\infty}\sum\limits_{m=1}^{\infty}m^{s+j}n^{r+j}q^{mn}\\
		=&\sum\limits_{j=0}^{\infty}\dfrac{Q^j}{j!}\Phi_{s+j,r+j}(q).
		\end{align*}
	\end{proof}

	Proposition \ref{prop:reduction} and Lemma \ref{lem:lnF} lead to the following corollary by comparing the coefficients of $x_1^K$ on both sides of \eqref{eqn:reduction}:
	\begin{corollary}\label{cor:reduction}
		If \[\corr{\ch_{k_1}\cdots\ch_{k_N}}_{\mathrm{C},q,c_x,w_1,w_2}^{\prime,T}\] is quasimodular of weight at most $d$, then
		$\corr{\ch_1^K\ch_{k_1}\cdots\ch_{k_N}}_{\mathrm{C},q,c_x,w_1,w_2}^{\prime,T}$
		in $x^m$ is quasimodular of weight at most $2K+d$.
	\end{corollary}

	\noindent\textbf{Proof of Theorem \ref{thm:quasi}.}

	We argue as in the proofs of Theorem \ref{thm:EquivQin} and \ref{thm:Qin} in Section \ref{sec:Okounkov}. We consider the coefficient of $x^{|\boldsymbol{n}|+|\boldsymbol{k}|}$ in $V_{\boldsymbol{n},\boldsymbol{k}}^{\mathrm{C}}(x,w_1,w_2)$. If exactly one of the $k_i$ is odd, then $|\boldsymbol{n}|+|\boldsymbol{k}|=d_{\boldsymbol{n},\boldsymbol{k}}-1$, and the quasimodularity follows from Part~(2) of Proposition \ref{prop:topDegree}. If exactly two of the $k_i$ are odd, then $|\boldsymbol{n}|+|\boldsymbol{k}|\leq d_{\boldsymbol{n},\boldsymbol{k}}$, and hence the coefficient is quasimodular by Part~(1) of Proposition \ref{prop:topDegree}. If more than two of the $k_i$ are odd, then the coefficient vanishes by Theorem~\ref{thm:degree}. The remaining assertions of Theorem \ref{thm:quasi} follow by the same argument.

	\begin{rmk}\label{rmk:contraExample}
		We note the difficulties in extending the proof of Theorem \ref{thm:equivQuasi1}, Corollary \ref{cor:equivQuasi1} and Theorem \ref{thm:quasi} to more general cases.

		For $V_{k}(x,w_1,w_2)$ with $k\geq 6$, the argument of Proposition~\ref{prop:smallK} fails, since the degree of $x$ in $\bar{V}_{k}(x,w_1,w_2)$ is at least 6, and we cannot conclude that $\bar{V}_{k}(x,w_1,w_2)$ is the zero polynomial.

		For $V_{\boldsymbol{n},\boldsymbol{k}}(x,w_1,w_2)$ with $\sum\limits_{i=1}^{N}m_i+K\geq 2$, the argument of Proposition~\ref{prop:smallK} also breaks down, since the proof that $x=w_1$ is a double root is no longer applicable.

		When tautological classes are present, the argument in the proof of Theorem~\ref{thm:quasi} does not carry over, since $|\boldsymbol{n}|<d_{\boldsymbol{n},\boldsymbol{0}}-1$, and the leading and the next-to-leading coefficients vanish in the nonequivariant limit.

		In fact, the issue is not merely a limitation of our proof: the conclusion of Theorem \ref{thm:equivQuasi1} fails in some of these cases. For instance, we have $\corr{\ch_6}_{\mathrm{C},q,c_x,w_1,w_2}^{\prime,T}$ is not quasimodular. The verification of this counterexample is beyond the scope of the present paper, and will be left to future work.
	\end{rmk}

	\begin{appendix}
		\section{Genocchi Numbers}\label{app:Gen}
		In this appendix, we give a brief introduction to Genocchi numbers and explain how to derive \eqref{eqn:a} from \eqref{eqn:aRec}.
		
		\subsection{Bernoulli numbers and Genocchi numbers}
		Our reference is \cite{Graham1990concrete}. Bernoulli numbers $\{B_k\}$, introduced by the 17th-century Swiss mathematician Jakob Bernoulli, arise naturally in the study of closed-form expressions for sums of powers of integers. In particular, the sum 
		\[S_m(n)=0^m+1^m+2^m+\cdots+(n-1)^m,\]
		can be expressed in terms of Bernoulli numbers
		\[S_m(n)=\dfrac{1}{m+1}\sum\limits_{k=0}^{m}\binom{m+1}{k}B_kn^{m+1-k}. \]
		Genocchi numbers $\{G_{2n}\}$ are defined by
		\[G_{2n}=2(1-2^{2n})B_{2n}.\]
		The exponential generating functions of these numbers are as follows:
		\begin{equation}\label{eqn:genB}
		\dfrac{z}{\exp(z)-1}=\sum\limits_{k=0}^{\infty}B_k\dfrac{z^k}{k!}=-\dfrac{z}{2}+\sum\limits_{n=0}^{\infty}B_{2n}\dfrac{z^{2n}}{(2n)!},\end{equation}
		\begin{equation}\label{eqn:genG}\dfrac{2z}{\exp(z)+1}=z+\sum\limits_{n=1}^{\infty}G_{2n}\dfrac{z^{2n}}{(2n)!}.\end{equation}
		
		\begin{table}[htbp]
			\centering
			\caption{$B_{2n}$ and $G_{2n}$ for $n\leq 8$}
			\begin{tabular}{cccccccccc}
				\toprule
				$n$      & $0$ & $1$        & $2$            & $3$             & $4$              & $5$              & $6$         & $7$ & $8$        \\
				\midrule
				$B_{2n}$ & $1$ & $\frac16$ & $-\frac{1}{30}$ & $\frac{1}{42}$ & $-\frac{1}{30}$ & $\frac{5}{66}$ & $-\frac{691}{2730}$ & $\frac{7}{6}$ & $-\frac{3617}{510}$\\
				$G_{2n}$ & $0$ & $-1$       & $1$            & $-3$            & $17$             & $-155$           & $2073$     & $-38227$   & $929569$       \\
				\bottomrule
			\end{tabular}
		\end{table}

		\subsection{Recursive formulas of the Genocchi numbers}
		In \cite{Dumont1980Combinatorial}, a combinatorial interpretation of Genocchi numbers in terms of alternating pistols was given, which is governed by the recursive formula
		\begin{equation}\label{eqn:GRec1}
		\sum\limits_{0\leq k\leq n/2}(-1)^k\binom{n}{2k}|G_{2n-2k}|=0.
		\end{equation}
		The idea of the proof is to show that $|G_{2m+2}|$ and the number of alternating pistols on $\{1,2,\ldots,2m\}$ satisfy the same recurrence \eqref{eqn:GRec1} and the same initial conditions.
		
		In \cite[(17)]{Spreafico2018New} another recursive formula was established as follows:
		\begin{equation}
		G_{2n+2}=-\sum\limits_{j=0}^{n-1}\dfrac{(2n+2)!}{2(2j+2)!(2n-2j)!}G_{2n-2j}-\dfrac{(2n+2)!}{2(2n+1)!}.
		\end{equation}
		We can rewrite the above formula as
		\begin{equation}\label{eqn:GRec2}
		G_{2n+2}=-\dfrac12\sum\limits_{i=0}^{n-1}\binom{2n+2}{2i+2}G_{2i+2}-n-1.
		\end{equation}
		We have the following lemma:
		\begin{lemma}\label{lem:GRec}
			If a sequence $\{\alpha_n\}_{n\geq 0}$ satisfies 
			\begin{equation}\label{eqn:cRec}
			\alpha_n=-\sum\limits_{i=0}^{n-1}\dfrac{\alpha_i}{2(2n-2i)!}+\dfrac{1}{2(2n+1)!}
			\end{equation}
			with the initial condition $\alpha_0=\dfrac12$, then $\alpha_n=-\dfrac{G_{2n+2}}{(2n+2)!}$.
		\end{lemma}
		\begin{proof}
			The recurrence relation \eqref{eqn:GRec2} implies that
			\begin{equation*}\label{eqn:GRecNew}
			\begin{split}
			\dfrac{-G_{2n+2}}{(2n+2)!}=&-\dfrac12\sum\limits_{i=0}^{n-1}\dfrac{1}{(2n+2)!}\binom{2n+2}{2i+2}(2i+2)\dfrac{-2G_{2i+2}}{(2i+2)!}+\dfrac{n+1}{(2n+2)!}\\
			=&-\sum\limits_{i=1}^{n-1}\dfrac{1}{2(2n-2i)!}\dfrac{-G_{2i+2}}{(2i+2)!}+\dfrac{1}{2(2n+1)!}.
			\end{split}
			\end{equation*}
			Moreover, we have $-\dfrac{G_{2}}{2!}=\dfrac12$. Therefore, $\{\alpha_n\}$ and $\left\{\dfrac{-G_{2n+2}}{(2n+2)!}\right\}$ have the same recursive formulas and the same initial conditions, hence $\alpha_n=-\dfrac{G_{2n+2}}{(2n+2)!}$.
		\end{proof}
		\begin{rmk}\label{rmk:GRec}
		The numbers $\alpha_n$ can be derived directly from the recurrence relation \eqref{eqn:cRec} as follows:
		\begin{equation*}
		\begin{split}
		&\sum\limits_{n=0}^{\infty}\alpha_n z^{2n+2}=\dfrac{z^2}{2}-\sum\limits_{n=1}^{\infty}\sum\limits_{i=0}^{n-1}\dfrac{\alpha_iz^{2n+2}}{2(2n-2i)!}+\sum\limits_{n=1}^{\infty}\dfrac{z^{2n+2}}{2(2n+1)!}\\
		=&-\sum\limits_{i=0}^{\infty}\alpha_iz^{2i+2}\sum\limits_{k=1}^{\infty}\dfrac{z^{2k}}{2(2k)!}+\sum\limits_{n=0}^{\infty}\dfrac{z^{2n+2}}{2(2n+1)!}\\
		=&-\sum\limits_{n=0}^{\infty}\alpha_iz^{2n+2}\cdot\dfrac{\cosh z-1}{2}+\dfrac{z\sinh z}{2},
		\end{split}
		\end{equation*}
		and then
		\[-\sum\limits_{n=0}^{\infty}\alpha_n z^{2n+2}+z=\dfrac{2z}{\exp(z)+1},\]
		which implies that $\alpha_n=-\dfrac{G_{2n+2}}{(2n+2)!}$ by \eqref{eqn:genG}.

		This alternative proof is due to Professor Don Zagier.
		\end{rmk}
		
		\section{Convolutions, cross-correlations, and generating series}\label{app:deconv}
		 The convolution of two sequences $\{a_n\}$ and $\{x_n\}$ is a new sequence $\{y_n\}_{n\geq 0}$ defined by
\be  \label{eqn:conv}
y_n=\sum\limits_{i=0}^{n}a_ix_{n-i}.
\ee
		A natural question is how to recover the sequence $\{x_n\}$ from $\{y_n\}$ by inversion of the convolution relation. This process is called deconvolution. Consider generating series 
		\[Y(z)=\sum\limits_{n=0}^{\infty}y_nz^n,\qquad X(z)=\sum\limits_{n=0}^{\infty}x_nz^n,\qquad A(z)=\sum\limits_{n=0}^{\infty}a_nz^n.\]
		The convolution relation \eqref{eqn:conv} implies that
		\[Y(z)=A(z)X(z).\]
		If $A(z)$ is invertible as a formal power series, i.e. $a_0 \neq 0$, then we can compute the coefficients of $X(z)$ by
		\[X(z)=A(z)^{-1}Y(z).\]
		Let the inverse of $A(z)$ be 
		\[A(z)^{-1}=\sum\limits_{n=0}^{\infty}b_nz^n.\]
		The sequence $\{x_n\}$ is precisely the convolution of $\{b_n\}$ and $\{y_n\}$, that is
		\[x_n=\sum\limits_{i=0}^{n}b_iy_{n-i}.\]
Sometimes the convolution product is denoted by $*$: $\{y_n\}=\{a_n\}*\{x_n\}$, $\{x_n\}=\{b_n\}*\{y_n\}$.
		
		We now turn to the following relation, which is called the cross-correlation (see e.g. \cite{Shumway-Sstoffer2011Time}):
		\begin{equation}\label{eqn:convNew}
		y_n=\sum\limits_{i=0}^{\infty}a_ix_{n+i}.
		\end{equation}
		Unlike \eqref{eqn:conv}, this equation involves an infinite sum, raising concerns about convergence. However, \eqref{eqn:convNew} can be interpreted as a formal sum, which allows us to recover $\{x_n\}$ with purely symbolic calculations. We have the following lemma:
		\begin{lemma}\label{lem:deconv}
			Given the relation \eqref{eqn:convNew}, provided that $A(z)=\sum\limits_{n=0}^{\infty}a_nz^n$ is invertible (i.e. $a_0\neq 0$), we have
			\begin{equation}\label{eqn:deconv}
			x_n=\sum\limits_{i=0}^{\infty}b_{i}y_{n+i},
			\end{equation}
			where $\{b_n\}$ is defined by
			\[A^{-1}(z)=\sum\limits_{n=0}^{\infty}b_nz^n.\]
		\end{lemma}
		\begin{proof}
			Let
			\[\tilde{Y}(z)=\sum\limits_{n=0}^{\infty}y_nz^{-n}, \tilde{X}(z)=\sum\limits_{n=0}^{\infty}x_nz^{-n}.\]
			The relation \eqref{eqn:convNew} is equivalent to 
			\[\tilde{Y}(z)=(A(z)\tilde{X}(z))_{-},\]
			where we use the subscript $-$ to denote the component with all terms of nonpositive degree, and hence
			\[\tilde{X}(z)=(A^{-1}(z)\tilde{Y}(z))_{-}.\]
			By comparing the coefficient of $z^{-n}$, we have
			\begin{equation*}
			x_n=\sum\limits_{i=0}^{\infty}b_{i}y_{n+i}.
			\end{equation*}
			This completes the proof.
		\end{proof}
		
		\begin{rmk}
			We see from \eqref{eqn:deconv} that if $\{y_n\}$ is the cross-correlation of $\{a_n\}$ and $\{x_n\}$, then the cross-correlation of $\{b_n\}$ and $\{y_n\}$ is exactly $\{x_n\}$, i.e.
			\begin{equation}\label{eqn:2deconv}
			x_n=\sum\limits_{i=0}^{\infty}b_{i}\sum\limits_{j=0}^{\infty}a_jx_{n+j+i}.
			\end{equation}
			We also write $\{a_n\} \star \{x_n\}$ for the cross-correlation of $\{a_n\}$ with $\{x_n\}$. 
 			
		\end{rmk}

		\section{Proof of Proposition~\ref{prop:integer}}\label{app:integer}
		For $i\geq j$, to find the $(i,j)$-entry of the inverse of the infinite lower-triangular matrix $\tilde{L}=\left(\binom{2m-1}{m-n}^2\right)_{m,n}$, we only need to consider the truncated $i\times i$ matrix and compute the cofactor of the $(j,i)$-entry. This cofactor factorizes into the product of two kinds of determinants: the first $j-1$ consecutive principal minors, and the consecutive minor formed by rows $j+1,\ldots,i$ and columns $j,\ldots,i-1$. Therefore, Proposition~\ref{prop:integer} follows from the following theorem:
		\begin{theorem}
		The consecutive minor of $\tilde{L}$ formed by rows $j+1,\ldots,i$ and columns $j,\ldots,i-1$ is positive for any $i\geq j$.
		\end{theorem}

		\begin{proof}
		Denote the matrix formed by rows $j+1,\ldots,i$ and columns $j,\ldots,i-1$ of $\tilde{L}$ by $A(i,j)$. We use the Chu-Vandermonde identity to obtain 
		\begin{equation*}
		\begin{split}
		&A(i,j)_{m,n}=\binom{2(m+j)-1}{{(m+j)-(n+j-1)}}^2=\binom{2(m+j)-1}{m-n+1}^2\\
		=&\sum\limits_{t=0}^{m-n+1}\binom{2t}{t}\binom{2(m+j)-1}{2t}\binom{2(m+j)-2t-1}{m-n+1-t}\\
		=&\sum\limits_{s=n}^{m+1}\binom{2(m-s+1)}{m-s+1}\binom{2(m+j)-1}{2(m-s+1)}\binom{2(s+j)-3}{s-n}.
		\end{split}
		\end{equation*}
		Then $A(i,j)$ can be expressed as the product of two matrices $U(i,j)$ and $V(i,j)$, where $U(i,j)$ is a $(i-j)\times (i-j+1)$ matrix with entries
		\[U(i,j)_{m,s}=\binom{2(m-s+1)}{m-s+1}\binom{2(m+j)-1}{2(m-s+1)},\]
		and $V(i,j)$ is a $(i-j+1)\times (i-j)$ matrix with entries
		\[V(i,j)_{s,n}=\binom{2(s+j)-3}{s-n}.\]
		By the Cauchy-Binet formula, we have
		\[\det(A(i,j))=\sum\limits_{r=1}^{i-j+1}\det(U(i,j)^{(r)})\det(V(i,j)^{(r)}),\]
		where $U(i,j)^{(r)}$ is the $(i-j)\times (i-j)$ matrix obtained from $U(i,j)$ by deleting the $r$-th column, and $V(i,j)^{(r)}$ is the $(i-j)\times (i-j)$ matrix obtained from $V(i,j)$ by deleting the $r$-th row. 

		For $U(i,j)^{(r)}$, note that
		\begin{equation*}
		\begin{split}
		&U(i,j)_{m,s}=\binom{2(m-s+1)}{m-s+1}\binom{2(m+j)-1}{2(m-s+1)}\\
		=&\dfrac{(2(m+j)-1)!}{(m-s+1)!^2(2(s+j)-3)!}.
		\end{split}
		\end{equation*}
		Then 
		\begin{equation*}
		\det(U(i,j)^{(r)})
		=\prod\limits_{m=1}^{i-j}\prod_{s=1,\ldots,i-j,s\neq r}\dfrac{(2(m+j)-1)!}{(2(s+j)-3)!}\cdot \det(T(i,j)^{(r)}),
		\end{equation*}
		where $T(i,j)$ is the $(i-j+1)\times (i-j+1)$ Toeplitz matrix with entries $T(i,j)_{m,s}=\dfrac{1}{(m-s+1)!^2}$, and $T(i,j)^{(r)}$ is the $(i-j)\times (i-j)$ matrix obtained from $T(i,j)$ by deleting the first row and the $r$-th column. This determinant can be computed by
		\[\det(T(i,j)^{(r)})=(-1)^{r+1}(T(i,j)^{-1})_{r,1}.\]
		Consider \[f(z)=\sum\limits_{k=0}^{\infty}\dfrac{z^k}{(k!)^2}=I_0(2\sqrt{z}),\]
		where $I_0$ is the modified Bessel function of the first kind. The coefficients of the inverse \[\dfrac{1}{f(z)}=\sum\limits_{k=0}^{\infty}b_kz^k\] form the first column of the inverse matrix. Note that 
		\[I_0(2\sqrt{z})=\prod_{n=1}^{\infty}\left(1+\dfrac{4z}{j_{0,n}^2}\right),\]
		where $j_{0,n}$ is the $n$-th positive zero of the Bessel function $J_0$. Then
		\begin{equation*}
			\dfrac{1}{f(z)}=\prod_{n=0}^{\infty}\left(1+\dfrac{4z}{j_{0,n}^2}\right)^{-1}=\prod_{n=0}^{\infty}\sum\limits_{k=0}^{\infty}(-1)^k\dfrac{4^k}{j_{0,n}^{2k}}z^k,
		\end{equation*}
		from which we can see that $(-1)^kb_k$ is a positive number. Therefore, the determinant $\det(U(i,j)^{(r)})=(-1)^{r+1}b_{r-1}$ is positive.

		To prove the positivity of $\det(V(i,j)^{(r)})$, let $G$ be the directed lattice graph on $\bZ^2$, with edges $(p,q)\rightarrow (p+1,q)$ and $(p,q)\rightarrow (p,q+1)$ for any $(p,q)\in \bZ^2$. In $G$, we take two sets of vertices: $\mathcal{O}=\{(n+j,-n-j+1)\}_{1\leq n\leq i-j}$, and $\mathcal{D}=\{(s+j,s+j-2)\}_{1\leq s \leq i-j+1,s\neq r}$. The number of paths from $(n+j,-n-j+1)$ to $(s+j,s+j-2)$ in $G$ is $\binom{2(s+j)-3}{s-n}$. By the LGV lemma, the determinant of the matrix $(V(i,j)^{(r)})$ counts the number of non-intersecting paths from $\mathcal{O}$ to $\mathcal{D}$, and it is straightforward to see that the determinant is a positive integer.

		In summary, we have shown that $\det(A(i,j))$ is a sum of products of positive numbers, and thus it is positive.
		\end{proof}

		\begin{rmk}
		It is proved in \cite[Lemma 2.2]{Wang-Yang2018Total} that the matrix $\tilde{L}$ is totally nonnegative, and hence $\det(A(i,j))$ is nonnegative. However, here we need to show that it is positive.
		\end{rmk}

		\section{Formulas relating Chern numbers with quasimodular forms}\label{app:Hypo}

		\begin{equation*}
		\begin{split}
		\langle \ch_2 \rangle^{\prime} _{\mathrm{C},q,c}
		=&c_1^2(TS)\cdot\left(-\dfrac{1}{3}\Phi_{0,3}(q)+\dfrac{5}{6}\Phi_{1,2}(q)\right) \\
		+&c_2(TS)\cdot\left(-\dfrac{1}{6}\Phi_{0,1}(q)-\dfrac{5}{3}\Phi_{0,3}(q)+\dfrac{5}{6}\Phi_{1,2}(q)\right)\\
		=&c_1^2(TS)\cdot\left(\dfrac{1}{720}-\dfrac{5}{1728}E_2^2+\dfrac{13}{8640}E_4\right) \\
		+&c_2(TS)\cdot\left(\dfrac{1}{144}E_2-\dfrac{5}{1728}E_2^2-\dfrac{7}{1728}E_4\right) ,
		\end{split}
		\end{equation*}

		\begin{equation*}
		\begin{split}
		\langle \ch_3 \rangle^{\prime} _{\mathrm{C},q,c}
		=&c_1^2(TS)
		\cdot \left(-\dfrac{1}{6}\Phi_{0,1}(q)-\dfrac{2}{3}\Phi_{0,3}(q)+\dfrac{5}{6}\Phi_{1,2}(q)\right)\\
		=&c_1^2(TS)
		\cdot \left(-\dfrac{1}{240}+\dfrac{1}{144}E_2+\dfrac{1}{8640}E_4-\dfrac{5}{1728}E_2^2\right),
		\end{split}
		\end{equation*}

		\begin{equation*}
		\begin{split}
		\langle \ch_4 \rangle^{\prime} _{\mathrm{C},q,c}
		= & \left.c_1^2(TS)\left(\dfrac{1}{72}\Phi_{0,1}(q)+\dfrac{1}{12}\Phi_{0,3}(q)+\dfrac{1}{24}\Phi_{0,5}(q)-\dfrac{5}{36}\Phi_{1,2}(q)\right.\right.\\
		-&\left.\dfrac{7}{24}\Phi_{1,4}(q)+\dfrac{7}{24}\Phi_{2,3}(q)\right)+c_2(TS)\left(\dfrac{1}{120}\Phi_{0,1}(q)+\dfrac{5}{36}\Phi_{0,3}(q)\right.\\
		+&\left.\left. \dfrac{7}{60}\Phi_{0,5}(q)-\dfrac{5}{72}\Phi_{1,2}(q) -\dfrac{7}{24}\Phi_{1,4}(q)+\dfrac{7}{72}\Phi_{2,3}(q) \right)\right. \\
		= & \left.c_1^2(TS)\left(\dfrac{19}{60480}-\dfrac{1}{1728}E_2-\dfrac{7}{51840}E_4-\dfrac{11}{725760}E_6\right.\right.\\
		+&\left.\dfrac{5}{10368}E_2^2-\dfrac{7}{41472}E_2^3+\dfrac{7}{69120}E_2E_4\right)+c_2(TS)\left(-\dfrac{1}{2880}E_2\right.\\
		+&\left.\left. \dfrac{7}{20736}E_4+\dfrac{19}{311040}E_6+\dfrac{5}{20736}E_2^2-\dfrac{7}{124416}E_2^3-\dfrac{49}{207360}E_2E_4\right)\right.,
		\end{split}
		\end{equation*}

		\begin{equation*}
		\begin{split}
		\langle \ch_5 \rangle^{\prime} _{\mathrm{C},q,c}
		= & \left.c_1^2(TS)\left(\dfrac{1}{80}\Phi_{0,1}(q)+\dfrac{1}{12}\Phi_{0,3}(q)+\dfrac{3}{80}\Phi_{0,5}(q)-\dfrac{5}{48}\Phi_{1,2}(q)\right.\right.\\
		-&\left.\dfrac{7}{40}\Phi_{1,4}(q)+\dfrac{7}{48}\Phi_{2,3}(q)\right)\\
		= &c_1^2(TS)\cdot \left(\dfrac{1}{4032}-\dfrac{1}{1920}E_2-\dfrac{1}{69120}E_4-\dfrac{1}{7257600}E_6\right.\\
		+&\left.\dfrac{5}{13824}E_2^2-\dfrac{7}{82944}E_2^3+\dfrac{7}{691200}E_2E_4\right),
		\end{split}
		\end{equation*}
		
		\begin{equation*}
		\begin{split}
		&\langle \ch_1\ch_2 \rangle^{\prime}_{\mathrm{C},q,c}  \\
		= &c_1^2(TS)
		\cdot \left(-\dfrac{1}{3}\Phi_{1,2}(q)-\dfrac{4}{3}\Phi_{1,4}(q)+\dfrac{5}{3}\Phi_{2,3}(q)\right)\\
		= &c_1^2(TS)
		\cdot \left(-\dfrac{1}{864}E_4-\dfrac{1}{12960}E_6
		+\dfrac{1}{864}E_2^2-\dfrac{5}{5184}E_2^3+\dfrac{1}{960}E_2E_4\right),
		\end{split}
		\end{equation*}
		
		\begin{equation*}
		\begin{split}
		&\langle \ch_1\ch_3 \rangle^{\prime}_{\mathrm{C},q,c}  \\
		= &c_1^2(TS)
		\cdot \left(-\dfrac{1}{12}\Phi_{1,2}(q)-\dfrac{1}{3}\Phi_{1,4}(q)+\dfrac{5}{12}\Phi_{2,3}(q)\right)\\
		= &c_1^2(TS)
		\cdot \left(-\dfrac{1}{3456}E_4-\dfrac{1}{51840}E_6
		+\dfrac{1}{3456}E_2^2-\dfrac{5}{20736}E_2^3+\dfrac{1}{3840}E_2E_4\right),
		\end{split}
		\end{equation*}
		
		\begin{equation*}
		\begin{split}
		&\langle \ch_1\ch_4 \rangle^{\prime}_{\mathrm{C},q,c}  \\
		= &c_1^2(TS)
		\cdot \left(\dfrac{1}{40}\Phi_{1,2}(q)+\dfrac{1}{6}\Phi_{1,4}(q)+\dfrac{3}{40}\Phi_{1,6}(q)-\dfrac{5}{24}\Phi_{2,3}(q)\right.\\
		-&\left.\dfrac{7}{20}\Phi_{2,5}(q)+\dfrac{7}{24}\Phi_{3,4}(q)\right),
		\end{split}
		\end{equation*}
		
		\begin{equation*}
		\begin{split}
		&\langle \ch_1\ch_5 \rangle^{\prime}_{\mathrm{C},q,c}  \\
		= &c_1^2(TS)
		\cdot \left(\dfrac{1}{240}\Phi_{1,2}(q)+\dfrac{1}{36}\Phi_{1,4}(q)+\dfrac{1}{80}\Phi_{1,6}(q)-\dfrac{5}{144}\Phi_{2,3}(q)\right.\\
		-&\left.\dfrac{7}{120}\Phi_{2,5}(q)+\dfrac{7}{144}\Phi_{3,4}(q)\right),
		\end{split}
		\end{equation*}
		
	\end{appendix}

	{\em Acknowledgement.}
	The authors thank Don Zagier for helpful discussions and valuable suggestions. The authors also thank Sergey Mozgovoy for bringing \cite{HongMinhMozgovoy2026,Mozgovoy2026} to their attention and for pointing out how those results apply to tangent bundles.
	This research is partly supported by the National Natural Science Foundation of China (grant no. 11801554).

\end{document}